\documentclass[11pt,a4paper]{article}
\usepackage[utf8]{inputenc}
\usepackage[english]{babel}
\usepackage{indentfirst}
\usepackage{cite}
\usepackage{cmap}
\usepackage{longtable,array}
\usepackage{caption}
\usepackage{bm}
\usepackage{rotating}
\usepackage{graphicx}
\usepackage{amsmath,amssymb,amsthm,amsfonts}
\usepackage{mathrsfs}
\usepackage[mathscr]{eucal}
\usepackage{hyperref}
\hypersetup{colorlinks=true,linkcolor=blue,citecolor=blue,urlcolor=blue,breaklinks=true}

\allowdisplaybreaks
\newtheorem{theorem}{Theorem}
\newtheorem{lemma}{Lemma}
\newtheorem{corollary}{Corollary}
\newtheorem{proposition}{Proposition}

\theoremstyle{definition}
\newtheorem{remark}{Remark}

\newtheorem*{remark*}{Remark}
\newtheorem*{definition*}{Definition}

\date{}

\newcommand{\p}{\partial}
\newcommand{\tr}{\mathop{\rm tr}\nolimits}
\newcommand{\const}{{\rm const}}

\newcommand{\diag}{\operatorname{diag}}

\newcommand{\M}[4]{\begin{pmatrix}#1&#2\\#3&#4\end{pmatrix}}

\renewcommand{\ge}{\geqslant}
\hypersetup{pdftitle={Group classification of a class of systems of nonlinear diffusion equations. II},pdfauthor={Oleksandr A. Voloshyn, Mykola I. Serov, Olena O. Vaneeva}}

\begin{document}

\noindent
{\LARGE\bfseries Group classification of a class of systems\\ of nonlinear diffusion equations. II\par}

\vspace{4mm}
\noindent
{\large Oleksandr~A.~Voloshyn$^{\dagger,*}$, Mykola~I.~Serov$^\ddagger$ and Olena~O.~Vaneeva$^{\dagger,\S}$\par}

\vspace{4mm}
\noindent{\itshape\small
$^\dagger$Institute of Mathematics, National Academy of Sciences of Ukraine, Kyiv, Ukraine\\[1mm]
$^\ddagger$V.~G.~Korolenko Poltava National Pedagogical University, Poltava, Ukraine\\[1mm]
$^\S$National Technical University of Ukraine ``Igor Sikorsky Kyiv Polytechnic Institute'', Ukraine
}\par

\vspace{3mm}
\noindent E-mails: voloshyn@imath.kyiv.ua, mserov4@gmail.com, vaneeva@imath.kyiv.ua

\begingroup\renewcommand{\thefootnote}{\fnsymbol{footnote}}\footnotetext[1]{Corresponding author.}\endgroup

\vspace{4mm}
\noindent{\itshape Dedicated to the 90th anniversary of the birth of W.\,I.~Fushchych}\par

\vspace{5mm}\par\noindent\hspace*{5mm}\parbox{150mm}{\small
This paper is devoted to the group classification of the general class of $(1{+}1)$-dimensional systems of nonlinear diffusion equations $U_t=\partial_x[F(U)U_x]$, where $U\in\mathbb R^2$ and $(\tr F)(\det F)\ne0$. We describe the equivalence groupoid of this class and prove that it is semi-normalized in the usual sense. We find the equivalence algebras and full usual equivalence groups of the second and third of the nine subclasses singled out in Part I and carry out their complete group classification. Revised group-classification results for the first class are also presented.
}\par\vspace{4mm}

\noindent\emph{\textbf{Keywords:} group classification, systems of diffusion equations, Lie symmetry, equivalence groupoid, semi-normalization, equivalence group, $(1{+}1)$-dimensional nonlinear evolution equations}

\vspace{5mm}

\section*{Introduction}

Systems of nonlinear diffusion equations are widely used in mathematical modelling of transport processes in physics, chemistry, biology, ecology and other natural sciences. They describe heat conduction in inhomogeneous media, multicomponent diffusion, mass transfer in porous materials, phase separation, the dynamics of biological populations, models of interacting species with cross-diffusion, as well as various technological processes (see, e.g.,~\cite{Crank,Murray,Okubo-Levin,Jungel}). In most practically important models, the diffusion coefficients depend on the concentrations of the components, which results in substantial nonlinearity of the corresponding mathematical models and significantly complicates their analytical investigation.

Group analysis provides some of the most effective modern methods for studying nonlinear differential equations. These methods make it possible to reveal symmetry properties of mathematical models, find equivalence transformations, perform Lie and nonclassical reductions, construct exact solutions, study conservation laws and establish relations between equations from the classes under consideration. This is why group classification problems play an important role in the study of differential equations (see the classical monographs~\cite{Ovsiannikov,Olver,Bluman-Kumei,Bluman-Cheviakov-Anco,Fushchych-Shtelen-Serov,Ibragimov}; for recent developments in group analysis employing concepts of category theory, see~\cite{Vaneeva-Bihlo-Popovych}). A detailed review of the literature on Lie symmetries of classes of diffusion equations and systems is given in~\cite{voloshyn-serov-vaneeva}, which is devoted to the symmetry analysis of the general class of systems of nonlinear diffusion equations for a two-component vector function $U\in\mathbb R^2$
\begin{gather}\label{eq:mainsystem-fa}
	U_t=\p_x\left[F(U)U_x\right],\quad (\tr F)(\det F)\ne0,
\end{gather}
where
\begin{gather}\label{eq:matrix-of-diffusion-fa}
	F(U)=\begin{pmatrix}
		f^{11} & f^{12}\\
		f^{21} & f^{22}
	\end{pmatrix},
\quad \tr F=f^{11}+f^{22},\quad \det F=\left|\begin{matrix}
		f^{11} & f^{12}\\
		f^{21} & f^{22}
	\end{matrix}\right|.
\end{gather}
Here $U=(u^1,u^2)^{\mathsf T}$, $f^{ab}=f^{ab}(U)$ are arbitrary smooth functions, $a,b=1,2$. Systems from class~\eqref{eq:mainsystem-fa} are used to model the diffusion of two interacting substances. Throughout the paper, we work locally.\footnote{Unless otherwise specified, power and logarithmic expressions in the classification tables are written for positive arguments; representatives on negative intervals are obtained by reflections of the dependent variables according to the corresponding transformation rules for the arbitrary elements. Algebraic factors arising from matrix conjugation retain the sign of the argument. Domains containing zeros of the arguments are considered provided that the diffusion matrix admits a smooth regular extension. Transformations are applied on domains where they are defined and nondegenerate.}

Class~\eqref{eq:mainsystem-fa} consists of systems of second-order evolution equations with four arbitrary elements $f^{ab}(U)$, which are functions of two variables. The group classification problem for a class of differential equations consists in describing all possible extensions of the kernel of the maximal Lie invariance algebras of equations from the class depending on the values of its arbitrary elements, up to the corresponding equivalence group. The related problem of group classification of systems with diagonal diffusion matrices whose two diagonal entries are arbitrary functions of both dependent variables was considered in Chapter~6 of the thesis by E.~Demetriou~\cite{demetr}, in the technical report by N.\,M.~Ivanova and Sophocleous~\cite{ivan-soph-2011} and in the paper by Kontogiorgis and Sophocleous~\cite{kontogiorgis-sophocleous-2017}. Lie symmetries of systems with nonsingular diffusion matrices of arbitrary size were studied in~\cite{Baikov-Gladkov-Wiltshire-1998}. Section~2 of that paper presents the determining equations for Lie symmetries; in Section~3.2, their further analysis in the nonlinear case is based on the special form $\eta^a=m(t,x)\mu^a(U)$ of the coefficients of the derivatives with respect to the dependent variables, and Section~4 separately considers systems with constant diffusion matrices. Thus, the families of diffusion matrices and the corresponding Lie symmetry extensions obtained there do not exhaust the group classification of class~\eqref{eq:mainsystem-fa}. Affine realizations of Galilei algebras and their extensions were studied in~\cite{SerovZhadanBlazhko2006}. Theorem~1 of~\cite{SerovKarpaliukPliukhinRassokha2015} establishes that the coefficients of the derivatives with respect to the dependent variables in infinitesimal Lie symmetry operators are affine in these variables for a wider class of systems of reaction--convection--diffusion equations.

The finite form of the usual equivalence transformations of class~\eqref{eq:mainsystem-fa} is presented in Section~2.1 of~\cite{Sophocleous-Wiltshire-2006}, which also deals with the linearization of certain diffusion systems by transformations of potential systems. In Part I~\cite{voloshyn-serov-vaneeva}, the usual equivalence group was rederived in a compact matrix form, and the kernel of the maximal Lie invariance algebras of systems from this class (i.e., the intersection of these algebras) was proved to be the algebra
\begin{gather}\label{eq:kernel-of-mainsystem-fa}
A^\cap=\langle\p_t,\ \p_x,\ D\rangle,\quad\text{where}\quad D:=2t\p_t+x\p_x.
\end{gather}
For an individual system, we denote its maximal Lie invariance algebra by $A^{\max}$. Using equivalence transformations, nine inequivalent canonical types of one-dimensional extensions of the kernel~\eqref{eq:kernel-of-mainsystem-fa} by an additional affine operator were singled out, along with the corresponding nine subclasses of systems admitting such extensions. For brevity, as in Part I, we refer to these subclasses as classes. The kernel of the maximal Lie invariance algebras was found for each of them. Systems of the general class admitting no extension of the kernel are assigned to class~0, and the nine distinguished classes admitting extensions of the kernel of the general class are numbered from 1 to 9, with $N$ denoting the class number. If a class depends on a discrete parameter $n\in\{0,1\}$, we denote it by $N_n$ for a fixed value of this parameter. In the present paper, we consider classes $1_0$, $1_1$, $2_0$,~$2_1$ and~3.

The distinguished classes may intersect; moreover, systems from different classes may be locally point equivalent. Therefore, for further group classification it is important to study not only the equivalence groups of these classes but also admissible point transformations between individual systems of the general class~\eqref{eq:mainsystem-fa}, i.e., to describe the equivalence groupoid of this class.

The use of point transformations that do not belong to the equivalence group of the entire class but relate individual equations from the class has a long history in group classification. An early nontrivial example of such additional equivalence transformations was given in~\cite{KurdyumovPosashkovSinilo1984} for particular cases of the group classification of nonlinear heat equations with a source carried out by V.\,A.~Dorodnitsyn~\cite{Dorodnitsyn1982} (see also the historical review in~\cite[p.~32]{Popovych2009}). The systematic study of form-preserving point transformations of classes of evolution equations and their application to group classification was developed in~\cite{Kingston1991,KingstonSophocleous1991,KingstonSophocleous1998,WinternitzGazeau1992}. An early example of the use of additional point transformations in the group classification of nonlinear evolution equations with a convection term is presented in~\cite{ChernihaSerov1998}. Subsequently, additional equivalence transformations were systematically used to simplify classification lists for nonlinear convection--diffusion equations~\cite{PopovychIvanova2004}, systems of reaction--diffusion equations with constant diffusion matrices and arbitrary reaction terms~\cite{Nikitin2005} and reaction--convection--diffusion equations~\cite{ChernihaSerov2006,ChernihaSerovRassokha2008}. For a class of scalar reaction--convection--diffusion equations, necessary and sufficient conditions for the admissibility of point transformations were obtained in Theorem~4 of~\cite{ChernihaSerovRassokha2008}, where these transformations were used to simplify classification lists. The notion of a normalized class was explicitly formulated in~\cite{PopovychEshraghi2005}; the general theory of admissible transformations and normalized classes was developed in~\cite{Popovych2006,PopovychKunzingerEshraghi2010,Vaneeva-Bihlo-Popovych}.

An admissible transformation of class~\eqref{eq:mainsystem-fa} is an ordered triple consisting of a source system, a target system and a local point transformation mapping the former to the latter. Such triples, endowed with composition, form the \emph{equivalence groupoid} of the class (see~\cite{PopovychBihlo2012}). Composition is defined for pairs of admissible transformations for which the target system of the first coincides with the source system of the second; the transformation component of the composition is the composition of the corresponding point transformations. We call the point transformation between the systems the transformation component of the admissible transformation. The usual equivalence group of a class consists of transformations of the extended space of variables and arbitrary elements that preserve the class and are projectable onto the space $(t,x,U)$, with the projection independent of the arbitrary elements. If derivatives of the dependent variables are included in the extended space, the action on them is consistent with the corresponding prolongation of the projection onto the space $(t,x,U)$. A class is normalized in the usual sense if each of its admissible transformations is induced by an element of its usual equivalence group: this element maps the source system to the target system and its projection onto the space $(t,x,U)$ coincides with the transformation component of the admissible transformation (see~\cite[Definition~8]{PopovychKunzingerEshraghi2010}). For non-normalized classes, one can, in particular, partition them into normalized subclasses and take additional admissible transformations into account; this strategy was used, e.g., in~\cite{BihloCardosoBihloPopovych2012}. In~\cite{Vaneeva2019}, a chain of nested normalized subclasses of nonlinear second-order scalar evolution equations was studied and their equivalence groupoids were found. For systems of evolution equations of a general form, restrictions on the coefficients of infinitesimal Lie symmetry operators were investigated by Kontogiorgis and Sophocleous~\cite{KontogiorgisSophocleous2017General}. These restrictions do not constitute a description of all finite admissible transformations between individual systems of class~\eqref{eq:mainsystem-fa}.\looseness=1

In the present paper, we describe the equivalence groupoid of the general class of systems~\eqref{eq:mainsystem-fa} and prove that this class is semi-normalized in the usual sense (see Theorem~\ref{prop:master-seminormalization}): the transformation component of each admissible transformation can be represented as the composition of the projection of an element of the usual equivalence group onto the space $(t,x,U)$ and a local point symmetry of the source system, where the group element maps the source system to the target system. At the same time, neither the general class nor classes $1_0$, $1_1$, $2_0$, $2_1$ and~3 are normalized in the usual sense, since some of their systems admit point symmetries that are not induced by elements of the corresponding usual equivalence groups.

Among the methods of group classification of classes of differential equations are the direct and algebraic methods. Within the direct method, systematic splitting of the determining equations with respect to the number of independent classifying conditions underlies the method of furcate splitting (see, e.g.,~\cite{OpanasenkoBoykoPopovych2020}). The algebraic approach is based on the study of subalgebras of the equivalence algebra; the generalized algebraic method additionally takes singular Lie symmetry extensions into account~\cite{Vaneeva-Bihlo-Popovych}. In this paper, we classify the second and third classes using the direct method, employing equivalence transformations to reduce the resulting families to canonical representatives.

Our strategy for the group classification of the general class consists in successively classifying the nine distinguished classes, each up to its own usual equivalence group. First, using the determining equations, we establish conditions under which systems from the class under consideration are equivalent to systems from classes with smaller numbers. For the remaining systems, we integrate the determining equations. For the systems thus excluded, we find the corresponding algebras $A^{\max}$ using the classification results for the preceding classes and the corresponding admissible transformations. In both cases, we normalize the arbitrary elements using equivalence transformations of the class under consideration. The results are presented in separate tables. The group classification of the first class was carried out in~\cite{voloshyn-serov-vaneeva}. In the course of further investigation, some inaccuracies in that classification were found; therefore, in Section~\ref{sec:class1-revised} we present revised canonical tables for the first class. The main focus of the present paper is on the second and third classes: we find their equivalence algebras and full usual equivalence groups, carry out their exhaustive group classification and separately consider systems equivalent to systems of classes with smaller numbers. The group classification of power-law systems of the third class was considered in~\cite{voloshyn3}. Here we refine and extend it, in particular by studying the equivalence of systems of the third class to systems of the first and second classes. Classes~4--9 will be considered in Part III.

The diffusion matrices of classes~1--3 are of the following forms, with $n\in\{0,1\}$ for the first two classes and $n\in\mathbb R$ for the third, $\varphi^{ab}=\varphi^{ab}(\omega)$, $a,b=1,2$:
\begin{enumerate}\itemsep=0pt
 \item[$1_n$.] $F = \mathrm{e}^{nu^1} \begin{pmatrix} \varphi^{11} & \varphi^{12} \\ \varphi^{21} & \varphi^{22} \end{pmatrix}, \quad \omega=u^2;$

 \item[$2_n$.] $F = \mathrm{e}^{n\frac{u^1}{u^2}} \begin{pmatrix} \varphi^{11} +\frac{u^1}{u^2}\varphi^{21} & \varphi^{12} +\frac{u^1}{u^2}\left(\varphi^{22} -\varphi^{11} \right)-\left(\frac{u^1}{u^2}\right)^2\varphi^{21} \\ \varphi^{21} & \varphi^{22} -\frac{u^1}{u^2}\varphi^{21} \end{pmatrix}, \quad \omega=u^2;$
 \item[3.] $F=|u^1|^n\begin{pmatrix}\varphi^{11}&u^1\varphi^{12}\\(u^1)^{-1}\varphi^{21}&\varphi^{22}\end{pmatrix},\quad\omega=u^2.$
\end{enumerate}
In all classes, we impose the condition $(\tr\Phi)(\det\Phi)\ne0$, where $\Phi=(\varphi^{ab})$.

Recall that, upon applying the Lie algorithm to system~\eqref{eq:mainsystem-fa}, the coefficients of the Lie symmetry vector field
\begin{gather}\label{eq:inf-operator-fa}
	X=\tau(t,x,U)\p_t+\xi(t,x,U)\p_x+\eta^a(t,x,U)\p_{u^a}
\end{gather}
satisfy the determining equations derived in~\cite{voloshyn-serov-vaneeva}:
\begin{align}
	&\tau_x=\tau_{u^a}=\xi_{u^a}=\eta^a_{u^bu^c}=0, \label{eq:def-system-fa1}\\
	&\eta^c f^{ab}_{u^c}+\left(\tau_t-2\xi_{x}\right)f^{ab}+\eta^c_{u^b}f^{ac}-\eta^a_{u^c}f^{cb}=0, \label{eq:def-system-fa2}\\
	&\eta^c_x\left(f^{ab}_{u^c}+f^{ac}_{u^b}\right)+2\eta^c_{xu^b}f^{ac}-\xi_{xx}f^{ab}+\delta_{ab}\xi_{t}=0, \label{eq:def-system-fa3}\\
	&\eta^a_t-\eta^b_{xx}f^{ab}=0, \label{eq:def-system-fa4}
\end{align}
where a subscript denotes differentiation with respect to the corresponding variable and $\delta_{ab}$ is the Kronecker delta. Equations~\eqref{eq:def-system-fa1} imply that the vector field~\eqref{eq:inf-operator-fa} is of the form
\begin{gather}\label{eq:inf-operator-reduced-fa}
	X=\tau(t)\p_t+\xi(t,x)\p_x+[\alpha^{ab}(t,x)u^b+\beta^a(t,x)]\p_{u^a},
\end{gather}
where $\tau$, $\xi$, $\alpha^{ab}$ and $\beta^a$ are arbitrary smooth functions of their arguments.

\numberwithin{equation}{section}
\section{Equivalence transformations}

We first describe the equivalence groupoid of the general class and establish its semi-normalization. On the basis of these transformation properties, we then find the equivalence algebras and groups of classes~$2_0$, $2_1$ and~3.

\subsection{Equivalence groupoid of the general class}

We apply the direct method to describe the equivalence groupoid of the general class~\eqref{eq:mainsystem-fa}. In particular, we establish that the transformation component of each admissible transformation is affine in the dependent variables.

\begin{theorem}\label{prop:finite-groupoid}
Let $F(U)$ and $\widetilde F(\widetilde U)$ be smooth diffusion matrices with $(\tr F)(\det F)\ne0$ and $(\tr\widetilde F)(\det\widetilde F)\ne0$. The transformation component of each admissible transformation between the corresponding systems~\eqref{eq:mainsystem-fa} is of the form
\begin{gather*}
 \widetilde t=T(t),\quad \widetilde x=X(t,x),\quad
 \widetilde U=V^1(t,x)U+V^0(t,x),\quad T_tX_x\det V^1\ne0.
\end{gather*}
Here $V^1=V^1(t,x)$ is a matrix-valued function of size $2\times2$ and $V^0=V^0(t,x)$ is a two-component vector function (a column vector). A transformation of this form maps the source system of class~\eqref{eq:mainsystem-fa} with diffusion matrix~$F$ to a system of the same class with diffusion matrix $\widetilde F$ if and only if the following relations hold:
\begin{align}
 &\widetilde F(V^1U+V^0)=\frac{X_x^2}{T_t}V^1F(V^1)^{-1},
 \label{eq:finite-admissible-principal}\\
 &\bigl(V^1F(V^1)^{-1}(V^1_xU+V^0_x)\bigr)_U
 +\left(V^1_x+\frac{X_{xx}}{X_x}V^1\right)F
 +\frac{X_t}{X_x}V^1=0,
 \label{eq:finite-admissible-linear}\\
 &V^1_tU+V^0_t-\frac{X_t}{X_x}(V^1_xU+V^0_x)
 -\frac{1}{X_x}\bigl(X_xV^1F(V^1)^{-1}(V^1_xU+V^0_x)\bigr)_x=0,
 \label{eq:finite-admissible-zero}
\end{align}
where, for a vector function $G=(G^1,G^2)^{\mathsf T}$, the notation $G_U$ stands for the Jacobian matrix $G_U=(\partial G^a/\partial u^b)_{a,b=1,2}$. In~\eqref{eq:finite-admissible-zero}, the partial derivative with respect to~$x$ is taken at fixed $U$.
\end{theorem}
\begin{proof}
First consider an arbitrary nondegenerate point transformation
$\widetilde t=T(t,x,U)$, $\widetilde x=X(t,x,U)$,
$\widetilde U=V(t,x,U)$. Here $T_U$ and~$X_U$ are row vectors, $V_U$ is a matrix of size $2\times2$, and $\widetilde U_{\widetilde t}$ and~$\widetilde U_{\widetilde x}$ are column vectors. By the chain rule,
\begin{gather*}
 D_t=(D_tT)D_{\widetilde t}+(D_tX)D_{\widetilde x},\quad
 D_x=(D_xT)D_{\widetilde t}+(D_xX)D_{\widetilde x}.
\end{gather*}
On the domain of prolongation of the point transformation, the determinant $J_*=D_tT D_xX-D_xT D_tX$ of this system is nonzero; hence
\[
 D_{\widetilde x}=\frac{(D_tT)D_x-(D_xT)D_t}{J_*}.
\]
Introduce the matrix
$H=V_U-\widetilde U_{\widetilde t}T_U-\widetilde U_{\widetilde x}X_U$.
Let us show that it is nonsingular. To the first and second columns of the Jacobian matrix of the point transformation
\[
 \begin{pmatrix}T_t&T_x&T_U\\ X_t&X_x&X_U\\ V_t&V_x&V_U\end{pmatrix}
\]
we add linear combinations of the columns corresponding to the variables $U$ with coefficients $u^a_t$ and~$u^a_x$, respectively. Then we subtract from the lower block of rows the first two rows multiplied by the columns $\widetilde U_{\widetilde t}$ and~$\widetilde U_{\widetilde x}$, respectively. Since
\[
 D_tV=\widetilde U_{\widetilde t}D_tT+\widetilde U_{\widetilde x}D_tX,\quad
 D_xV =\widetilde U_{\widetilde t}D_xT+\widetilde U_{\widetilde x}D_xX,
\]
we obtain the block triangular matrix
\[
 \begin{pmatrix}D_tT&D_xT&T_U\\D_tX&D_xX&X_U\\0&0&H\end{pmatrix}.
\]
Thus, the determinant of the Jacobian matrix of the point transformation equals $J_*\det H$, whence $\det H\ne0$.

Differentiating the above identities for $D_tV$ and~$D_xV$ with respect to~$U_t$ (at fixed $t$, $x$, $U$ and $U_x$), we have
\[
 (D_tT)\frac{\partial\widetilde U_{\widetilde t}}{\partial U_t}
 +(D_tX)\frac{\partial\widetilde U_{\widetilde x}}{\partial U_t} =H,\quad
 (D_xT)\frac{\partial\widetilde U_{\widetilde t}}{\partial U_t}
 +(D_xX)\frac{\partial\widetilde U_{\widetilde x}}{\partial U_t} =0.
\]
Hence
\[
 \frac{\partial\widetilde U_{\widetilde x}}{\partial U_t}
 =-\frac{D_xT}{J_*}H.
\]
Taking into account the expression for $D_{\widetilde x}$, the coefficient of $U_{tt}$ in the diffusion term $D_{\widetilde x}(\widetilde F\widetilde U_{\widetilde x})$ is $(D_xT/J_*)^2\widetilde F H$. The left-hand side of the transformed system contains only first-order derivatives. On the second-order jet space, the source system expresses $U_{xx}$ in terms of $U_t$, $U_x$ and~$U$ since $\det F\ne0$, and imposes no constraints on~$U_{tt}$ and~$U_{tx}$. As the matrices~$\widetilde F$ and~$H$ are nonsingular, splitting with respect to~$U_{tt}$ gives $D_xT=0$. This equality must hold for all values of $U_x$, so $T_x=T_U=0$, i.e., $\widetilde t=T(t)$, $T_t\ne0$.

For the moment, we allow $X$ and~$V$ to depend on $U$. Now
\[
 \widetilde U_{\widetilde x}=\frac{V_x+V_U U_x}{X_x+X_U U_x},\quad
 H=V_U-\widetilde U_{\widetilde x}X_U,\quad \det H\ne0,
\]
where $X_U$ is a row vector and $\widetilde U_{\widetilde x}$ is a column vector. From the identity for $D_tV$ we have
\[
 T_t\widetilde U_{\widetilde t}=V_t+V_U U_t
 -\widetilde U_{\widetilde x}(X_t+X_U U_t).
\]
After substituting $U_t=D_x(FU_x)$, the coefficient of $U_{xx}$ in the expression for $\widetilde U_{\widetilde t}$ is $HF/T_t$. On the other hand, $D_{\widetilde x}=(X_x+X_UU_x)^{-1}D_x$ and
\[
 \frac{\partial\widetilde U_{\widetilde x}}{\partial U_x}
 =\frac{H}{X_x+X_UU_x}.
\]
Hence the coefficient of $U_{xx}$ in the transformed diffusion term is $(X_x+X_UU_x)^{-2}\widetilde F(V)H$. Equating these coefficients, we obtain
\begin{equation}\label{eq:groupoid-general-principal}
 T_t\widetilde F(V)=(X_x+X_U U_x)^2 H F(U)H^{-1}.
\end{equation}
Taking the trace of~\eqref{eq:groupoid-general-principal} yields
\begin{equation}\label{eq:groupoid-trace-test}
 T_t\tr\widetilde F(V)=(X_x+X_U U_x)^2\tr F(U).
\end{equation}
The left-hand side does not depend on $U_x$, whereas, in view of $\tr F\ne0$, the right-hand side can be independent of arbitrary~$U_x$ only if $X_U=0$. Therefore, $\widetilde x=X(t,x)$, with $X_x\ne0$. Moreover, $H=V_U$ and~$\det V_U\ne0$.

Thus,
\[
 \widetilde F(V)=\frac{X_x^2}{T_t}V_U F(V_U)^{-1},\quad
 \widetilde U_{\widetilde x}=\frac{V_x+V_U U_x}{X_x}.
\]
From this we obtain the expression for the transformed diffusion flux
\[
 \widetilde F(V)\widetilde U_{\widetilde x}
 =\frac{X_x}{T_t}\bigl(V_U F U_x+V_U F(V_U)^{-1}V_x\bigr).
\]
Substituting this expression and that for $T_t\widetilde U_{\widetilde t}$ into the transformed system, we take into account that $D_{\widetilde x}=X_x^{-1}D_x$. In the left-hand side, after substituting $U_t=D_x(FU_x)$, the only term quadratic in~$U_x$ is $V_U u_x^b F_{u^b}U_x$ (after multiplying the system by~$T_t$). In the right-hand side the quadratic terms are $V_U u_x^b F_{u^b}U_x+u_x^b(V_U)_{u^b}FU_x$, which arise upon differentiating $V_U F U_x$. Cancelling the common term, we have
\[
 u_x^b(V_U)_{u^b}FU_x=0
\]
for all values of $U_x$ (summation over the repeated index~$b$ is understood). For each component $V^a$ the Hessian matrix $S^a=V^a_{UU}$ is symmetric, and the last equality means that $U_x^{\mathsf T}S^aFU_x=0$ for all values of $U_x$. Hence
\begin{equation}\label{eq:groupoid-hessian-test}
 S^aF+F^{\mathsf T}S^a=0,\quad a=1,2.
\end{equation}
Indeed, if $F=\left(\begin{smallmatrix}a&b\\c&d\end{smallmatrix}\right)$ and
$S=\left(\begin{smallmatrix}r&z\\z&w\end{smallmatrix}\right)$,
then $SF+F^{\mathsf T}S=0$ is equivalent to the system
\[
 \begin{pmatrix}
 2a&2c&0\\ b&a+d&c\\ 0&2b&2d
 \end{pmatrix}
 \begin{pmatrix}r\\z\\w\end{pmatrix}=0.
\]
The determinant of its matrix equals
$4(a+d)(ad-bc)=4(\tr F)(\det F)\ne0$.
Consequently, $S^1=S^2=0$, i.e., $D_U^2V=0$. Integrating with respect to~$U$, we obtain
\[
 V(t,x,U)=V^1(t,x)U+V^0(t,x),\quad \det V^1\ne0.
\]
Thus, the form of the transformation component of an admissible transformation is established. Substituting $V=V^1U+V^0$, $H=V^1$ and $X_U=0$ into~\eqref{eq:groupoid-general-principal} gives
\eqref{eq:finite-admissible-principal}.

For the resulting form of the transformation, we have
\begin{align*}
 \widetilde U_{\widetilde x}
 &=\frac{V^1U_x+V^1_xU+V^0_x}{X_x},\\
 T_t\widetilde U_{\widetilde t}
 &=V^1U_t+V^1_tU+V^0_t-\frac{X_t}{X_x}(V^1U_x+V^1_xU+V^0_x).
\end{align*}
From relation~\eqref{eq:finite-admissible-principal} we obtain the expression for the transformed diffusion flux
\[
 \widetilde F(\widetilde U)\widetilde U_{\widetilde x}
 =\frac{X_x}{T_t}\bigl(V^1FU_x+V^1F(V^1)^{-1}(V^1_xU+V^0_x)\bigr).
\]
Substituting these expressions into the transformed system
$\widetilde U_{\widetilde t}=D_{\widetilde x}(\widetilde F\widetilde U_{\widetilde x})$
and taking into account that $D_{\widetilde x}=X_x^{-1}D_x$ and $U_t=D_x(FU_x)$, we cancel the terms $V^1U_t$ and obtain
\begin{align*}
 &V^1_tU+V^0_t-\frac{X_t}{X_x}(V^1U_x+V^1_xU+V^0_x)\\
 &\quad=\left(V^1_x+\frac{X_{xx}}{X_x}V^1\right)FU_x
 +\frac{1}{X_x}D_x\bigl(X_xV^1F(V^1)^{-1}(V^1_xU+V^0_x)\bigr).
\end{align*}
Since $D_x=\p_x+u^a_x\p_{u^a}$ on functions of $t$, $x$ and $U$, we expand the last total derivative:
\begin{align*}
 &V^1_tU+V^0_t-\frac{X_t}{X_x}(V^1U_x+V^1_xU+V^0_x)\\
 &\quad=\left(\bigl(V^1F(V^1)^{-1}(V^1_xU+V^0_x)\bigr)_U
 +\left(V^1_x+\frac{X_{xx}}{X_x}V^1\right)F\right)U_x
 \\ &\qquad +\frac{1}{X_x}\bigl(X_xV^1F(V^1)^{-1}(V^1_xU+V^0_x)\bigr)_x.
\end{align*}
Splitting this equality with respect to the components of $U_x$ yields \eqref{eq:finite-admissible-linear}, and the term independent of these components gives
\eqref{eq:finite-admissible-zero}.
Conversely, if relations~\eqref{eq:finite-admissible-principal}--\eqref{eq:finite-admissible-zero} hold, the last equality is an identity, and hence the transformed system holds on solutions of the source system. This proves sufficiency.
\end{proof}

\subsection{Semi-normalization of the general class}

\begin{theorem}\label{prop:master-seminormalization}
The general class of diffusion systems~\eqref{eq:mainsystem-fa} is semi-normalized in the usual sense. In other words, the transformation component of each admissible transformation of this class can be represented in the form $\mathcal T=\pi(g)\circ S$, where $g$ is an element of the usual equivalence group of class~\eqref{eq:mainsystem-fa} mapping the source system to the target system, $\pi(g)$ is its projection onto the space $(t,x,U)$, and $S$ is a local point symmetry of the source system.
\end{theorem}
\begin{proof}
Denote the source and target systems by $\mathcal E_F$ and~$\mathcal E_{\widetilde F}$, respectively. Let
$\mathcal T\colon \mathcal E_F\to\mathcal E_{\widetilde F}$
be the transformation component of an arbitrary admissible transformation. We use the definition of semi-normalization in~\cite[\S~3.1,
Definition~10]{PopovychKunzingerEshraghi2010}. By Theorem~\ref{prop:finite-groupoid},
\[
 \widetilde t=T(t),\quad
 \widetilde x=X(t,x),\quad
 \widetilde U=V^1(t,x)U+V^0(t,x),
\]
and the identity
\eqref{eq:finite-admissible-principal}.

Fix a point $(t_0,x_0)$ in the local domain of the transformation and set
\[
 V^1_0=V^1(t_0,x_0),\quad V^0_0=V^0(t_0,x_0),\quad
 \kappa_0=\frac{X_x(t_0,x_0)^2}{T_t(t_0)}\ne0.
\]
On the corresponding common domain of the dependent variables, equality~\eqref{eq:finite-admissible-principal} remains an identity in~$U$. Since $F$ and $\widetilde F$ do not explicitly depend on $t$ and $x$, after fixing $(t_0,x_0)$ it takes the form
\begin{equation}\label{eq:semi-normal-frozen}
 \widetilde F(V^1_0U+V^0_0)=\kappa_0V^1_0F(U)(V^1_0)^{-1}.
\end{equation}
Here $V^1_0$, $V^0_0$ and~$\kappa_0$ are constants.

Construct an element $g_0$ of the usual equivalence group of the general class with the projection
\[
 \pi(g_0)\colon \ \widehat t=T(t_0)+\kappa_0^{-1}(t-t_0),\quad
 \widehat x=X(t_0,x_0)+x-x_0,\quad \widehat U=V^1_0U+V^0_0.
\]
Indeed, for transformations
$\widehat t=\alpha t+\beta$,
$\widehat x=\gamma x+\delta$,
$\widehat U=V^1_0U+V^0_0$ with nonzero $\alpha$, $\gamma$ and $\det V^1_0$, the transformation rule for the diffusion matrix is
\[
 \widehat F(V^1_0U+V^0_0)
 =\frac{\gamma^2}{\alpha}V^1_0F(V^1_0)^{-1}.
\]
For $\alpha=\kappa_0^{-1}$ and $\gamma=1$, this is precisely equality~\eqref{eq:semi-normal-frozen}. Thus, $g_0$ maps $\mathcal E_F$ to $\mathcal E_{\widetilde F}$ itself, not merely to some system of the same class. The images of the base point under $\pi(g_0)$ and~$\mathcal T$ coincide.

If necessary, restrict the local domains so that the composition $\pi(g_0)^{-1}\circ\mathcal T$ is defined. Since both point transformations $\mathcal T$ and $\pi(g_0)$ map the same system $\mathcal E_F$ to the same system $\mathcal E_{\widetilde F}$, the composition
\[
 \mathcal E_F\xrightarrow{\ \mathcal T\ }
 \mathcal E_{\widetilde F}
 \xrightarrow{\ \pi(g_0)^{-1}\ }\mathcal E_F
\]
is a symmetry transformation of the source system. Hence
\[
 S:=\pi(g_0)^{-1}\circ\mathcal T\in\operatorname{Sym}(\mathcal E_F)
\]
is its local point symmetry. Thus,
$\mathcal T=\pi(g_0)\circ S$.
Since $\mathcal T$ was arbitrary, this decomposition proves the semi-normalization of the class.
\end{proof}

\subsection{Equivalence groups and algebras of classes \texorpdfstring{$\boldsymbol{2_0}$}{2\_0} and \texorpdfstring{$\boldsymbol{2_1}$}{2\_1}}

For each fixed value of $n\in\{0,1\}$, denote the usual equivalence group and algebra of class~$2_n$ by $G_{2,n}^{\sim}$ and $A_{2,n}^{\sim}$, respectively, and the kernel of its maximal Lie invariance algebras by $A_{2,n}^{\cap}$. The arbitrary elements of class~$2_n$ are four functions $\varphi^{ab}(\omega)$, where $\omega=u^2$ and $\Phi=(\varphi^{ab})$. The usual equivalence group of class~$2_n$ relative to the general class~\eqref{eq:mainsystem-fa} is called a conditional equivalence group (see~\cite[Definition~6]{PopovychKunzingerEshraghi2010}).

\begin{theorem}\label{prop:equiv}
The full usual equivalence group $G_{2,n}^{\sim}$ of class~$2_n$ consists of the transformations
\begin{equation}\label{tr-2}
\begin{gathered}
 \tilde t=l_0t+s_0,\quad \tilde x=l_1x+s_1,\quad
 \tilde U=V^1U+V^0,\quad \tilde\omega=p_{22}\omega,\quad
 \tilde\Phi(\tilde\omega)=\mu R(\omega)\Phi(\omega)R(\omega)^{-1},\\
 V^1=\M{p_{11}}{p_{12}}{0}{p_{22}},\quad
 V^0=\begin{pmatrix}q_1\\0\end{pmatrix},\quad
 R(\omega)=\M{p_{11}}{-q_1/\omega}{0}{p_{22}},\\
 \mu=\frac{l_1^2}{l_0}\exp\left(-n\left(\frac{p_{12}}{p_{22}}+\frac{q_1}{\tilde\omega}\right)\right).
\end{gathered}
\end{equation}
Here all parameters are constants, $l_0l_1p_{11}p_{22}\ne0$ and $n(p_{11}-p_{22})=0$.
\end{theorem}
\begin{proof}
By Theorem~\ref{prop:finite-groupoid}, the transformation component of an arbitrary admissible transformation is of the form
\[
\tilde t=T(t),\quad \tilde x=X(t,x),\quad
\tilde U=V^1(t,x)U+V^0(t,x),\quad T_tX_x\det V^1\ne0.
\]
For a usual equivalence transformation, these functions do not depend on the arbitrary elements. Therefore, relation \eqref{eq:finite-admissible-linear} must hold for all matrices $\Phi=(\varphi^{ab})$ of the second class. Write the diffusion matrix of the second class in the form
\[
 F=\mathrm{e}^{nz}M\Phi(\omega)M^{-1},\quad
 z=u^1/u^2,\quad \omega=u^2,\quad M=E_2+zE_{12},
\]
where $E_2$ is the identity matrix of size $2\times2$, $E_{ab}$ are the matrix units (the only nonzero entry of $E_{ab}$ is one and is in position $(a,b)$), $M^{-1}=E_2-zE_{12}$. The only term in~\eqref{eq:finite-admissible-linear} containing $\dot\Phi$ is the summand
$\mathrm{e}^{nz}V^1M\dot\Phi M^{-1}(V^1)^{-1}(V^1_xU+V^0_x)$
in the second column of the matrix
$\bigl(V^1F(V^1)^{-1}(V^1_xU+V^0_x)\bigr)_U$.
Since the entries of $\dot\Phi$ are arbitrary and the matrices~$M$ and~$V^1$ are nonsingular, we have $V^1_xU+V^0_x=0$ for all $U$, whence $V^1_x=0$ and $V^0_x=0$. The remainder of relation~\eqref{eq:finite-admissible-linear}, after multiplication from the left by $(V^1)^{-1}$ and by~$X_x$, gives $X_{xx}F+X_tE_2=0$. The arbitrariness of the values of $\Phi$ at a fixed point implies $X_{xx}=X_t=0$. From~\eqref{eq:finite-admissible-zero} we now obtain $V^1_t=V^0_t=0$, and from~\eqref{eq:finite-admissible-principal} and the autonomy of both diffusion matrices, we obtain $T_{tt}=0$. Thus, $\tilde t=l_0t+s_0$, $\tilde x=l_1x+s_1$, $\tilde U=V^1U+V^0$, where all parameters are constants, and
$\tilde F(V^1U+V^0)=\varkappa V^1F(V^1)^{-1}$, $\varkappa=l_1^2/l_0$.

For arbitrary matrices of the second class, the following identity holds:
\begin{equation}\label{eq:equiv-characteristic}
 u^2 F_{u^1}=nF+[E_{12},F].
\end{equation}
This identity characterizes the dependence of the diffusion matrix on the first dependent variable. Substitute $\tilde F(V^1U+V^0)=\varkappa V^1F(V^1)^{-1}$ into the corresponding identity for $\tilde F$. The coefficient of the arbitrary matrix~$\dot\Phi$ on its left-hand side contains the factor $\tilde u^2((V^1)^{-1})_{21}$, whereas the right-hand side contains no derivatives of~$\Phi$. Therefore, $((V^1)^{-1})_{21}=0$, i.e., $(V^1)_{21}=0$.

Then $V^1=\left(\begin{smallmatrix}a&b\\0&d\end{smallmatrix}\right)$, $V^0=(q_1,q_2)^{\mathsf T}$ and $\tilde u^2=du^2+q_2$. We have $\partial_{\tilde u^1}=a^{-1}\partial_{u^1}$ and $V^1E_{12}(V^1)^{-1}=(a/d)E_{12}$. Applying identity~\eqref{eq:equiv-characteristic} to~$\tilde F$ and using the transformation rule for the diffusion matrix, we obtain
\[
 n\left(\frac{du^2+q_2}{au^2}-1\right)\tilde F
 +\frac{q_2}{du^2}[E_{12},\tilde F]=0.
\]
Taking the trace and using $\tr\tilde F\ne0$, we find that the coefficient of $\tilde F$ vanishes. Since the commutator $[E_{12},\tilde F]$ does not vanish identically in the arbitrary elements, we have $q_2=0$. Hence $n(a-d)=0$. Thus, the dependent variables are transformed precisely according to formulas~\eqref{tr-2}. To find the transformation rule for the arbitrary elements, substitute the matrix representation $F$ into equality $\tilde F=\varkappa V^1F(V^1)^{-1}$:
\[
 \tilde\Phi(\tilde\omega)=\varkappa\,\mathrm{e}^{n(z-\tilde z)}
 (\tilde M^{-1}V^1M)\Phi(\omega)(\tilde M^{-1}V^1M)^{-1},
\]
where $\tilde z=\tilde u^1/\tilde u^2$ and $\tilde M=E_2+\tilde zE_{12}$. We directly obtain $\tilde M^{-1}V^1M=R(\omega)$ and $n(z-\tilde z)=-n(p_{12}/p_{22}+q_1/\tilde\omega)$, taking into account the condition $n(p_{11}-p_{22})=0$. Thus, we obtain the transformation rule for $\Phi$ presented in~\eqref{tr-2}, which also proves sufficiency of the conditions obtained.
\end{proof}

The identity component of the group $G_{2,n}^{\sim}$ (the group of continuous equivalence transformations) consists of transformations~\eqref{tr-2} with positive parameters $l_0$, $l_1$, $p_{11}$ and $p_{22}$. Together with this component, the full group is generated by reflections in~$t$ (with $\Phi$ replaced by~$-\Phi$), in~$x$, and independent reflections in~$u^1$ and $u^2$ for $n=0$ or a simultaneous reflection in~$u^1$ and $u^2$ for $n=1$, with the corresponding action on~$\Phi$ given by formula~\eqref{tr-2}.

Introduce the notation
\[
 D_1:=t\p_t-\varphi^{ab}\p_{\varphi^{ab}},\quad
 D_2:=x\p_x+2\varphi^{ab}\p_{\varphi^{ab}}.
\]
\begin{corollary}\label{thm:equiv-2}
For each $n\in\{0,1\}$, the basis of the equivalence algebra $A_{2,n}^{\sim}$ of class~$2_n$ includes the vector fields
\begin{gather*}
\p_t,\quad \p_x,\quad D_1,\quad D_2,\quad u^1\p_{u^1}+u^2\p_{u^2},\quad
u^2\p_{u^1}-n\varphi^{ab}\p_{\varphi^{ab}},\\[1mm]
\p_{u^1}+\frac{1}{\omega}\Bigl[\varphi^{21}(\p_{\varphi^{22}}-\p_{\varphi^{11}})
-(\varphi^{22}-\varphi^{11})\p_{\varphi^{12}}-n\varphi^{ab}\p_{\varphi^{ab}}\Bigr].
\end{gather*}
For $n=1$ these fields form a basis of the equivalence algebra, whereas for $n=0$ one more basis vector field is added:
\[
u^1\p_{u^1}+\varphi^{12}\p_{\varphi^{12}}-\varphi^{21}\p_{\varphi^{21}}.
\]
\end{corollary}

\subsection{Equivalence group and algebra of class 3}

On a domain where $u^1\ne0$, write the diffusion matrix of the third class in the form
\begin{equation}\label{eq:c3}
 F=|u^1|^nM_3(u^1)\Phi(u^2)M_3(u^1)^{-1},\quad M_3(u^1)=\diag(u^1,1),\quad n\in\mathbb R.
\end{equation}
Denote by $G_3^\sim$ the full usual equivalence group of the third class, whose arbitrary elements are $n$ and~$\Phi$.
\begin{theorem}\label{thm:eq3}
The group~$G_3^\sim$ consists of the transformations
\begin{gather}\label{eq:eq3}
 \tilde t=l_0t+s_0,\quad \tilde x=l_1x+s_1,\quad
 \tilde u^1=au^1,\quad \tilde u^2=du^2+q_2,
\\ \label{eq:phi3}
 \tilde n=n,\quad \tilde\omega=d\omega+q_2,\quad
 \widetilde\Phi(\tilde\omega)=\varkappa |a|^{-n}\diag(1,d)\Phi(\omega)\diag(1,d)^{-1}.
\end{gather}
Here $\varkappa=l_1^2/l_0$, all parameters are constants and $l_0l_1ad\ne0$.
\end{theorem}
\begin{proof}
The proof is analogous to that of Theorem~\ref{prop:equiv}; we indicate the main differences. In relation~\eqref{eq:finite-admissible-linear}, the term containing $\dot\Phi$ in the second column of the corresponding Jacobian matrix has the form
\[
 |u^1|^n V^1 M_3\dot\Phi M_3^{-1}(V^1)^{-1}(V^1_xU+V^0_x).
\]
Splitting with respect to the entries of $\dot\Phi$ gives $V^1_x=V^0_x=0$. Further, as for the second class, the admissibility conditions imply $X_{xx}=X_t=0$, $V^1_t=V^0_t=0$ and $T_{tt}=0$. Thus, the transformation has the form
\begin{equation}\label{eq:law3}
 \tilde t=l_0t+s_0,\quad \tilde x=l_1x+s_1,\quad \tilde U=PU+Q,\quad
 \tilde F(PU+Q)=\varkappa PF(U)P^{-1}.
\end{equation}
Matrices~\eqref{eq:c3} are characterized by the identity
\[
 u^1 F_{u^1}=nF+[E_{11},F].
\]
Substitute~\eqref{eq:law3} into the corresponding identity for $\tilde F$. Splitting with respect to~$\dot\Phi$ gives $(P^{-1})_{21}=0$, i.e., $P=\left(\begin{smallmatrix} a& b\\ 0& d\end{smallmatrix}\right)$. For $Q=(q_1,q_2)^{\mathsf T}$, after conjugation by the matrix~$P^{-1}$, we obtain
\[
 n\frac{au^1+b u^2+q_1}{au^1}F-\tilde nF+
 \left[\frac{au^1+b u^2+q_1}{au^1}E_{11}-P^{-1}E_{11}P,F\right]=0.
\]
Since $F$ ranges over an open set of matrices at a fixed point, the trace of this equality gives a zero coefficient of $F$, and the matrix in the commutator must be scalar. Comparing its diagonal and off-diagonal entries, we have $b=q_1=0$, $\tilde n=n$. This implies~\eqref{eq:eq3}. Substitution into~\eqref{eq:law3} gives~\eqref{eq:phi3}, which also proves sufficiency of the resulting conditions.
\end{proof}

The identity component of the group~$G_3^\sim$ consists of transformations~\eqref{eq:eq3} and~\eqref{eq:phi3} with positive parameters $l_0$, $l_1$, $a$ and $d$. Together with this component, the full group is generated by independent reflections in~$t$, $x$, $u^1$ and~$u^2$, with the action on~$\Phi$ given by formula~\eqref{eq:phi3}.

\begin{corollary}
A basis of the equivalence algebra $A_3^\sim$ consists of the vector fields
\[
 \p_t,\quad\p_x,\quad D_1,\quad D_2,\quad
 u^1\p_{u^1}-n\varphi^{ab}\p_{\varphi^{ab}},\quad
 \p_{u^2},\quad u^2\p_{u^2}-\varphi^{12}\p_{\varphi^{12}}+\varphi^{21}\p_{\varphi^{21}}.
\]
\end{corollary}
These fields are obtained by differentiating transformations~\eqref{eq:eq3} and~\eqref{eq:phi3} with respect to the parameters at the identity element of the group.

Note that semi-normalization does not imply normalization. The usual equivalence group of the general class has constant affine parameters. The same holds for classes~$1_n$, $2_n$ and~3. For $2_n$ and~3, this was established in Theorems~\ref{prop:equiv} and~\ref{thm:eq3}. For $1_n$, where $F=\mathrm{e}^{nu^1}\Phi(u^2)$, splitting \eqref{eq:finite-admissible-linear} with respect to the arbitrary matrix~$\dot\Phi$ gives $V^1_xU+V^0_x=0$ for all $U$, i.e., $V^1_x=V^0_x=0$. Splitting the remainder of this equation with respect to~$F$ yields $X_{xx}=X_t=0$. From~\eqref{eq:finite-admissible-zero} we obtain $V^1_t=V^0_t=0$, and from~\eqref{eq:finite-admissible-principal} and the autonomy of the diffusion matrices,
$T_{tt}=0$.

The system with $F=E_2$ belongs to the general class, class~$1_0$ and the third class for $n=0$. It admits the point symmetry $\tilde t=t$, $\tilde x=x$, $\tilde U=U+(x,0)^{\mathsf T}$, which is not induced by an element of any of the corresponding usual equivalence groups since its $V^0$ depends on $x$. For class~$2_0$, one can give an example of a system that is not even equivalent to any system of the first class:
\[
 F=(u^2)^{-4/3}\begin{pmatrix}-3&1+4u^1/u^2\\0&1\end{pmatrix}
 \quad (u^2>0).
\]
This matrix corresponds to case~8 of Table~\ref{2tab1}. It is homogeneous of degree $-4/3$ and satisfies $(FU)_U=-F/3$. Hence the admissibility conditions of Theorem~\ref{prop:finite-groupoid} imply that the corresponding system admits the local point symmetries
\[
 \tilde t=t,\quad \tilde x=\frac{x}{1-\varepsilon x},\quad
 \tilde U=(1-\varepsilon x)^3U,
\]
where $1-\varepsilon x>0$. For $\varepsilon\ne0$ these transformations are not induced by elements of $G_{2,0}^{\sim}$. The inequivalence of this system to systems of the first class follows from the criterion proved in Proposition~\ref{prop:c2-class1-overlap-complete}. For class~$1_1$, an example is the operator $xQ_\varepsilon$ from case~5 of Table~\ref{t2}, and for $2_1$, the operator~$x^2\p_x-3xI$ from case~2 of Table~\ref{2tab2}. The coefficients of $\p_{u^a}$ in these operators depend nontrivially on $x$; hence the operators do not belong to the projections of the corresponding equivalence algebras, and their one-parameter groups are not induced by elements of the respective usual equivalence groups. Thus, neither the general class nor any of classes~$1_0$, $1_1$, $2_0$, $2_1$ and~3 is normalized in the usual sense.

\section{Revised group classification results for the first class}
\label{sec:class1-revised}

In accordance with our successive classification strategy, we first present the revised results for the first class obtained by revisiting the classification in~\cite{voloshyn-serov-vaneeva}. This enables us to subsequently single out cases of the second class inequivalent to systems of the first class. The full equivalence groups of classes~$1_n$ are given in~\cite{voloshyn-serov-vaneeva}.

Tables~\ref{t1} and~\ref{t2} correspond to Tables~2 and~3 of Theorem~6 of the corrected version of Part I~\cite{voloshyn-serov-vaneeva}
(\href{https://arxiv.org/abs/2611.32136v1}{arXiv:2611.32136v1}, \S5).
Compared with the journal publication, the list of cases of Lie symmetry extension, the corresponding bases, the conditions on parameters and the normalization of representatives have been revised. The proof of completeness of the revised classification is given in the indicated version of the preprint and is not repeated here. The classification cases are presented up to the full equivalence groups of the corresponding classes. For the classification of the general class, transformations of its equivalence group can additionally be used. In particular, in case~1 of Table~\ref{t1}, an interchange of the dependent variables and a scaling of $t$ allow one to restrict $0<|\lambda|<1$. In case~4 of that table, for $\eta>0$ the system reduces to case~1 with $\lambda=(1-\sqrt\eta)/(1+\sqrt\eta)$, and for $\eta=0$ to case~2. For $\eta<0$ the diffusion matrix has complex eigenvalues. Systems with matrices $F=\mathrm{e}^{u^1}\varLambda$ in cases~1--3 of Table~\ref{t2} reduce to systems in Table~\ref{t1} by interchanging the dependent variables and subsequently applying equivalence transformations of class~$1_0$. We do not use these additional reductions in the tables of the individual classes.

In the tables of this section, $G_{1,n}^\sim$ and $A_{1,n}^\cap$ denote the full equivalence group and the kernel of the maximal Lie invariance algebras of class~$1_n$, respectively. Here $\dot\varphi^{ab}=d\varphi^{ab}/du^2$, and $\lambda_{ab}$, $p$, $s$, $a$, $m$, $\eta$ and $\lambda$ are real constants. Conditions marked $\bmod G_{1,n}^\sim$ specify the choice of a representative rather than additional restrictions on the original system. Throughout the paper, inequalities excluding particular functional forms are understood as nonidentity of the corresponding functions, whereas regularity conditions must hold at every point of the domain. In more general cases of the classification tables, we do not repeat restrictions excluding more special cases of Lie symmetry extension. If, up to the relevant equivalence group, a system belongs to a more special case, its algebra $A^{\max}$ is determined by that case.

Case~0 in Tables~\ref{t1}--\ref{2tab2} corresponds to the kernel of the maximal Lie invariance algebras of the respective class; case~0 in Table~\ref{tab:c2-class1-owned} gives the common algebra for systems in the intersection of classes~$2_0$ and~$1_0$.

Denote $I:=u^a\p_{u^a}$, and for systems with a constant diffusion matrix $F=C$ put $Q_1:=(C^{-1}U)^a\p_{u^a}$. Then
\[
 G:=t\p_x-\tfrac12xQ_1,\quad \Pi:=t^2\p_t+tx\p_x-\tfrac14x^2Q_1-\tfrac12tI.
\]
$AG_2(1,1)$ is the generalized Galilei algebra with basis $\p_t$, $D-\tfrac12I$, $\Pi$, $\p_x$, $G$, $Q_1$. The scalar analogues of these operators for the heat equation are given in~\cite[Section~2]{kova2023b}.

\par
\begingroup
\small
\setlength{\tabcolsep}{2.5pt}\renewcommand{\arraystretch}{1.2}
\begin{longtable}{|>{\raggedright\arraybackslash}p{6mm}|>{\raggedright\arraybackslash}p{50mm}|>{\raggedright\arraybackslash}p{49mm}|>{\raggedright\arraybackslash}p{45mm}|}
	\captionsetup{width=\textwidth}
	\caption{Group classification of systems of diffusion equations of class $1_0$} \label{t1} \\
	\hline
	No. & $\varphi^{ab}$ & Basis of $A^{\max}$ & Conditions \\
	\hline
	\endfirsthead
	\hline
	No. & $\varphi^{ab}$ & Basis of $A^{\max}$ & Conditions \\
	\hline
	\endhead
	\hline
	\endfoot
0 &
 arbitrary &
 $A_{1,0}^{\cap}=\langle A^{\cap}, \ \p_{u^1}\rangle$ &
 $\varphi^{22}\ne-\varphi^{11}$,\par
 $\varphi^{11}\varphi^{22}\ne\varphi^{12}\varphi^{21}$\\
\hline
1 &
 $\varphi^{11}=1$, $\varphi^{12}=0$,\par
 $\varphi^{21}=0$, $\varphi^{22}=\lambda$ &
 $AG_2(1,1)$ with $Q_1:=u^1\p_{u^1}+\lambda^{-1}u^2\p_{u^2}$,\par
 $u^1\p_{u^1}, \, \beta^a(t,x)\p_{u^a}$ &
 $\lambda\notin\{-1,0,1\}$,\par
 $\beta^1_t=\beta^1_{xx}$,\par
 $\beta^2_t=\lambda\beta^2_{xx}$\\
\hline
2 &
 $\varphi^{11}=1$, $\varphi^{12}=1$,\par
 $\varphi^{21}=0$, $\varphi^{22}=1$ &
 $AG_2(1,1)$ with $Q_1:=I-u^2\p_{u^1}$,\par
 $u^2\p_{u^1}, \, \beta^a(t,x)\p_{u^a}$ &
 $\beta^1_t=\beta^1_{xx}+\beta^2_{xx}$,\par
 $\beta^2_t=\beta^2_{xx}$\\
\hline
3 &
 $\varphi^{11}=1$, $\varphi^{12}=0$,\par
 $\varphi^{21}=0$, $\varphi^{22}=1$ &
 $AG_2(1,1)$ with $Q_1:=I$,\par
 $u^1\p_{u^1}, \, u^2\p_{u^1},$\par $u^1\p_{u^2}, \, \beta^a(t,x)\p_{u^a}$ &
 $\beta^a_t=\beta^a_{xx}$\\
\hline
4 &
 $\varphi^{11}=1,\quad \varphi^{12}=\eta$,\par
 $\varphi^{21}=1,\quad\varphi^{22}=1$ &
 $AG_2(1,1)$ with $Q_1:=\dfrac{(u^1-\eta u^2)\p_{u^1}+(u^2-u^1)\p_{u^2}}{1-\eta}$,\par
 $J_\eta:=\eta u^2\p_{u^1}+u^1\p_{u^2},$\par
 $\beta^a(t,x)\p_{u^a}$ &
 $\eta\in\mathbb R\setminus\{1\}$,\par
 $\beta^1_t=\beta^1_{xx}+\eta\beta^2_{xx}$,\par
 $\beta^2_t=\beta^1_{xx}+\beta^2_{xx}$\\
\hline
5 &
 $\varphi^{11}=0, \ \varphi^{12}\text{ arbitrary}$,\par
 $\varphi^{21}=\lambda_{21}, \ \varphi^{22}\text{ arbitrary}$ &
 $A_{1,0}^{\cap}, \ x\p_{u^1}$ &
 $\varphi^{22}\ne0 ,\ 
  \lambda_{21}\varphi^{12}\ne0$,\par
 $(\dot\varphi^{12},\dot\varphi^{22})\ne (0,0)$;\par
 $\lambda_{21}=1\bmod G_{1,0}^\sim$\\
\hline
6 &
 $\varphi^{11}=\lambda_{11}, \ \varphi^{12}\text{ arbitrary}$,\par
 $\varphi^{21}=0, \ \varphi^{22}\text{ arbitrary}$ &
 $A^{\cap}, \ \beta^1(t,x)\p_{u^1}$ &
 $\varphi^{22}\ne-\lambda_{11},\
 \lambda_{11}\varphi^{22}\ne0$,\par
 $\beta^1_t=\lambda_{11}\beta^1_{xx}$,\par
 $(\dot\varphi^{12},\dot\varphi^{22})\ne (0,0)$;\par
 $\lambda_{11}=1\bmod G_{1,0}^\sim$\\
\hline
7 &
 $\varphi^{11}\text{ arbitrary}, \ \varphi^{12}=0$,\par
 $\varphi^{21}=0, \ \varphi^{22}\text{ arbitrary},$ \par $(\varphi^{11}=\varphi^{22})$ &
 $A_{1,0}^{\cap}, \ u^1\p_{u^1}, \ u^2\p_{u^1}$ &
 $\varphi^{11}\ne0$,\par
 $\dot\varphi^{11}\ne 0$\\
\hline
8 &
 $\varphi^{11}=\lambda_{11}(u^2)^p, \ \varphi^{12}=0$,\par
 $\varphi^{21}=0, \ \varphi^{22}=\lambda_{11}(u^2)^p$ &
 $A_{1,0}^{\cap}, \ px\p_x+2I, \ u^1\p_{u^1}, \ u^2\p_{u^1}$ &
 $\lambda_{11}\ne0 ,\ 
  p\notin\{0,-2\}$;\par
 $\lambda_{11}=1\bmod G_{1,0}^\sim$\\
\hline
9 &
 $\varphi^{11}=\lambda_{11}\mathrm{e}^{pu^2}, \ \varphi^{12}=0$,\par
 $\varphi^{21}=0, \ \varphi^{22}=\lambda_{11}\mathrm{e}^{pu^2}$ &
 $A_{1,0}^{\cap}, \ px\p_x+2\p_{u^2}, \ u^1\p_{u^1}, \ u^2\p_{u^1}$ &
 $\lambda_{11}\ne0,\ 
  p\ne0$;\par
 $\lambda_{11}=p=1\bmod G_{1,0}^\sim$\\
\hline
10 &
 $\varphi^{11}=\lambda_{11}(u^2)^{-2}, \ \varphi^{12}=0$,\par
 $\varphi^{21}=0, \ \varphi^{22}=\lambda_{11}(u^2)^{-2}$ &
 $A_{1,0}^{\cap}, \ -x\p_x+I, \ u^1\p_{u^1}, \ u^2\p_{u^1},$\par
 $xu^2\p_{u^1}$ &
 $\lambda_{11}\ne0$;\par
 $\lambda_{11}=1\bmod G_{1,0}^\sim$\\
\hline
11 &
 $\varphi^{11}\text{ arbitrary}, \ \varphi^{12}=0$,\par
 $\varphi^{21}=0, \ \varphi^{22}\text{ arbitrary},$ \par $(\varphi^{11}\ne \varphi^{22})$ &
 $A_{1,0}^{\cap}, \ u^1\p_{u^1}$ &
 $\varphi^{22}\ne-\varphi^{11}$,\par
 $\varphi^{11}\varphi^{22}\ne0$,\par
 $\dot\varphi^{11}\ne 0$\\
\hline
12 &
 $\varphi^{11}=\lambda_{11}(u^2)^p, \ \varphi^{12}=0$,\par
 $\varphi^{21}=0, \ \varphi^{22}=\lambda_{22}(u^2)^p$ &
 $A_{1,0}^{\cap}, \ px\p_x+2I, \ u^1\p_{u^1}$ &
 $\lambda_{22}\ne-\lambda_{11},\ 
 \lambda_{11}\lambda_{22}\ne0$,\par
 $p\ne0, \ 
  \lambda_{22}\ne\lambda_{11}$;\par
 $\lambda_{11}=1\bmod G_{1,0}^\sim$\\
\hline
13 &
 $\varphi^{11}=\lambda_{11}\mathrm{e}^{pu^2}, \ \varphi^{12}=0$,\par
 $\varphi^{21}=0, \ \varphi^{22}=\lambda_{22}\mathrm{e}^{pu^2}$ &
 $A_{1,0}^{\cap}, \ px\p_x+2\p_{u^2}, \ u^1\p_{u^1}$ &
 $\lambda_{22}\ne-\lambda_{11},\ 
 \lambda_{11}\lambda_{22}\ne0$,\par
 $p\ne0,\ 
 \lambda_{22}\ne\lambda_{11}$;\par
 $\lambda_{11}=p=1\bmod G_{1,0}^\sim$\\
\hline
14 &
 $\varphi^{11}=\lambda_{11}, \ \varphi^{12}=0$,\par
 $\varphi^{21}=0, \ \varphi^{22}\text{ arbitrary}$ &
 $A^{\cap}, \ \beta^1(t,x)\p_{u^1}, \ u^1\p_{u^1}$ &
 $\varphi^{22}\ne-\lambda_{11},\ 
 \lambda_{11}\varphi^{22}\ne0$,\par
 $\beta^1_t=\lambda_{11}\beta^1_{xx},\ 
 \dot\varphi^{22}\ne 0$;\par
 $\lambda_{11}=1\bmod G_{1,0}^\sim$\\
\hline
15 &
 $\varphi^{11}\text{ arbitrary}, \ \varphi^{12}\text{ arbitrary}$,\par
 $\varphi^{21}=0, \ \varphi^{22}\text{ arbitrary},$ \par $(\varphi^{11}=\varphi^{22})$ &
 $A_{1,0}^{\cap}, \ u^2\p_{u^1}$ &
 $\varphi^{11}\ne0$,\par
 $\varphi^{12}\ne 0$,\par
 $\dot\varphi^{11}\ne 0$\\
\hline
16 &
 $\varphi^{11}=\lambda_{11}(u^2)^p,$ \par $\varphi^{12}=\lambda_{12}(u^2)^{p-s}$,\par
 $\varphi^{21}=0, \ \varphi^{22}=\lambda_{11}(u^2)^p$ &
 $A_{1,0}^{\cap}, \ px\p_x+2(I-su^1\p_{u^1})$,\par
 $u^2\p_{u^1}$ &
 $\lambda_{11}\ne0,\
 p\notin\{0,-2\},$\par
 $\lambda_{12}\ne0$;\par
 $\lambda_{11}=\lambda_{12}=1\bmod G_{1,0}^\sim$\\
\hline
17 &
 $\varphi^{11}=\lambda_{11}\mathrm{e}^{pu^2},$ \par $\varphi^{12}=\lambda_{12}\mathrm{e}^{(p+s)u^2}$,\par
 $\varphi^{21}=0, \ \varphi^{22}=\lambda_{11}\mathrm{e}^{pu^2}$ &
 $A_{1,0}^{\cap}, \ px\p_x+2su^1\p_{u^1}+2\p_{u^2}$,\par
 $u^2\p_{u^1}$ &
 $\lambda_{11}\ne0,\
 p\ne0,$\par
 $\lambda_{12}\ne0$;\par
 $\lambda_{11}=\lambda_{12}=p=1\bmod G_{1,0}^\sim$\\
\hline
18 &
 $\varphi^{11}=\lambda_{11}, \ \varphi^{12}\text{ arbitrary}$,\par
 $\varphi^{21}=0, \ \varphi^{22}=\lambda_{11}$ &
 $A^{\cap}, \ \beta^1(t,x)\p_{u^1}, \ u^2\p_{u^1}$ &
 $\lambda_{11}\ne0,\
 \beta^1_t=\lambda_{11}\beta^1_{xx}$,\par
 $\dot\varphi^{12}\ne 0$;\par
 $\lambda_{11}=1\bmod G_{1,0}^\sim$\\
\hline
19 &
 $\varphi^{11}=\lambda_{11}, \ \varphi^{12}=\lambda_{12}(u^2)^{-s}$,\par
 $\varphi^{21}=0, \ \varphi^{22}=\lambda_{11}$ &
 $A^{\cap}, \ \beta^1(t,x)\p_{u^1}$,\par
 $I-su^1\p_{u^1}, \ u^2\p_{u^1}$ &
 $\lambda_{11}\ne0,\
 \beta^1_t=\lambda_{11}\beta^1_{xx}$,\par
 $s\ne0,\ \lambda_{12}\ne0$;\par
 $\lambda_{11}=\lambda_{12}=1\bmod G_{1,0}^\sim$\\
\hline
20 &
 $\varphi^{11}=\lambda_{11}, \ \varphi^{12}=\lambda_{12}\mathrm{e}^{su^2}$,\par
 $\varphi^{21}=0, \ \varphi^{22}=\lambda_{11}$ &
 $A^{\cap}, \ \beta^1(t,x)\p_{u^1}$,\par
 $su^1\p_{u^1}+\p_{u^2}, \ u^2\p_{u^1}$ &
 $\lambda_{11}\ne0,\
 \beta^1_t=\lambda_{11}\beta^1_{xx}$,\par
 $s\ne0,\ \lambda_{12}\ne0$;\par
 $\lambda_{11}=\lambda_{12}=s=1\bmod G_{1,0}^\sim$\\
\hline
21 &
 $\varphi^{11}=\lambda_{11}(u^2)^{-2}, \ \varphi^{12}\text{ arbitrary}$,\par
 $\varphi^{21}=0, \ \varphi^{22}=\lambda_{11}(u^2)^{-2}$ &
 $A_{1,0}^{\cap}, \ u^2\p_{u^1}, \ xu^2\p_{u^1}$ &
 $\lambda_{11}\ne0$;\par
 $\lambda_{11}=1\bmod G_{1,0}^\sim$\\
\hline
22 &
 $\varphi^{11}=\lambda_{11}(u^2)^{-2},$ \par $\varphi^{12}=\lambda_{12}(u^2)^{-2-s}$,\par
 $\varphi^{21}=0, \ \varphi^{22}=\lambda_{11}(u^2)^{-2}$ &
 $A_{1,0}^{\cap}, \ x\p_x+su^1\p_{u^1}-I$,\par
 $u^2\p_{u^1}, \ xu^2\p_{u^1}$ &
 $\lambda_{11}\ne0$,\par
 $\lambda_{12}\ne0$;\par
 $\lambda_{11}=\lambda_{12}=1\bmod G_{1,0}^\sim$\\
\hline
23 &
 $\varphi^{11}=\lambda_{11}(u^2)^p,$ \par $\varphi^{12}=\lambda_{12}(u^2)^{p-s}$,\par
 $\varphi^{21}=\lambda_{21}(u^2)^{p+s},$ \par $\varphi^{22}=\lambda_{22}(u^2)^p$ &
 $A_{1,0}^{\cap}, \ px\p_x+2(I-su^1\p_{u^1})$ &
 $\lambda_{22}\ne-\lambda_{11}$,\par
 $\lambda_{11}\lambda_{22}\ne\lambda_{21}\lambda_{12}$,\par
 $(p,s\lambda_{12}, s\lambda_{21})\ne(0,0,0)$,\par
 $(p,\lambda_{21})\ne(0,0)$,\par
 $(\lambda_{12},\lambda_{21})\ne(0,0)$,\par
 $(s,\lambda_{21})\ne(0,0)$,\par
 $(\lambda_{21},\lambda_{22}-\lambda_{11})\ne(0,0)$,\par
 $(\lambda_{11},p+s)\ne(0,0)$;\par
 $\lambda_{11}+\lambda_{22}=1\bmod G_{1,0}^\sim$,\par
 $\lambda_{12}=1\ (\lambda_{12}\ne0),$\par
 $\lambda_{21}=1\ (\lambda_{12}=0)\bmod G_{1,0}^\sim$,\par
 $\lambda_{11}=\lambda_{22}=\tfrac12$ (if $s=0$) $\bmod G_{1,0}^\sim$\\
\hline
24 &
 $\varphi^{11}=\lambda_{11}, \ \varphi^{12}=\lambda_{12}(u^2)^{-s}$,\par
 $\varphi^{21}=0, \ \varphi^{22}=\lambda_{22}$ &
 $A^{\cap}, \ \beta^1(t,x)\p_{u^1}, \ I-su^1\p_{u^1}$ &
 $\lambda_{22}\ne-\lambda_{11},$\par
 $\lambda_{11}\lambda_{22}\ne0,\
 \beta^1_t=\lambda_{11}\beta^1_{xx}$,\par
 $s\notin\{0,-1\},\
 \lambda_{12}\ne0,$\par
 $\lambda_{22}\ne\lambda_{11}$;\par
 $\lambda_{11}=\lambda_{12}=1\bmod G_{1,0}^\sim$\\
\hline
25 &
 $\varphi^{11}=\lambda_{11}, \ \varphi^{12}=\lambda_{12}u^2$,\par
 $\varphi^{21}=0, \ \varphi^{22}=\lambda_{22}$ &
 $A^{\cap}, \ \beta^1(t,x)\p_{u^1}, \ 2u^1\p_{u^1}+u^2\p_{u^2}$,\par
 $\lambda_{12}u^2\p_{u^1}+(\lambda_{22}-\lambda_{11})\p_{u^2}$ &
 $\lambda_{22}\ne-\lambda_{11}$,\par
 $\lambda_{11}\lambda_{22}\ne0$,\par
 $\beta^1_t=\lambda_{11}\beta^1_{xx},\
 \lambda_{12}\ne0,$\par
 $\lambda_{22}\ne\lambda_{11}$;\par
 $\lambda_{11}=\lambda_{12}=1\bmod G_{1,0}^\sim$\\
\hline
26 &
 $\varphi^{11}=0, \ \varphi^{12}=\lambda_{12}(u^2)^{2p}$,\par
 $\varphi^{21}=\lambda_{21}, \ \varphi^{22}=\lambda_{22}(u^2)^p$ &
 $A_{1,0}^{\cap}, \ px\p_x+2(pu^1\p_{u^1}+I), \ x\p_{u^1}$ &
 $\lambda_{22}\ne0,\
 \lambda_{12}\lambda_{21}\ne0$,\par
 $p\ne0$;\par
 $\lambda_{22}=\lambda_{12}=1\bmod G_{1,0}^\sim$\\
\hline
27 &
 $\varphi^{11}=(\lambda_{11}+a\lambda_{21}\ln u^2)(u^2)^p$,\par
 $\varphi^{12}=(\lambda_{12}+a(\lambda_{22}-\lambda_{11})\ln u^2$\par
 $\quad -a^2\lambda_{21}\ln^2 u^2)(u^2)^p$,\par
 $\varphi^{21}=\lambda_{21}(u^2)^p$,\par
 $\varphi^{22}=(\lambda_{22}-a\lambda_{21}\ln u^2)(u^2)^p$ &
 $A_{1,0}^{\cap}, \ px\p_x+2(I+au^2\p_{u^1})$ &
 $\lambda_{22}\ne-\lambda_{11}$,\par
 $\lambda_{11}\lambda_{22}\ne\lambda_{21}\lambda_{12},\
 a\ne0,$\par
 $(\lambda_{21},\lambda_{22}-\lambda_{11})\ne(0,0)$,\par
 $(p,\lambda_{21})\ne(0,0)$;\par
 $\lambda_{11}+\lambda_{22}=a=1\bmod G_{1,0}^\sim$,\par
 $\lambda_{11}=\lambda_{22}=\tfrac12\ (\lambda_{21}\ne0),$\par
 $\lambda_{12}=0\ (\lambda_{21}=0)\bmod G_{1,0}^\sim$\\
\hline
28 &
 $\varphi^{11}=\lambda_{11}$,\par
 $\varphi^{12}=\lambda_{12}+a(\lambda_{22}-\lambda_{11})\ln u^2$,\par
 $\varphi^{21}=0, \ \varphi^{22}=\lambda_{22}$ &
 $A^{\cap}, \ \beta^1(t,x)\p_{u^1}, \ I+au^2\p_{u^1}$ &
 $\lambda_{22}\ne-\lambda_{11}$,\par
 $\lambda_{11}\lambda_{22}\ne0$,\par
 $\beta^1_t=\lambda_{11}\beta^1_{xx},\
 a\ne0,$\par
 $\lambda_{22}\ne\lambda_{11}$;\par
 $\lambda_{11}=a=1\bmod G_{1,0}^\sim,$\par $\lambda_{12}=0\bmod G_{1,0}^\sim$\\
\hline
29 &
 $\varphi^{11}=\lambda_{11}\mathrm{e}^{pu^2},$\par $\varphi^{12}=\lambda_{12}\mathrm{e}^{(p+s)u^2}$,\par
 $\varphi^{21}=\lambda_{21}\mathrm{e}^{(p-s)u^2},$\par $\varphi^{22}=\lambda_{22}\mathrm{e}^{pu^2}$ &
 $A_{1,0}^{\cap}, \ px\p_x+2su^1\p_{u^1}+2\p_{u^2}$ &
 $\lambda_{22}\ne-\lambda_{11}$,\par
 $\lambda_{11}\lambda_{22}\ne\lambda_{21}\lambda_{12}$,\par
 $(p,s\lambda_{12}, s\lambda_{21})\ne(0,0,0)$,\par
 $p\ne0,\ (\lambda_{12},\lambda_{21})\ne(0,0)$,\par
 $(s,\lambda_{21})\ne(0,0)$,\par
 $(\lambda_{21},\lambda_{22}-\lambda_{11})\ne(0,0)$,\par
 $(\lambda_{11},p-s)\ne(0,0)$;\par
 $p=\lambda_{11}+\lambda_{22}=1\bmod G_{1,0}^\sim$,\par
 $\lambda_{12}=1\ (\lambda_{12}\ne0),$\par
 $\lambda_{21}=1\ (\lambda_{12}=0)\bmod G_{1,0}^\sim$,\par
 $\lambda_{11}=\lambda_{22}=\tfrac12$ (if $s=0$) $\bmod G_{1,0}^\sim$\\
\hline
30 &
 $\varphi^{11}=0, \ \varphi^{12}=\lambda_{12}\mathrm{e}^{2pu^2}$,\par
 $\varphi^{21}=\lambda_{21}, \ \varphi^{22}=\lambda_{22}\mathrm{e}^{pu^2}$ &
 $A_{1,0}^{\cap},$ \par $px\p_x+2pu^1\p_{u^1}+2\p_{u^2}, \ x\p_{u^1}$ &
 $\lambda_{22}\ne0,\
 \lambda_{12}\lambda_{21}\ne0$,\par
 $p\ne0$;\par
 $\lambda_{22}=\lambda_{12}=p=1\bmod G_{1,0}^\sim$\\
\hline
31 &
 $\varphi^{11}=(\lambda_{11}+a\lambda_{21}u^2)\mathrm{e}^{pu^2}$,\par
 $\varphi^{12}=(\lambda_{12}+a(\lambda_{22}-\lambda_{11})u^2$\par
 $\quad -a^2\lambda_{21}(u^2)^2)\mathrm{e}^{pu^2}$,\par
 $\varphi^{21}=\lambda_{21}\mathrm{e}^{pu^2}$,\par
 $\varphi^{22}=(\lambda_{22}-a\lambda_{21}u^2)\mathrm{e}^{pu^2}$ &
 $A_{1,0}^{\cap}, \ px\p_x+2au^2\p_{u^1}+2\p_{u^2}$ &
 $\lambda_{22}\ne-\lambda_{11}$,\par
 $\lambda_{11}\lambda_{22}\ne\lambda_{21}\lambda_{12}$,\par
 $p\ne0,\ a\ne0,$\par
 $(\lambda_{21},\lambda_{22}-\lambda_{11})\ne(0,0)$;\par
 $p=a=\lambda_{11}+\lambda_{22}=1\bmod G_{1,0}^\sim$,\par
 $\lambda_{11}=\lambda_{22}=\tfrac12\ (\lambda_{21}\ne0),$\par
 $\lambda_{12}=0\ (\lambda_{21}=0)\bmod G_{1,0}^\sim$\\
\hline
32 &
 $\varphi^{11}=\lambda_{11}, \ \varphi^{12}=\lambda_{12}\mathrm{e}^{su^2}$,\par
 $\varphi^{21}=\lambda_{21}\mathrm{e}^{-su^2}, \ \varphi^{22}=\lambda_{22}$ &
 $A_{1,0}^{\cap}, \ su^1\p_{u^1}+\p_{u^2}$ &
 $\lambda_{22}\ne-\lambda_{11}$,\par
 $\lambda_{11}\lambda_{22}\ne\lambda_{21}\lambda_{12}$,\par
 $s\ne0,\ \lambda_{21}\ne0$;\par
 $s=\lambda_{21}=1\bmod G_{1,0}^\sim,$\par$\lambda_{11}+\lambda_{22}=1\bmod G_{1,0}^\sim$\\
\hline
33 &
 $\varphi^{11}=\lambda_{11}, \ \varphi^{12}=\lambda_{12}\mathrm{e}^{su^2}$,\par
 $\varphi^{21}=0, \ \varphi^{22}=\lambda_{22}$ &
 $A^{\cap}, \ \beta^1(t,x)\p_{u^1}, \ su^1\p_{u^1}+\p_{u^2}$ &
 $\lambda_{22}\ne-\lambda_{11}$,\par
 $\lambda_{11}\lambda_{22}\ne0$,\par
 $\beta^1_t=\lambda_{11}\beta^1_{xx},\
 s\ne0,$\par $\lambda_{12}\ne0,\
 \lambda_{22}\ne\lambda_{11}$;\par
 $s=\lambda_{11}=\lambda_{12}=1\bmod G_{1,0}^\sim$\\
\hline
34 &
 $\varphi^{11}=1+u^2,\quad\varphi^{12}=\eta-(u^2)^2$,\par
 $\varphi^{21}=1,\quad\varphi^{22}=1-u^2$ &
 $A_{1,0}^{\cap},\ u^2\p_{u^1}+\p_{u^2}$ &
 $\eta\ne1$\\
\hline
\end{longtable}

\endgroup

In cases~23 and~29, for $s=0$ we first normalize the diagonal entries of the matrix $\varLambda=(\lambda_{ab})$ by equivalence transformations, setting $\lambda_{11}=\lambda_{22}=\tfrac12$, and then normalize the off-diagonal entries according to the conditions of the respective case.

In Table~\ref{t2}, $Q_\varepsilon=\p_{u^2}-\varepsilon u^2\p_{u^1}$,
$\varepsilon\in\{-1,1\}$.

\par
\begingroup
\small
\setlength{\tabcolsep}{2.5pt}\renewcommand{\arraystretch}{1.2}

\begin{longtable}{|>{\raggedright\arraybackslash}p{6mm}|>{\raggedright\arraybackslash}p{50mm}|>{\raggedright\arraybackslash}p{49mm}|>{\raggedright\arraybackslash}p{45mm}|}
	\captionsetup{width=\textwidth}
	\caption{Group classification of systems of diffusion equations of class $1_1$} \label{t2} \\
	\hline
	No. & $\varphi^{ab}$ & Basis of $A^{\max}$ & Conditions \\
	\hline
	\endfirsthead
	\hline
	No. & $\varphi^{ab}$ & Basis of $A^{\max}$ & Conditions \\
	\hline
	\endhead
	\hline
	\endfoot
0 &
 arbitrary &
 $A_{1,1}^{\cap}=\langle A^{\cap}, \ t\p_t-\p_{u^1}\rangle$ &
 $\varphi^{22}\ne-\varphi^{11}$,\par
 $\varphi^{11}\varphi^{22}\ne\varphi^{12}\varphi^{21}$\\
\hline
1 &
 $\varphi^{11}=\lambda_{11}, \ \varphi^{12}=\lambda_{12}$,\par
 $\varphi^{21}=\lambda_{21}, \ \varphi^{22}=\lambda_{22}$ &
 $A_{1,1}^{\cap}, \ \p_{u^2}$ &
 $\lambda_{22}\ne-\lambda_{11}$,\par
 $\lambda_{11}\lambda_{22}\ne\lambda_{12}\lambda_{21}$,\par
 $\lambda_{12}\ne0$;\par
 $\lambda_{12}=1\bmod G_{1,1}^\sim$,\par
 $\lambda_{11}+\lambda_{22}=1\bmod G_{1,1}^\sim$\\
\hline
2 &
 $\varphi^{11}=\lambda_{11},\ \varphi^{12}=0$,\par
 $\varphi^{21}=\lambda_{21},\ \varphi^{22}=\lambda_{22}$ &
 $A_{1,1}^{\cap},\ \p_{u^2},$\par $\lambda_{21}u^1\p_{u^2}+(\lambda_{22}-\lambda_{11})u^2\p_{u^2}$ &
 $\lambda_{22}\ne-\lambda_{11}$,\par
 $\lambda_{11}\lambda_{22}\ne0$,\par
 $(\lambda_{21},\lambda_{22}-\lambda_{11})\ne(0,0)$;\par
 $\lambda_{11}=1\bmod G_{1,1}^\sim$,\par
 $\lambda_{21}=1\ (\lambda_{21}\ne0)\bmod G_{1,1}^\sim$\\
\hline
3 &
 $\varphi^{11}=\lambda_{22}, \ \varphi^{12}=0$,\par
 $\varphi^{21}=0, \ \varphi^{22}=\lambda_{22}$ &
 $A_{1,1}^{\cap}, \ \p_{u^2}, \ u^1\p_{u^2}, \ u^2\p_{u^2}$ &
 $\lambda_{22}\ne0$;\par
 $\lambda_{22}=1\bmod G_{1,1}^\sim$\\
\hline
4 &
 $\varphi^{11}=(\lambda_{11}-\varepsilon\lambda_{21}u^2)\mathrm{e}^{\varepsilon(u^2)^2/2}$,\par
 $\varphi^{12}=\bigl(\lambda_{12}-\varepsilon(\lambda_{22}-\lambda_{11})u^2$\par
 $\quad-\lambda_{21}(u^2)^2\bigr)\mathrm{e}^{\varepsilon(u^2)^2/2}$,\par
 $\varphi^{21}=\lambda_{21}\mathrm{e}^{\varepsilon(u^2)^2/2}$,\par
 $\varphi^{22}=(\lambda_{22}+\varepsilon\lambda_{21}u^2)\mathrm{e}^{\varepsilon(u^2)^2/2}$ &
 $A_{1,1}^{\cap},\ Q_\varepsilon$ &
 $\varepsilon=\pm1$,\par
 $\lambda_{22}\ne-\lambda_{11}$,\par
 $\lambda_{11}\lambda_{22}\ne\lambda_{12}\lambda_{21}$,\par
 $(\lambda_{22},\lambda_{12}-\varepsilon\lambda_{21})\ne(0,0)$;\par
 $\lambda_{11}+\lambda_{22}=1\bmod G_{1,1}^\sim$,\par
 $\lambda_{21}>0\ (\lambda_{21}\ne0)\bmod G_{1,1}^\sim,$\par
 $\lambda_{12}\ge0\ (\lambda_{21}=0)\bmod G_{1,1}^\sim$\\
\hline
5 &
 $\varphi^{11}=(\lambda_{11}-\varepsilon\lambda_{21}u^2)\mathrm{e}^{\varepsilon(u^2)^2/2}$,\par
 $\varphi^{12}=(\varepsilon\lambda_{21}+\varepsilon\lambda_{11}u^2$\par
 $\quad-\lambda_{21}(u^2)^2)\mathrm{e}^{\varepsilon(u^2)^2/2}$,\par
 $\varphi^{21}=\lambda_{21}\mathrm{e}^{\varepsilon(u^2)^2/2}$,\par
 $\varphi^{22}=\varepsilon\lambda_{21}u^2\mathrm{e}^{\varepsilon(u^2)^2/2}$ &
 $A_{1,1}^{\cap},\ Q_\varepsilon,\ xQ_\varepsilon$ &
 $\varepsilon=\pm1$,\par
 $\lambda_{11}\lambda_{21}\ne0$,\par
 $\lambda_{22}=0$,\par
 $\lambda_{12}=\varepsilon\lambda_{21}$;\par
 $\lambda_{11}=1,\quad\lambda_{21}>0\bmod G_{1,1}^\sim$\\
\hline
6 &
 $\varphi^{11}=\lambda_{11}|u^2|^m$,\par
 $\varphi^{12}=\begin{cases}\lambda_{12}|u^2|^m/u^2,&\lambda_{12}\ne0,\\0,&\lambda_{12}=0\end{cases}$,\par
 $\varphi^{21}=\lambda_{21}u^2|u^2|^m$,\par
 $\varphi^{22}=\lambda_{22}|u^2|^m$ &
 $A_{1,1}^{\cap},\ -m\p_{u^1}+u^2\p_{u^2}$ &
 $\lambda_{22}\ne-\lambda_{11}$,\par
 $\lambda_{11}\lambda_{22}\ne\lambda_{12}\lambda_{21}$,\par
 $(m,\lambda_{12},\lambda_{21})\ne(0,0,0)$,\par
 $u^2\ne0$ for $(m,\lambda_{12})\ne(0,0)$;\par
 $\lambda_{11}+\lambda_{22}=1\bmod G_{1,1}^\sim$\\
\hline
\end{longtable}
\endgroup

\begin{remark}\label{rem:class1-appendix-revised}

For $n=1$, the matrices $\Phi(u^2)=\mathrm{e}^{-ku^2}\varLambda$, where $k$ is a constant and $\varLambda$ is a constant nonsingular matrix, yield no new inequivalent cases, although they admit Lie symmetry extensions. Indeed, the change of variables
$\tilde u^1=u^1-ku^2$, $\tilde u^2=u^2$
transforms
$F=\mathrm{e}^{u^1-ku^2}\varLambda$
into $\tilde F=\mathrm{e}^{\tilde u^1}V^1\varLambda(V^1)^{-1}$,
$V^1=\left(\begin{smallmatrix}1&-k\\0&1\end{smallmatrix}\right)$.
Thus, the maximal algebra of the corresponding system is determined by the cases with constant matrices of arbitrary elements.
\end{remark}

\section{Group classification of the second class} We study the symmetry properties of systems of diffusion equations of the second class, which are of the form
\begin{equation}\label{2subclass}
	\begin{aligned}
	&u^1_t=\partial_x\left\{\mathrm{e}^{n\frac{u^1}{u^2}}\left[\left(\varphi^{11}+\frac{u^1}{u^2}\varphi^{21}\right)u^1_x+\left(\varphi^{12}+\frac{u^1}{u^2}\bigl(\varphi^{22}-\varphi^{11}\bigr)-\frac{(u^1)^2}{(u^2)^2}\varphi^{21}\right)u^2_x\right]\right\},\\
	&u^2_t=\partial_x \left\{\mathrm{e}^{n\frac{u^1}{u^2}}\left[\varphi^{21}u^1_x+\left(\varphi^{22}-\frac{u^1}{u^2}\varphi^{21}\right)u^2_x\right]\right\},
	\end{aligned}
\end{equation}
where $n \in \{0,1\}$, and $\varphi^{ab}=\varphi^{ab}(u^2)$ are arbitrary smooth functions satisfying the conditions
\begin{gather}\label{eq:spur-for-phi}
\varphi^{11}+\varphi^{22}\ne0, \quad
\varphi^{11}\varphi^{22}-\varphi^{12}\varphi^{21}\ne0.
\end{gather}
\subsection{Local point equivalence of systems of classes 1 and 2}

\begin{proposition}\label{prop:c2-class1-overlap-complete}
A system of class~$2_n$ on the corresponding local domain is locally point equivalent to a system of one of classes~$1_0$ and $1_1$ if and only if the following conditions hold on this domain:
\[
 n=0,\quad \varphi^{21}=0,\quad
 \varphi^{22}=\varphi^{11}.
\]
Under these conditions, the system already belongs to class~$1_0$, which does not preclude its local point equivalence to a system of class~$1_1$.
\end{proposition}
\begin{proof}
Sufficiency for $n=0$ follows directly from formula~\eqref{2subclass}: under the given conditions, the diffusion matrix does not depend on $u^1$, so the system already belongs to class~$1_0$ and admits $\p_{u^1}$ in addition to the kernel $A_{2,0}^\cap$. To prove necessity, by Theorem~\ref{prop:master-seminormalization} it suffices to consider equivalence with respect to the usual equivalence group of the general class (see also~\cite[\S~3.3,
Proposition~7]{PopovychKunzingerEshraghi2010}). We use the fact that membership in the first class up to the usual equivalence group of the general class is equivalent to the existence of a constant vector $b=(b_1,b_2)^\mathsf T\ne0$ and a constant~$\sigma$ such that
$b\cdot\nabla_UF=\sigma F$.
Indeed, after a constant affine transformation of the dependent variables, this condition is integrated to
$F=\mathrm{e}^{\sigma\widehat u^1}\Psi(\widehat u^2)$,
which gives the first class (with the normalized exponent $0$ or $1$).

Let first $n=0$. Then
$F=M(u^1/u^2)\Phi(u^2)M(u^1/u^2)^{-1}$,
$M(z)=E_2+zE_{12}$, and hence
$\tr F=\tr\Phi(u^2)\ne0$.
If $b_2=0$, taking the trace of the relation for $b$ gives $0=\sigma\tr F$, whence $\sigma=0$. Since $b_1\ne0$, we obtain $F_{u^1}=0$. If $b_2\ne0$, then in addition to the universal operator~$u^2\p_{u^1}$ the system admits
$b_1\p_{u^1}+b_2\p_{u^2}-\sigma t\p_t$.
Their commutator is $-b_2\p_{u^1}$; hence $\p_{u^1}$ is again a symmetry operator and $F_{u^1}=0$. But
\[
 F_{u^1}=\frac1{u^2}[E_{12},F]
 =\frac1{u^2} M(u^1/u^2)[E_{12},\Phi(u^2)]M(u^1/u^2)^{-1},
\]
so $F_{u^1}=0$ is equivalent to $[E_{12},\Phi]=0$, i.e., $\varphi^{21}=0$ and $\varphi^{22}=\varphi^{11}$.

For $n=1$, we have
$\tr F=\mathrm{e}^{u^1/u^2}\tr\Phi(u^2)$.
If $b\cdot\nabla_UF=\sigma F$, its trace implies
\[
 \frac{b_1}{u^2}-\frac{b_2u^1}{(u^2)^2}
 +b_2\frac{(\tr\Phi)'(u^2)}{\tr\Phi(u^2)}=\sigma.
\]
Splitting with respect to~$u^1$ gives $b_2=0$, whereas independence of the right-hand side from $u^2$ gives $b_1=\sigma=0$. This contradicts $b\ne0$. Thus, no system of class~$2_1$ is locally point equivalent to a system of the first class.
\end{proof}

Thus, in the classification of new cases of Lie symmetry extension, we impose on the arbitrary elements of system~\eqref{2subclass} the functional condition
\begin{equation}\label{condition}
n=1\quad\text{or}\quad
 (\varphi^{21},\varphi^{22}-\varphi^{11})\ne (0,0).
\end{equation}

We consider classes $2_0$ and~$2_1$ separately. For both values of $n$, we split and integrate the determining equations for Lie symmetries and then choose canonical representatives using transformations of the corresponding equivalence group.

\subsection{Group classification of class \texorpdfstring{$\boldsymbol{2_0}$}{2\_0}}

Set $U=(u^1,u^2)^{\mathsf T}$, $z=u^1/u^2$,
$M(z)=E_2+zE_{12}$,
$\Phi=(\varphi^{ab})$, $\alpha=(\alpha^{ab})$ and
$\beta=(\beta^1,\beta^2)^{\mathsf T}$.
From formulas~\eqref{eq:def-system-fa2}--\eqref{eq:def-system-fa4} after substituting $F=M(z)\Phi(u^2)M(z)^{-1}$, we have
\begin{align}
 &(\alpha^{ab}u^b+\beta^a)F_{u^a}=[\alpha,F]+(2\xi_x-\tau_t)F,
 \label{eq:c2-fullDE0}\\
 &(F(\alpha_xU+\beta_x))_U+\alpha_xF+\xi_{xx}F+\xi_t E_2=0,\label{eq:c2-fullDE1}\\
 &\alpha_tU+\beta_t-F(\alpha_{xx}U+\beta_{xx})=0.
 \label{eq:c2-fullDE2}
\end{align}
Here $[A,B]=AB-BA$, and summation over repeated indices is understood; henceforth a dot denotes differentiation with respect to~$u^2$. In the second equation we have used the differential consequence of the first one with respect to~$x$,
$(\alpha^{ab}_x u^b+\beta^a_x)F_{u^a}=[\alpha_x,F]+2\xi_{xx}F$.

As shown in~\cite{voloshyn-serov-vaneeva}, the kernels $A_{2,0}^\cap$ and $A_{2,1}^\cap$ of the maximal Lie invariance algebras of classes~$2_0$ and~$2_1$ are given in case~0 of Table~\ref{2tab1} and case~0 of Table~\ref{2tab2}, respectively. We investigate for which values of the functions~$\varphi^{ab}$ a system of class~$2_0$ admits an extension of the kernel $A_{2,0}^\cap$. The following theorem holds.
\begin{theorem}\label{thm:for-table-of-the-II-class-n0}
After excluding systems equivalent to systems of the first class, the complete list of cases of extension of the kernel of the maximal Lie invariance algebras of systems of class~$2_0$ up to transformations of the group $G_{2,0}^\sim$ is given in cases~1--13 of Table~\ref{2tab1}.
\end{theorem}

\par
\begingroup\small\setlength{\tabcolsep}{2.5pt}\renewcommand{\arraystretch}{1.2}
\begin{longtable}{|>{\raggedright\arraybackslash}p{6mm}|>{\raggedright\arraybackslash}p{49mm}|>{\raggedright\arraybackslash}p{48mm}|>{\raggedright\arraybackslash}p{47mm}|}
	\captionsetup{width=\textwidth}
	\caption{Group classification of systems of class $2_0$, inequivalent to systems of the first class}\label{2tab1} \\
	\hline
	No. & $\varphi^{ab}$ & Basis of $A^{\max}$ & Conditions \\
	\hline
	\endfirsthead
	\hline
	No. & $\varphi^{ab}$ & Basis of $A^{\max}$ & Conditions \\
	\hline
	\endhead
	\hline
	\endfoot
	\hline
	\multicolumn{4}{|p{\dimexpr150mm+6\tabcolsep+3\arrayrulewidth\relax}|}{Here $\lambda_{ab}$ are constants, $Q_2=xu^2\p_{u^1}$. In cases~6, 8 and 11, the coefficients are normalized to one; canonical forms for cases~4 and 12 are given in Remark~\ref{rem:c2n0-routing}.}\\
	\hline
	\endlastfoot
0 &
 arbitrary &
 $	A_{2,0}^\cap=\langle\p_t, \ \p_x, \ D, \ u^2\p_{u^1}\rangle$ &
 $\varphi^{22}\ne-\varphi^{11}$, $\varphi^{11}\varphi^{22}\ne\varphi^{12}\varphi^{21}$\\
\hline
1 &
 $\varphi^{11}, \varphi^{12}\text{ arbitrary}$, \ $\varphi^{21}=0$,\par $\varphi^{22}=-(u^2\dot\varphi^{11}+\varphi^{11})$ &
 $ A_{2,0}^\cap, \ Q_2$ &
 $\dot\varphi^{11}\varphi^{11}\ne0$, $\varphi^{12}\ne 0$, $u^2\dot\varphi^{11}+\varphi^{11}\ne0$, $u^2\dot\varphi^{11}+2\varphi^{11}\ne 0$\\
\hline
2 &
 $\varphi^{11}, \varphi^{22}\text{ arbitrary}$, \ $\varphi^{12}=\varphi^{21}=0$ &
 $ A_{2,0}^\cap, \ u^1\p_{u^1}$ &
 $\varphi^{22}\ne-\varphi^{11}$, $\varphi^{11}\varphi^{22}\ne0$, $\varphi^{22}\ne \varphi^{11}$\\
\hline
3 &
 $\varphi^{11}\text{ arbitrary}$, \ $\varphi^{12}=\varphi^{21}=0$,\par $\varphi^{22}=-(u^2\dot\varphi^{11}+\varphi^{11})$ &
 $ A_{2,0}^\cap, \ u^1\p_{u^1}, \ Q_2$ &
 $\dot\varphi^{11}\varphi^{11}\ne0$, $u^2\dot\varphi^{11}+\varphi^{11}\ne0$, $u^2\dot\varphi^{11}+2\varphi^{11}\ne 0$\\
\hline
4 &
 $\varphi^{11}=\lambda_{11}(u^2)^m$,\par $\varphi^{12}=\lambda_{12}(u^2)^{m+s}$,\par $\varphi^{21}=\lambda_{21}(u^2)^{m-s}$,\par $\varphi^{22}=\lambda_{22}(u^2)^m$ &
 $ A_{2,0}^\cap, \ mx\p_x+2(su^1\p_{u^1}+I)$ &
 $\lambda_{22}\ne-\lambda_{11}$, $\lambda_{11}\lambda_{22}\ne\lambda_{12}\lambda_{21}$, $(\lambda_{21},\lambda_{22})\ne(0,-(m+1)\lambda_{11})$, $k=s+1$; $\varLambda=(\lambda_{ab})$;\par $\varLambda$ from~\eqref{eq:c2-power-normal} $\bmod\,G_{2,0}^\sim$\\
\hline
5 &
 $\varphi^{11}=\lambda_{11}(u^2)^m$, \ $\varphi^{12}=0$,\par $\varphi^{21}=0$, \ $\varphi^{22}=\lambda_{22}(u^2)^m$ &
 $ A_{2,0}^\cap, \ mx\p_x+2I, \ u^1\p_{u^1}$ &
 $\lambda_{22}\notin\{-\lambda_{11},\lambda_{11}\}$, $\lambda_{11}\lambda_{22}\ne0$, $\lambda_{22}\ne-(m+1)\lambda_{11}$, $(m,\lambda_{22}/\lambda_{11})\ne(-4/3,\pm1/3)$, $\lambda_{11}=1\bmod G_{2,0}^\sim$\\
\hline
6 &
 $\varphi^{11}=(u^2)^m$, \ $\varphi^{12}=(u^2)^{m+s}$,\par $\varphi^{21}=0$, \ $\varphi^{22}=-(m+1)(u^2)^m$ &
 $ A_{2,0}^\cap, \ mx\p_x+2(su^1\p_{u^1}+I), \ Q_2$ &
 $m\notin\{-2,-1,0\}$, $s\ne-1$\\
\hline
7 &
 $\varphi^{11}=(u^2)^m$, \ $\varphi^{12}=0$,\par $\varphi^{21}=0$, \ $\varphi^{22}=-(m+1)(u^2)^m$ &
 $ A_{2,0}^\cap, \ mx\p_x+2I, \ u^1\p_{u^1}, \ Q_2$ &
 $m\notin\{-2,-1,0,-4/3\}$\\
\hline
8 &
 $\varphi^{11}=-3(u^2)^{-4/3}$,\par
 $\varphi^{12}=(u^2)^{-4/3}$,\par
 $\varphi^{21}=0$, \ $\varphi^{22}=(u^2)^{-4/3}$ &
 $ A_{2,0}^\cap, \ 2x\p_x-3I, \ x^2\p_x-3xI$ &
 \\
\hline
9 &
 $\varphi^{11}=-3(u^2)^{-4/3}$, \ $\varphi^{12}=0$,\par
 $\varphi^{21}=0$, \ $\varphi^{22}=(u^2)^{-4/3}$ &
 $ A_{2,0}^\cap, \ 2x\p_x-3I, \ x^2\p_x-3xI, \ u^1\p_{u^1}$ &
 \\
\hline
10 &
 $\varphi^{11}=3(u^2)^{-4/3}$, \ $\varphi^{12}=0$,\par
 $\varphi^{21}=0$, \ $\varphi^{22}=(u^2)^{-4/3}$ &
 $ A_{2,0}^\cap, \ 2x\p_x-(2u^1\p_{u^1}+3u^2\p_{u^2})$,\par
 $x^2\p_x-x(2u^1\p_{u^1}+3u^2\p_{u^2})$,\par
 $u^1\p_{u^1}, \ Q_2$ &
 \\
\hline
11 &
 $\varphi^{11}=1$, \ $\varphi^{12}=0$,\par
 $\varphi^{21}=(u^2)^2$, \ $\varphi^{22}=1$ &
 $ A_{2,0}^\cap, \ u^1\p_{u^1}-u^2\p_{u^2}, \ u^1\p_{u^2}$ &
 \\
\hline
12 &
 $\varphi^{11}=(\lambda_{11}-\lambda_{21}\ln u^2)(u^2)^m$,\par
 $\varphi^{12}=[\lambda_{12}+(\lambda_{11}-\lambda_{22})\ln u^2$\par
 $\quad-\lambda_{21}\ln^2u^2](u^2)^{m-1}$,\par
 $\varphi^{21}=\lambda_{21}(u^2)^{m+1}$,\par
 $\varphi^{22}=(\lambda_{22}+\lambda_{21}\ln u^2)(u^2)^m$ &
 $A_{2,0}^\cap,\ mx\p_x+2u^2\p_{u^2}+2\p_{u^1}$ &
 $\varLambda$ from~\eqref{eq:c2-log-normal}\\
\hline
13 &
 $\varphi^{11}=(u^2)^m$,\par
 $\varphi^{12}=(m+2)(u^2)^{m-1}\ln u^2$,\par
 $\varphi^{21}=0$, $\varphi^{22}=-(m+1)(u^2)^m$ &
 $A_{2,0}^\cap,\ mx\p_x+2u^2\p_{u^2}+2\p_{u^1},\ Q_2$ &
 $m\notin\{-2,-1,0\}$\\
\hline
\end{longtable}
\endgroup

\begin{remark}\label{rem:c2n0-routing}
Cases that do not satisfy condition~\eqref{condition} are excluded from Table~\ref{2tab1} and presented separately in Table~\ref{tab:c2-class1-owned}. In the case $\varphi^{21}=0$, the shift $\tilde u^1=u^1+c$, $\tilde u^2=u^2$ eliminates $\varphi^{12}$ if and only if $u^2\varphi^{12}=c(\varphi^{22}-\varphi^{11})$ identically on the interval under consideration for a single constant~$c$. Moreover, substituting the coefficients of the operator~$Q_2$ into the determining equations for $2_0$ gives the necessary and sufficient condition for its existence
$\varphi^{22}=-\varphi^{11}-u^2\dot\varphi^{11}$
for~$\varphi^{21}=0$. Thus, in case~1, under the diagonalization condition the corresponding system reduces to a system of case~3 or its specialization. In case~6, the value $s=-1$ is excluded since the shift $\tilde u^1=u^1-1/(m+2)$ reduces the corresponding system to one of case~7 for $m\ne-4/3$ or, after scaling, to one of case~10 for $m=-4/3$.

In case~4, for $m=0$, $s=-2$, $\lambda_{12}=0$, $\lambda_{11}=\lambda_{22}\ne0$ and $\lambda_{21}\ne0$ normalization yields case~11. For $m=-4/3$, $s=0$, $\lambda_{21}=0$, $\lambda_{12}\ne0$ and $\lambda_{22}=-\lambda_{11}/3$ normalization yields case~8. The logarithmic case~12 for $\lambda_{21}=0$ and $\lambda_{22}=-(m+1)\lambda_{11}$, when the conditions of case~13 hold, reduces to case~13. All these reductions are considered up to $G_{2,0}^\sim$.

In case~4, put $k=s+1$, $\varLambda=(\lambda_{ab})$. On a local domain $u^2>0$, up to $G_{2,0}^\sim$ and after excluding diagonal representatives, we have the following canonical forms of the matrix~$\varLambda$:
\begin{gather}
 k\ne0\colon\quad
 \varLambda=\begin{pmatrix}1&b\\1&d\end{pmatrix},
 \quad (d-b)(1+d)\ne0,\nonumber\\
 \varLambda=\begin{pmatrix}0&b\\1&1\end{pmatrix},
 \quad b\ne0,\quad
 \varLambda=\begin{pmatrix}1&1\\0&d\end{pmatrix},
 \quad d\notin\{0,-1,1\};\nonumber\\
 k=0\colon\quad
 \varLambda=\begin{pmatrix}\tfrac12&\tfrac14-\delta\\1&\tfrac12\end{pmatrix},
 \quad\delta\ne0.\label{eq:c2-power-normal}
\end{gather}
Here $\delta=\det\varLambda/(\tr\varLambda)^2$.

In case~12, for $\lambda_{21}\ne0$ and for $\lambda_{21}=0$, $\lambda_{11}\ne\lambda_{22}$, respectively, we have the following canonical forms:
\begin{equation}\label{eq:c2-log-normal}
\begin{gathered}
 \varLambda=\begin{pmatrix}
 \tfrac12&(\tfrac14-\delta)/\gamma\\
 \gamma&\tfrac12
 \end{pmatrix},\quad \gamma\delta\ne0;\quad
 \varLambda=\diag(a,1-a),\quad
 a\notin\{0,\tfrac12,1\}.
\end{gathered}
\end{equation}
Here $\gamma=\lambda_{21}/\tr\varLambda$ and $\delta=\det\varLambda/(\tr\varLambda)^2$ are invariants of the equivalence transformations preserving the first form; $a$ is an essential parameter of the second form. For these canonical forms, the exclusions in the table due to condition~\eqref{condition} and more special cases of Lie symmetry extension also apply.
\end{remark}
\begin{lemma}\label{lem:c2-calibration}
Canonical forms \eqref{eq:c2-power-normal} and~\eqref{eq:c2-log-normal} are obtained by transformations of $G_{2,0}^\sim$. They exhaust the possibilities of further normalization of the corresponding power and logarithmic families. Likewise, the nonzero multipliers in cases~6,~8 and~11 of Table~\ref{2tab1} can be normalized to one.
\end{lemma}
\begin{proof}
For $n=0$ put
$\tilde u^1=a u^1+b u^2+c$, $\tilde u^2=d u^2$,
$ad\ne0$, and $\varkappa=\tilde x_x^2/\tilde t_t\ne0$. If $w=\tilde u^2$, then directly from $F=M(u^1/u^2)\Phi(u^2)M(u^1/u^2)^{-1}$, where
$M(r)=\bigl(\begin{smallmatrix}1&r\\0&1\end{smallmatrix}\bigr)$,
we obtain the transformation rule
\begin{equation}\label{eq:c2-affine-action}
\tilde\Phi(w)=\varkappa S(w)\Phi(w/d)S(w)^{-1},
\quad S(w)=\begin{pmatrix}a&-cd/w\\0&d\end{pmatrix}.
\end{equation}
The term $bu^2$ in the expression for $\tilde u^1$ cancels in computing the matrix $S(w)$. For the power form of case~4 with $k=s+1\ne0$, equivalence transformations preserving this form of the arbitrary elements and the corresponding additional operator satisfy $c=0$. Then $\varLambda$ is multiplied by a nonzero constant and conjugated by a diagonal matrix, i.e., up to a common nonzero multiplier,
$(\lambda_{12},\lambda_{21})\mapsto
(z_0\lambda_{12},z_0^{-1}\lambda_{21})$,
$z_0\ne0$. Splitting according to whether $\lambda_{11}$, $\lambda_{21}$ and~$\lambda_{12}$ vanish gives the first three forms~\eqref{eq:c2-power-normal}; the case $\lambda_{12}=\lambda_{21}=0$ already belongs to the diagonal family. For $k=0$, an admissible $c$ additionally gives an upper triangular conjugation. If $\lambda_{21}\ne0$, it can be used to set $\lambda_{11}=\lambda_{22}$, and by two scalings
--- $\tr\varLambda=\lambda_{21}=1$.
This gives the fourth form. For $\lambda_{21}=0$, a shift eliminates $\lambda_{12}$, as claimed.

For the logarithmic form, write
$\Phi(u^2)=(u^2)^m L(u^2)\varLambda L(u^2)^{-1}$,
$L(u^2)=\bigl(\begin{smallmatrix}1&-\ln u^2\\0&u^2\end{smallmatrix}\bigr)$.
Transformation~\eqref{eq:c2-affine-action} preserves the unit coefficient of $\p_{u^1}$ in the additional generator $-mt\p_t+\p_{u^1}+u^2\p_{u^2}$ only if $a=1$. Then, up to a common nonzero multiplier, it acts on~$\varLambda$ by conjugation $H\varLambda H^{-1}$, where
$H=\bigl(\begin{smallmatrix}1&h\\0&1\end{smallmatrix}\bigr)$
and $h=\ln|d|-c$. If $\lambda_{21}\ne0$, by choosing $h$ we normalize the diagonal entries to equal values; for $\lambda_{21}=0$ and $\lambda_{11}\ne\lambda_{22}$ the upper off-diagonal entry can be set to zero. After normalizing the trace we obtain precisely~\eqref{eq:c2-log-normal}. The parameters~$\gamma$, $\delta$ and~$a$ are invariant under these transformations. Finally, in cases~6 and~8, the nonzero upper off-diagonal multiplier is normalized by relative scaling of the dependent variables, and in case~11 the lower one is normalized in the same way.
\end{proof}
\begin{proof}[Proof of Theorem~\ref{thm:for-table-of-the-II-class-n0}] We start with operators for which $\alpha_x=\beta_x=0$. From~\eqref{eq:c2-fullDE1} we have $\xi_{xx}F+\xi_t E_2=0$. Since outside the first class the matrix~$F$ cannot be scalar on the entire domain, this implies $\xi_{xx}=\xi_t=0$. From~\eqref{eq:c2-fullDE2} and the differential consequence of equation~\eqref{eq:c2-fullDE0} with respect to~$t$, we obtain $\alpha_t=\beta_t=0$, $2\xi_x-\tau_t=\sigma=\const$. Subtracting $\alpha^{12}u^2\p_{u^1}$, where $\alpha^{12}=\const$, from the operator under consideration, we may henceforth assume $\alpha^{12}=0$ and denote
\[
 a=\alpha^{11},\quad c=\alpha^{21},\quad
 d=\alpha^{22},\quad p=\beta^1,\quad q=\beta^2,
 \quad\sigma=2\xi_x-\tau_t.
\]
The matrix equation~\eqref{eq:c2-fullDE0}, split with respect to powers of $z$, is now equivalent to the system
\begin{align}
 &(d u^2+q)\dot\Phi+\frac{p}{u^2}[E_{12},\Phi]
 -\left[\begin{pmatrix}a&0\\c&d\end{pmatrix},\Phi\right]
 -\sigma\Phi=0,\label{eq:c2-classifying0}\\
 &c u^2\dot\Phi-\frac{q}{u^2}[E_{12},\Phi]
 -c\left[\begin{pmatrix}-1&0\\0&1\end{pmatrix},\Phi\right]=0.
 \label{eq:c2-classifying1}
\end{align}
This is a system of relations for the four functions~$\varphi^{ab}$, which also covers nonzero $\beta^a$.

We show that system~\eqref{eq:c2-classifying0}--\eqref{eq:c2-classifying1} exhausts all extensions by operators with $\alpha_x=\beta_x=0$. If $c=0$ and $q\ne0$, then for the operator~$Y$ under consideration we have
\[
 [Y,u^2\p_{u^1}]=(d-a)u^2\p_{u^1}+q\p_{u^1}.
\]
Since $u^2\p_{u^1}$ belongs to the kernel, $\p_{u^1}$ is also a symmetry operator. Substituting its coefficients into equation~\eqref{eq:c2-fullDE0} gives $[E_{12},\Phi]=0$, i.e.,
$\varphi^{21}=0$, $\varphi^{22}=\varphi^{11}$.
This is already a system of the first class. If $c\ne0$, an admissible shift $u^1$ allows us to set $q=0$. Equation~\eqref{eq:c2-classifying1} then integrates to
\[
 \varphi^{11}=A,\quad
 \varphi^{12}=B(u^2)^{-2},\quad
 \varphi^{21}=C(u^2)^2,\quad
 \varphi^{22}=H,\quad A,B,C,H=\const.
\]
Substitution into~\eqref{eq:c2-classifying0} for $C\ne0$ gives $B=0$, $H=A$, $p=0$, $\sigma=0$, $d=-a$. Using an admissible shift of $u^1$ by a multiple of $u^2$ and scaling, one can set $a=d=0$, $c=1$. This is precisely case~11 of Table~\ref{2tab1}. For this fixed representative, equation~\eqref{eq:c2-classifying1} gives $q=0$, and~\eqref{eq:c2-classifying0} gives $p=\sigma=0$, $d=-a$, with $a$ and $c$ free. If $C=0$, then from~\eqref{eq:c2-classifying0} we have $B=0$, $H=A$ (since $c\ne0$), i.e., the system belongs to the first class.

Thus, for the remaining systems $c=q=0$, and \eqref{eq:c2-classifying0} takes the form
\begin{equation}\label{eq:c2-simplified-ode}
 d u^2\dot\Phi+\frac{p}{u^2}[E_{12},\Phi]
 -[\diag(a,d),\Phi]-\sigma\Phi=0.
\end{equation}
If $d=0$ and $a\ne0$, the shift $u^1$ eliminates $p$, yielding the diagonal family of case~2. If $d\ne0$ and $a\ne0$, the same shift eliminates $p$ and the equation integrates to the power family of case~4. For $a=0$, $d=0$ and $p\ne0$ we again have $[E_{12},\Phi]=0$ and a system of the first class. If $a=p=0$ and $d\ne0$, then~\eqref{eq:c2-simplified-ode} also gives the power family of case~4 with $s=-1$ (or its diagonal specialization). The case $a=d=p=0$ yields $\sigma=0$ and gives no operator outside the kernel. It remains to consider $a=0$ and $d p\ne0$. Multiplying the operator by a nonzero constant and scaling the variable~$u^1$, we normalize $d=p=1$. Then~\eqref{eq:c2-simplified-ode} becomes
\begin{equation}\label{eq:c2-log-ode}
 u^2\dot\Phi=m\Phi+
 \left[\begin{pmatrix}0&-1/u^2\\0&1\end{pmatrix},\Phi\right],
 \quad m=\sigma,
\end{equation}
and the general solution is
\begin{equation}\label{eq:c2-log-solution}
 \Phi=(u^2)^m
 \begin{pmatrix}1&-\ln u^2\\0&u^2\end{pmatrix}
 \varLambda
 \begin{pmatrix}1&-\ln u^2\\0&u^2\end{pmatrix}^{-1}.
\end{equation}
This solution is written in terms of $\varphi^{ab}$ in case~12 of Table~\ref{2tab1}. Thus, we have obtained all solutions of the structural system for systems inequivalent to systems of the first class that admit additional operators with $\alpha_x=\beta_x=0$. The corresponding matrices $\Phi$ belong to the diagonal, power, logarithmic or lower triangular family. To establish completeness, determine the number of linearly independent additional Lie symmetry operators modulo the operators of the kernel. For $c=q=0$, the four components of equation~\eqref{eq:c2-simplified-ode} are
\begin{equation}\label{eq:c2-rank-four}
\begin{aligned}
&d u^2\dot\varphi^{11}+p\varphi^{21}/u^2-\sigma\varphi^{11}=0,\\
&d u^2\dot\varphi^{12}+p(\varphi^{22}-\varphi^{11})/u^2
 -(a-d+\sigma)\varphi^{12}=0,\\
&d u^2\dot\varphi^{21}+(a-d-\sigma)\varphi^{21}=0,\\
&d u^2\dot\varphi^{22}-p\varphi^{21}/u^2-\sigma\varphi^{22}=0.
\end{aligned}
\end{equation}
In particular, for a diagonal matrix with $\varphi^{22}\ne \varphi^{11}$ these equations yield $p=0$, with $a$ a free constant, and
$d u^2\dot\varphi^{11}=\sigma\varphi^{11}$,
$d u^2\dot\varphi^{22}=\sigma\varphi^{22}$;
a second linearly independent additional operator exists only for a common power factor, including $m=0$ (unequal constant diagonal entries). For a nondiagonal power matrix with a nonzero lower left entry, the equations give $p=0$, $\sigma=md$, $a=(s+1)d$. For an upper triangular power matrix with $\varphi^{12}\ne 0$ we have $\sigma=md$ and
\[
 p(\varphi^{22}-\varphi^{11})/u^2+((s+1)d-a)\varphi^{12}=0.
\]
For $s\ne-1$, it follows that $p=0$, $a=(s+1)d$. For $s=-1$, a constant shift $u^1$ reduces the matrix to a diagonal one, since $\varphi^{22}\ne \varphi^{11}$. The exceptional lower triangular extension for $\varphi^{11}=\varphi^{22}=1$,
$\varphi^{12}=0$, $\varphi^{21}=\lambda(u^2)^2$
gives one more linearly independent additional operator~$u^1\p_{u^2}$. For the logarithmic family (outside the first class and case~11), substituting~\eqref{eq:c2-log-solution} into~\eqref{eq:c2-rank-four} and comparing the coefficients of $1$, $\ln u^2$ and $(\ln u^2)^2$ gives $a=0$, $p=d$, $\sigma=md$, and~\eqref{eq:c2-classifying1} additionally gives $c=q=0$. Thus, the dimension of the space of additional Lie symmetry operators with $\alpha_x=\beta_x=0$ (modulo the operators of the kernel) equals one in the general diagonal, power and logarithmic families (outside their specializations) and two in the diagonal power and special lower triangular families.

We now investigate operators for which $\alpha^a_{\ b}$ or $\beta^a$ depends nontrivially on~$x$. Fix the values of the coefficients of an arbitrary Lie symmetry operator at a point $(t_0,x_0)$ by setting $A=\alpha(t_0,x_0)$, $b_0=\beta(t_0,x_0)$ and $\sigma=(2\xi_x-\tau_t)(t_0,x_0)$. Equation~\eqref{eq:c2-fullDE0} implies
\[
 ((AU+b_0)\cdot\nabla_U)F-[A,F]=\sigma F.
\]
Thus, the operator $(AU+b_0)^a\p_{u^a}-\sigma t\p_t$ satisfies all three determining equations~\eqref{eq:c2-fullDE0}--\eqref{eq:c2-fullDE2}. Therefore, if for at least one point $(t_0,x_0)$ this operator does not belong to the kernel, the matrix $\Phi$ is of one of the forms found above. The case when all such operators belong to the kernel is also taken into account in the subsequent splitting. Splitting~\eqref{eq:c2-fullDE1} with respect to $u^1/u^2$ first gives $\alpha^{21}_x=0$: the coefficient of $(u^1/u^2)^2$ in the upper left entry gives $\varphi^{21}\alpha^{21}_x=0$, and for~$\varphi^{21}=0$ the lower left entry gives
$(\tr\Phi)\alpha^{21}_x=0$.
Introduce the notation
$\mu=\alpha^{11}_x$, $\nu=\alpha^{12}_x$,
$\delta=\alpha^{22}_x$, $\zeta_a=\beta^a_x$,
$\kappa=\xi_{xx}$ and $\chi=\xi_t$. The remaining independent equations obtained from~\eqref{eq:c2-fullDE1} are
\begin{gather}\label{eq:c2-xgate}
\begin{aligned}
&\varphi^{21}(2\mu-2\delta-\zeta_2/u^2)=0,\\
&(\mu-\delta)(\varphi^{11}+\varphi^{22}+u^2\dot\varphi^{11})
 -\dot\varphi^{11}\zeta_2=0,\\
&(\mu-\delta)(\varphi^{21}+u^2\dot\varphi^{21})
 -\dot\varphi^{21}\zeta_2=0,\\
&\varphi^{21}(\mu+\kappa-\zeta_2/u^2)=0,\\
&\varphi^{11}(2\mu-\delta+\kappa)-\varphi^{11}\zeta_2/u^2
 +2\varphi^{21}\nu+\varphi^{21}\zeta_1/u^2
 +\varphi^{22}\delta+\varphi^{22}\zeta_2/u^2+\chi=0,\\
&\nu(\varphi^{11}+\varphi^{22}+u^2\dot\varphi^{11})
 +\dot\varphi^{11}\zeta_1+\varphi^{12}(\mu+\delta+\kappa)
 +\dot\varphi^{12}(\delta u^2+\zeta_2)=0,\\
&\nu(\varphi^{21}+u^2\dot\varphi^{21})+\dot\varphi^{21}\zeta_1
 +\varphi^{22}(2\delta+\kappa)
 +\dot\varphi^{22}(\delta u^2+\zeta_2)+\chi=0.
\end{aligned}
\end{gather}
They should be considered together with the differential consequence of equation~\eqref{eq:c2-fullDE0} with respect to~$x$, rather than separately. Let first $\varphi^{21}\ne 0$. On a subdomain where $\varphi^{21}\ne0$, the first and fourth equations of~\eqref{eq:c2-xgate} express $\zeta_2/u^2$ in terms of $2(\mu-\delta)$ and $\mu+\kappa$, respectively. Since these quantities do not depend on $u^2$, we have
$\zeta_2=0$, $\mu=\delta$, $\kappa=-\mu$.
Suppose that $\mu\ne0$. Differentiating equation~\eqref{eq:c2-fullDE0} with respect to~$x$ and using $\alpha^{21}_x=0$, we obtain
\[
 \mu u^2\dot\Phi+\frac{\zeta_1}{u^2}[E_{12},\Phi]=-2\mu\Phi.
\]
Fix a point $(t,x)$ where $\mu\ne0$. A constant shift $\tilde u^1=u^1+\zeta_1/\mu$ (with the values of the coefficients taken at this point) allows us to set $\tilde\zeta_1=0$ at this point. Accordingly, in the new variables $\Phi=(u^2)^{-2}\varLambda$, where $\varLambda=(\lambda_{ab})$ is a constant matrix. Then, in these variables and at the same point, the fifth, sixth and seventh equations of~\eqref{eq:c2-xgate} give
\[
 2\nu\lambda_{21}+\mu\lambda_{22}+\chi (u^2)^2=0,\quad
 \nu(\lambda_{22}-\lambda_{11})-\mu\lambda_{12}=0,\quad
 -\nu\lambda_{21}-\mu\lambda_{22}+\chi (u^2)^2=0.
\]
Thus, $\chi=0$; adding the first and third equations gives $\nu\lambda_{21}=0$. Since $\lambda_{21}\ne0$, we have $\nu=0$, $\lambda_{22}=\lambda_{12}=0$, contradicting $\det\varLambda\ne0$. Therefore, $\mu=0$. Now the differential consequence of equation~\eqref{eq:c2-fullDE0} with respect to~$x$ gives $\zeta_1[E_{12},\Phi]=0$, whence $\zeta_1=0$. From the fifth and seventh equations of~\eqref{eq:c2-xgate} we have $2\nu\varphi^{21}+\chi=0$ and
$\nu(\varphi^{21}+u^2\dot\varphi^{21})+\chi=0$.
If $\nu\ne0$, the first equality would imply that $\varphi^{21}$ is constant, and subtracting the second equality from the first would give $\nu\varphi^{21}=0$, a contradiction. Thus, $\nu=\chi=0$. Since the coefficients of the operator do not depend on $u^2$, these conclusions hold on the entire domain under consideration. Thus, in this case
$\alpha_x=\beta_x=0$, $\xi_{xx}=\xi_t=0$.

If $\varphi^{21}=0$ but $\varphi^{22}\ne \varphi^{11}$, then the differential consequence of equation~\eqref{eq:c2-fullDE0} with respect to~$x$ implies $\zeta_2=0$. Substitution into~\eqref{eq:c2-xgate} gives two possible cases of Lie symmetry extension by operators with~$x$-dependent coefficients. For $\delta=0$, taking the trace of the differential consequence of equation~\eqref{eq:c2-fullDE0} with respect to~$x$ yields $\kappa=0$. The seventh and fifth equations of~\eqref{eq:c2-xgate} successively imply $\chi=0$ and $\mu=0$. Then the differential consequence of equation~\eqref{eq:c2-fullDE0} with respect to~$x$ gives $\zeta_1(\varphi^{22}-\varphi^{11})=0$, hence $\zeta_1=0$, and $\nu$ can be nonzero only under the condition
$\varphi^{22}=-\varphi^{11}-u^2\dot\varphi^{11}$.
For $\delta\ne0$ denote $A=\varphi^{11}$, $D=\varphi^{22}$, where $AD\ne0$. The differential consequence of equation~\eqref{eq:c2-fullDE0} with respect to~$x$ together with $\zeta_2=0$ gives
\begin{equation}\label{eq:c2-projective-elimination}
 2\kappa=\delta\frac{u^2\dot A}{A}
 =\delta\frac{u^2\dot D}{D}.
\end{equation}
Since $\kappa$ and~$\delta$ do not depend on $u^2$, we have $A=A_0(u^2)^\rho$,
$D=D_0(u^2)^\rho$, $\eta=D_0/A_0=\const$.
For $\rho=0$, the second equation of \eqref{eq:c2-xgate} and the condition $A+D\ne0$ give $\mu=\delta$, and the difference of the fifth and seventh equations forces $A=D$; this is the intersection with the first class, which has been excluded here. Hence $\rho\ne0$. The seventh equation of \eqref{eq:c2-xgate} has the form
\[
 \chi=-D_0(u^2)^\rho\delta\bigl(2+\tfrac32\rho\bigr).
\]
The left-hand side is independent of $u^2$, and therefore $\chi=0$ and $\rho=-4/3$. From the second and fifth equations of~\eqref{eq:c2-xgate}, after substituting $\kappa=-2\delta/3$, we obtain
\[
 (\mu-\delta)(\eta-\tfrac13)=0,
 \quad \frac{2\mu}{\delta}=\frac53-\eta.
\]
This implies
\[
 (\eta,\mu/\delta)=(-\tfrac13,1)
\quad\text{or}\quad
 (\eta,\mu/\delta)=(\tfrac13,\tfrac23).
\]
We obtain two cases of projective invariance. Thus, if at least one of $\delta$ and $\nu$ is nonzero, the following two cases are possible:
\begin{align*}
 &\delta=0,\ \nu\ne0\colon
 &&\varphi^{22}=-(\varphi^{11}+u^2\dot\varphi^{11}),
 &&Q_2=xu^2\p_{u^1};\\
 &\delta\ne0\colon
 &&\varphi^{11}=A_0(u^2)^{-4/3},
 &&\varphi^{22}=\varepsilon\tfrac13 A_0(u^2)^{-4/3},
 \quad\varepsilon=\pm1.
\end{align*}
In the second case denote $B=\varphi^{12}$ and $r=\mu/\delta$. To obtain the condition on~$B$, fix a point $(t,x)$ where $\delta\ne0$ and by a constant shift $u^1$ set $\zeta_1=0$ at this point (in both cases $\mu\ne0$). From the differential consequence of equation~\eqref{eq:c2-fullDE0} with respect to~$x$, since $2\kappa=-4\delta/3$, we have
\[
 u^2\dot B=(r-7/3)B.
\]
Substitution of this relation into the sixth equation of \eqref{eq:c2-xgate} gives
\[
 \nu(D-A/3)+2\delta(r-1)B=0.
\]
If $\eta=-1/3$ and $r=1$, then $\nu=0$ and $B=B_0(u^2)^{-4/3}$. For $B_0\ne0$ normalization of the constants gives case~8, whereas for $B_0=0$ it gives case~9 of Table~\ref{2tab1}. If $\eta=1/3$ and $r=2/3$, the last equality gives $B=0$, i.e., case~10. Thus, after a single constant shift $u^1$ we obtain precisely the diffusion matrices specified in the table. In both cases $\xi_t=0$. To establish completeness, determine the form of the operator coefficients from equation~\eqref{eq:c2-fullDE2}. If $\alpha^{22}_x=0$, only $\alpha^{12}$ may depend on $x$. The case $\alpha^{12}_x=0$ has already been considered above. Let $\alpha^{12}_x\ne 0$. Denote $A(u^2)=\varphi^{11}$. Condition $\varphi^{22}=-A-u^2\dot A$ and regularity give $\dot A\ne0$. From~\eqref{eq:c2-fullDE2} we have $\alpha^{11}_t=\alpha^{22}_t=\beta^2_t=\alpha^{21}_t=0$ and
$ u^2\alpha^{12}_t+\beta^1_t=u^2 A(u^2)\alpha^{12}_{xx}$.
Taking the trace of the differential consequence of equation~\eqref{eq:c2-fullDE0} with respect to~$t$ yields $\tau_{tt}=0$, and its off-diagonal entry gives $\beta^1_t=0$ since $\varphi^{22}\ne \varphi^{11}$. Hence $\alpha^{12}_t=\alpha^{12}_{xx}=0$, i.e., the new $x$-dependent component is proportional to $Q_2$.

For the projectively invariant diffusion matrices, we henceforth fix the representative obtained after the above constant shift. At each point with~$\delta\ne0$, equations~\eqref{eq:c2-xgate} and \eqref{eq:c2-projective-elimination} give $\mu=r\delta$, $\kappa=-2\delta/3$, where $r$ is uniquely determined by the ratio $\eta=D/A$. At points with $\delta=0$ these relations also hold, since there $\mu=\kappa=0$. Since $u^2\dot B=(r-7/3)B$, the upper off-diagonal entry of the differential consequence of~\eqref{eq:c2-fullDE0} with respect to~$x$,
\[
 \delta u^2\dot B+(\delta-\mu-2\kappa)B+\zeta_1(D-A)/u^2=0,
\]
gives $\zeta_1=0$ on the entire domain. Hence $\beta_x=0$. From the sixth equation of~\eqref{eq:c2-xgate}, we have $\nu=0$ for $\eta=-1/3$, whereas for $\eta=1/3$ the quantity~$\nu$ is not constrained by this equation. In~\eqref{eq:c2-fullDE2} the left-hand side $\alpha_tU+\beta_t$ is a polynomial of degree at most one in~$u^2$ for fixed $z=u^1/u^2$, whereas the right-hand side $F\alpha_{xx}U$ is proportional to $(u^2)^{-1/3}$. Splitting gives $\alpha_t=\beta_t=0$ and $\alpha_{xx}=0$ in view of the nonsingularity of $F$. Therefore, $\delta$ and $\nu$ are constants and $\xi$ is a polynomial in $x$ of degree at most two. After subtracting operators with $\alpha_x=\beta_x=0$, these coefficients give the projective operators of cases~8,~9 and~10 and~$Q_2$ in case~10. Apart from the projective cases already considered, the condition for the existence of $Q_2$ in the power family gives cases~6 and~7, and in the logarithmic family gives case~13. For case~13, jointly solving
$\varphi^{21}=0$, $\varphi^{22}=-(\varphi^{11}+u^2\dot\varphi^{11})$
and~\eqref{eq:c2-log-ode} after an admissible shift $u^1$ gives $\varphi^{ab}$ specified in the table. Here we take into account the conditions of Table~\ref{2tab1} and Remark~\ref{rem:c2n0-routing}. The above analysis exhausts all possible extensions of the kernel. Direct substitution verifies that all operators listed in Table~\ref{2tab1} satisfy the determining equations~\eqref{eq:c2-fullDE0}--\eqref{eq:c2-fullDE2}.
\end{proof}

\subsection{Group classification of class \texorpdfstring{$\boldsymbol{2_1}$}{2\_1}} Substituting the functions~$f^{ab}$ defining system~\eqref{2subclass} into system~\eqref{eq:def-system-fa2}--\eqref{eq:def-system-fa4} and splitting the resulting equations with respect to~$u^1$ in view of formula~\eqref{eq:inf-operator-reduced-fa}, we obtain the determining equations for system~\eqref{2subclass}:
 \begin{equation}\label{dsn1_1}
 	\begin{aligned}
 		&\alpha^{21}=\beta^2=\xi_t=0, \quad \alpha^{22}=\alpha^{11}, \quad \alpha^{11}_t=\alpha^{12}_t=\beta^1_t=0, \quad \alpha^{11}_{xx}=\alpha^{12}_{xx}=\beta^1_{xx}=0, \quad \xi_{xxx}=0;
 	\end{aligned}
 \end{equation}
 \begin{equation}\label{dsn1_2}
 	\begin{aligned}
 		&\alpha^{11}u^2\dot\varphi^{11}+\left(\tau_t-2\xi_x+\alpha^{12}+\frac{\beta^1}{u^2}\right)\varphi^{11}+\frac{\beta^1}{u^2}\varphi^{21}=0,\\
 		&\alpha^{11}u^2\dot\varphi^{12}+\left(\tau_t-2\xi_x+\alpha^{12}+\frac{\beta^1}{u^2}\right)\varphi^{12}+\frac{\beta^1}{u^2}\bigl(\varphi^{22}-\varphi^{11}\bigr)=0,\\
 		&\alpha^{11}u^2\dot\varphi^{21}+\left(\tau_t-2\xi_x+\alpha^{12}+\frac{\beta^1}{u^2}\right)\varphi^{21}=0,\\
 		&\alpha^{11}u^2\dot\varphi^{22}+\left(\tau_t-2\xi_x+\alpha^{12}+\frac{\beta^1}{u^2}\right)\varphi^{22}-\frac{\beta^1}{u^2}\varphi^{21}=0;
 	\end{aligned}
 \end{equation}
 \begin{equation}\label{dsn1_3}
 	\begin{aligned}
 		&\alpha^{11}_xu^2\dot\varphi^{11}+\left(\alpha^{11}_x-\xi_{xx}+2\alpha^{12}_x+2\frac{\beta^1_x}{u^2}\right)\varphi^{11}+\alpha^{11}_x\bigl(\varphi^{12}+\varphi^{22}\bigr)+2\left(\alpha^{12}_x+\frac{\beta^1_x}{u^2}\right)\varphi^{21}=0,\\
 		&\bigl(\alpha^{12}_xu^2\!+\!\beta^1_x\bigr)\dot\varphi^{11}\!+\!\left(\!\alpha^{12}_x\!-\!\frac{\beta^1_x}{u^2}\right)\varphi^{11}\!+\!2\alpha^{11}_xu^2\dot\varphi^{12}\!+\!\left(\!2\alpha^{11}_x\!-\!\xi_{xx}+\alpha^{12}_x\!+\!\frac{\beta^1_x}{u^2}\right)\varphi^{12}\\ &\qquad +\left(\alpha^{12}_x\!+\!\frac{\beta^1_x}{u^2}\right)\varphi^{22}\!=\!0,\\
 		&\alpha^{11}_xu^2\dot\varphi^{21}+\left(\alpha^{11}_x-\xi_{xx}+2\alpha^{12}_x+2\frac{\beta^1_x}{u^2}\right)\varphi^{21}+\alpha^{11}_x\varphi^{22}=0,\\
 		&\bigl(\alpha^{12}_xu^2+\beta^1_x\bigr)\dot\varphi^{21}+\left(\alpha^{12}_x-\frac{\beta^1_x}{u^2}\right)\varphi^{21}+2\alpha^{11}_xu^2\dot\varphi^{22}+\left(2\alpha^{11}_x-\xi_{xx}+\alpha^{12}_x+\frac{\beta^1_x}{u^2}\right)\varphi^{22}=0,
 	\end{aligned}
 \end{equation}
where $\dot\varphi^{ab}=\mathrm d\varphi^{ab}/\mathrm du^2$.

Let us explain the derivation of constraints~\eqref{dsn1_1}. Put $z=u^1/u^2$, $L(u^2)=\tr\Phi(u^2)\ne0$. Taking the trace of equation~\eqref{eq:def-system-fa2} written in matrix form and dividing by $\tr F=\mathrm{e}^zL(u^2)$, we obtain
\[
 -\alpha^{21}z^2+\left(\alpha^{11}-\alpha^{22}-\frac{\beta^2}{u^2}
 +\alpha^{21}u^2\frac{\dot L}{L}\right)z
 +\alpha^{12}+\frac{\beta^1}{u^2}
 +(\alpha^{22}u^2+\beta^2)\frac{\dot L}{L}
 =2\xi_x-\tau_t.
\]
The coefficients of $z^2$ and~$z$ imply
$\alpha^{21}=\beta^2=0$, $\alpha^{11}=\alpha^{22}$.
The matrix form of the spatial determining equation \eqref{eq:c2-fullDE1} also applies for $n=1$ if
$F=\mathrm{e}^z(E_2+zE_{12})\Phi(u^2)(E_2-zE_{12})$.
In this equation, all terms except $\xi_t E_2$ are products of $\mathrm{e}^z$ and polynomials in $z$, whence $\xi_t=0$. Similarly, from~\eqref{eq:def-system-fa4} after splitting with respect to powers of $z$ and the exponential $\mathrm{e}^z$, we obtain $\alpha_t=\beta_t=0$ and $F(\alpha_{xx}U+\beta_{xx})=0$. The nonsingularity of $F$ gives $\alpha_{xx}=\beta_{xx}=0$. Finally, differentiating the last trace identity twice with respect to~$x$ yields $\xi_{xxx}=0$. These are all the constraints
\eqref{dsn1_1}.

\begin{theorem}\label{thm:for-table-of-the-II-class-n1}
The complete list of cases of extension of the kernel of the maximal Lie invariance algebras of systems of class~$2_1$ up to transformations of the group $G_{2,1}^\sim$ is given in cases~1 and~2 of Table~\ref{2tab2}.
\end{theorem}

\begingroup\small\setlength{\tabcolsep}{2.5pt}\renewcommand{\arraystretch}{1.2}
\begin{longtable}{|>{\raggedright\arraybackslash}p{6mm}|>{\raggedright\arraybackslash}p{41mm}|>{\raggedright\arraybackslash}p{48mm}|>{\raggedright\arraybackslash}p{55mm}|}
 	\captionsetup{width=\textwidth}
 	\caption{Group classification of systems of diffusion equations of class $2_1$} \label{2tab2} \\
 	\hline
 	No. & $\varphi^{ab}$ & Basis of $A^{\max}$ & Conditions \\
 	\hline
 	\endfirsthead
 	\hline
 	No. & $\varphi^{ab}$ & Basis of $A^{\max}$ & Conditions \\
 	\hline
 	\endhead
 	\hline
 	\endfoot
 	\hline
 	\multicolumn{4}{|p{\dimexpr150mm+6\tabcolsep+3\arrayrulewidth\relax}|}{Here $\lambda_{ab}$ are arbitrary constants. In case~1, $m$ and $\lambda_{ab}$ are such that the three conditions $m=-\tfrac43$, $\lambda_{12}=-\tfrac{1}{3}\lambda_{11}-\lambda_{22}$, $\lambda_{21}=-3\lambda_{22}$ do not hold simultaneously; in case~2 $\lambda_{12}=-\tfrac{1}{3}\lambda_{11}-\lambda_{22}$, $\lambda_{21}=-3\lambda_{22}$.}\\
 	\hline
 	\endlastfoot
0 &
 arbitrary &
 $A_{2,1}^\cap=\langle\p_t, \, \p_x, \, D, \, t\p_t-u^2\p_{u^1}\rangle$ &
 $\varphi^{22}\ne-\varphi^{11}$, \ $\varphi^{11}\varphi^{22}\ne\varphi^{12}\varphi^{21}$\\
\hline
1 &
 $\varphi^{ab}=\lambda_{ab}(u^2)^m$ &
 $A_{2,1}^\cap, \ mx\partial_{x}+2I$ &
 $\lambda_{22}\ne-\lambda_{11}$, \ $\lambda_{11}\lambda_{22}\ne\lambda_{12}\lambda_{21}$,\par
 $\lambda_{11}\in\{0,1\}\bmod G_{2,1}^\sim$,\par
 \mbox{$\lambda_{21}=1$ if $\lambda_{11}=0\bmod G_{2,1}^\sim$};\par
 see also case~2 and the note\\
\hline
2 &
 $\varphi^{ab}=\lambda_{ab}(u^2)^{-4/3}$ &
 $A_{2,1}^\cap, \ 2x\partial_x-3I, \ x^2\partial_x-3xI$ &
 $\lambda_{22}\notin \{0, -\lambda_{11}\} $, \ $\lambda_{11}\in\{0,1\}\bmod G_{2,1}^\sim$,\par
 \mbox{$\lambda_{21}=1$ if $\lambda_{11}=0\bmod G_{2,1}^\sim$}\\
\hline
\end{longtable}
\endgroup

\begin{proof}[Proof of Theorem~\ref{thm:for-table-of-the-II-class-n1}] First consider operators with~$\alpha^{11}=0$. Adding the first and last equations of~\eqref{dsn1_2} and using $\tr\Phi\ne0$, we have
 $\tau_t-2\xi_x+\alpha^{12}+\beta^1/u^2=0$.
Hence
 \begin{gather}\label{conditions-from-system}
 \beta^1=\alpha^{11}=0, \quad \tau_t-2\xi_x+\alpha^{12}=0.
 \end{gather}
Let $h=\alpha^{12}_x=2\xi_{xx}$. The third equation of~\eqref{dsn1_3} gives $\tfrac32 h\varphi^{21}=0$. If $h\ne0$ at some point, then $\varphi^{21}=0$ and, by nonsingularity, $\varphi^{11}\ne0$; the first equation of~\eqref{dsn1_3} would then give $\tfrac32 h\varphi^{11}=0$, a contradiction. Thus,
 \begin{gather}\label{conditions-from-system-second}
 \alpha^{12}_x=\xi_{xx}=0,
 \end{gather}
which together with~\eqref{dsn1_1} gives the kernel presented in case~0 of Table~\ref{2tab2}.

Now let $\alpha^{11}\ne 0$. Fixing, at a point where $\alpha^{11}\ne0$, the values of the coefficients~$\alpha^{11}$, $\beta^1$ and~$2\xi_x-\tau_t-\alpha^{12}$ in system~\eqref{dsn1_2} and denoting them by $k_{11}$, $m_1$ and~$m$, respectively, we obtain the structural system (called \textit{template-form equations} in the terminology of Opanasenko et al.~\cite{OpanasenkoBoykoPopovych2020})
 \begin{equation}\label{str-syst-2class-n1}
 	\begin{aligned}
 		&k_{11}u^2\dot\varphi^{11}+\left(-m+\frac{m_1}{u^2}\right)\varphi^{11}+\frac{m_1}{u^2}\varphi^{21}=0,\\
 		&k_{11}u^2\dot\varphi^{12}+\left(-m+\frac{m_1}{u^2}\right)\varphi^{12}+\frac{m_1}{u^2}\bigl(\varphi^{22}-\varphi^{11}\bigr)=0,\\
 		&k_{11}u^2\dot\varphi^{21}+\left(-m+\frac{m_1}{u^2}\right)\varphi^{21}=0,\\
 		&k_{11}u^2\dot\varphi^{22}+\left(-m+\frac{m_1}{u^2}\right)\varphi^{22}-\frac{m_1}{u^2}\varphi^{21}=0.
 	\end{aligned}
 \end{equation}

Since $k_{11}\ne0$, dividing the equations of the structural system~\eqref{str-syst-2class-n1} by~$k_{11}$ and renaming the structural constants, we can set $k_{11}=1$. Then the general solution of system~\eqref{str-syst-2class-n1} is of the form
 \begin{gather}\label{gen-sol-for-str-syst-2class-n1}
 \begin{split}
 &\varphi^{11}=\left(\lambda_{11}+m_1\frac{\lambda_{21}}{u^2}\right)(u^2)^m\mathrm{e}^{\frac{m_1}{u^2}}, \ \varphi^{12}=\left(\lambda_{12}+m_1\frac{\lambda_{22}-\lambda_{11}}{u^2}-m_1^2\frac{\lambda_{21}}{(u^2)^2}\right)(u^2)^m\mathrm{e}^{\frac{m_1}{u^2}}\\
 &\varphi^{21}=\lambda_{21}(u^2)^m\mathrm{e}^{\frac{m_1}{u^2}}, \ \varphi^{22}=\left(\lambda_{22}-m_1\frac{\lambda_{21}}{u^2}\right)(u^2)^m\mathrm{e}^{\frac{m_1}{u^2}}.
 \end{split}
 \end{gather}
Using transformations~\eqref{tr-2} with the parameters satisfying the conditions below, system~\eqref{2subclass} with the functions~\eqref{gen-sol-for-str-syst-2class-n1}
 \begin{gather*}
 	l_0=l_1=1, \quad s_0=s_1=0, \quad p_{11}=1, \quad p_{12}=0, \quad q_1=m_1
 \end{gather*}
is reduced to a system with $\Phi=(u^2)^m\varLambda$, where $\varLambda=(\lambda_{ab})$ is a constant matrix, i.e., with the functions $\varphi^{ab}$ given in cases~1 and~2 of Table~\ref{2tab2}.

Substituting the functions~$\varphi^{ab}$ from cases~1 and~2 of Table~\ref{2tab2} into system~\eqref{dsn1_2} and splitting the resulting equalities with respect to powers of the variable~$u^2$, we obtain
 \begin{gather}\label{cond1}
 	\alpha^{12}=2\xi_x-\tau_t-m\alpha^{11}, \quad \beta^1=0.
 \end{gather}

System~\eqref{dsn1_3} for $\Phi=(u^2)^m\varLambda$, taking into account~\eqref{cond1}, is of the form
 \begin{gather}\label{matrix-2class}
 	A_3 \cdot \begin{pmatrix}
 		\alpha_x^{11} \\
 		\xi_{xx}
 	\end{pmatrix}=0,
 \end{gather}
where
 \begin{gather*}
 	A_3 = \begin{pmatrix}
 	(1-m)\lambda_{11}+\lambda_{12}-2m\lambda_{21}+\lambda_{22} & 3\lambda_{11}+4\lambda_{21}\\
 	-m(m+1)\lambda_{11}+(2+m)\lambda_{12}-m\lambda_{22}& 2(m+1)\lambda_{11}+\lambda_{12}+2\lambda_{22}\\
 	(1-m)\lambda_{21}+\lambda_{22}&3\lambda_{21}\\
 	-m(m+1)\lambda_{21}+(2+m)\lambda_{22}&2(m+1)\lambda_{21}+\lambda_{22}
 	\end{pmatrix}.
 \end{gather*}
System~\eqref{matrix-2class} is a system of linear homogeneous algebraic equations in the unknowns $\alpha_x^{11}$ and $\xi_{xx}$. Its solution depends on the rank of the matrix~$A_3$. If $\lambda_{21}=0$, then $\lambda_{22}\ne0$ by the regularity condition, and the last two rows of $A_3$ are linearly independent. Let $\lambda_{21}\ne0$ and suppose there is a nontrivial solution. The third row shows that $\alpha^{11}_x\ne0$ at a point where this solution is nonzero. Denote $k=\xi_{xx}/\alpha^{11}_x$. From the last two rows we obtain
\[
 \lambda_{22}=(m-1-3k)\lambda_{21},\quad (k+1)(3k+2)=0.
\]
For $k=-1$ the first row gives
$\lambda_{12}=(m+2)(\lambda_{11}+\lambda_{21})$,
and the second one gives $(m+2)\lambda_{21}=0$. This would imply $m=-2$, $\lambda_{12}=\lambda_{22}=0$, contradicting
$\det\varLambda\ne0$.
For $k=-2/3$ the first row gives
$\lambda_{12}=(m+1)\lambda_{11}+(m+5/3)\lambda_{21}$,
and the second one gives $(m+4/3)\lambda_{21}=0$. Hence the rank of $A_3$ equals one if and only if
 \begin{gather}\label{solution}
 m=-\tfrac{4}{3}, \quad \lambda_{22}\ne0,\quad \lambda_{11}+\lambda_{22}\ne0, \quad \lambda_{12}=-\tfrac{\lambda_{11}}{3}-\lambda_{22}, \quad \lambda_{21}=-3\lambda_{22}.
 \end{gather}
In this case, system~\eqref{matrix-2class} has nontrivial solutions of the form
$\alpha_x^{11}=-3\xi_{xx}/2$.
From~\eqref{dsn1_1} it follows that $\xi=c_1x^2+c_2x+c_3$, and then $\alpha^{11}=-3c_1x+c_4$. From the other equations of the determining system~\eqref{dsn1_1}--\eqref{dsn1_3} we find
 \begin{gather}\label{coordinates-2class}
 \begin{split}
 &\tau=c_0t+d_0, \quad \xi=c_1x^2+c_2x+c_3, \\ &\eta^1=(-3c_1x+c_4)u^1+(2c_2-c_0+\tfrac{4}{3}c_4)u^2, \ \eta^2=(-3c_1x+c_4)u^2.
 \end{split}
 \end{gather}
This gives the basis of $A^{\max}$ presented in case~2 of Table~\ref{2tab2}. If condition~\eqref{solution} does not hold, system~\eqref{matrix-2class} has only the trivial solution
 \begin{gather}\label{zero-solution}
 	\alpha_x^{11}=\xi_{xx}=0.
 \end{gather}
Condition~\eqref{zero-solution} leads to the linear span of the vector fields listed in case~1 of Table~\ref{2tab2}.

It remains to justify the normalization of the constants in Table~\ref{2tab2}. If transformation~\eqref{tr-2} with $n=1$ maps matrix $\Phi(\omega)=\omega^m\varLambda$ to matrix $\tilde\Phi(\tilde\omega)=\tilde\omega^{\tilde m}\widetilde\varLambda$, taking the trace of the transformation rule gives
\[
\tilde\omega^{\tilde m}\tr\widetilde\varLambda=C\tilde\omega^m\exp(-q_1/\tilde\omega),
\]
where $C$ is a nonzero constant. Differentiating the logarithms of the absolute values of both sides of this equality with respect to~$\tilde\omega$, we obtain $\tilde m=m+q_1/\tilde\omega$, whence $q_1=0$, $\tilde m=m$. Since $p_{11}=p_{22}$, the matrix $R$ in~\eqref{tr-2} is scalar, and hence $\varLambda$ is transformed only by multiplication by a common nonzero constant. This justifies the normalization $\lambda_{11}=1$ for $\lambda_{11}\ne0$ or $\lambda_{21}=1$ for $\lambda_{11}=0$ (by nonsingularity of~$\varLambda$, we then have $\lambda_{21}\ne0$).
 \end{proof}

Note that, e.g., the operators $xu^2\p_{u^1}$ and~$x^2\p_x-3xI$ (see Table~\ref{2tab1}) do not belong to the projection of the usual equivalence algebra of the second class for $n=0$ onto the space of variables $(t,x,U)$. The corresponding Lie symmetry extensions are singular with respect to this equivalence algebra.

\subsection{Group classification of systems in the intersection of classes \texorpdfstring{$\boldsymbol{2_0}$}{2\_0} and \texorpdfstring{$\boldsymbol{1_0}$}{1\_0}}

By Proposition~\ref{prop:c2-class1-overlap-complete}, systems in the intersection of classes~$2_0$ and~$1_0$ are characterized by the conditions
\[
 n=0,\quad \varphi^{21}=0,\quad
 \varphi^{22}=\varphi^{11},\quad \varphi^{11}\ne0.
\]
Then the diffusion matrix is of the form
\[
 F(U)=\Phi(u^2)=\begin{pmatrix}
 \varphi^{11}(u^2)&\varphi^{12}(u^2)\\
 0&\varphi^{11}(u^2)
 \end{pmatrix},
\]
i.e., these are systems of the first class. Their algebras $A^{\max}$ listed in Table~\ref{tab:c2-class1-owned} are obtained from the corresponding cases of Table~\ref{t1} in Section~\ref{sec:class1-revised}. According to~\eqref{tr-2}, transformations of the group $G_{2,0}^\sim$ for $n=0$ act on the arbitrary elements of these systems by the formulas
\[
 \tilde u^2=p_{22}u^2,\quad
 \tilde\varphi^{11}(\tilde u^2)=\varkappa\varphi^{11}(u^2),\quad
 \tilde\varphi^{12}(\tilde u^2)=\varkappa\frac{p_{11}}{p_{22}}\varphi^{12}(u^2),
 \quad \varkappa p_{11}p_{22}\ne0.
\]
The normalization conditions in the last column of the table follow from these formulas. In the power cases, $c\in\{0,1\}$ up to $G_{2,0}^\sim$, since $\tilde c=p_{22}c$, $p_{22}\ne0$. Here we also take reflections of the variable~$u^2$ into account.

\par
\begingroup\small\setlength{\tabcolsep}{2.5pt}
\renewcommand{\arraystretch}{1.3}
\setlength{\extrarowheight}{2pt}

\begin{longtable}{|>{\raggedright\arraybackslash}p{6mm}|>{\raggedright\arraybackslash}p{49mm}|>{\raggedright\arraybackslash}p{48mm}|>{\raggedright\arraybackslash}p{47mm}|}
\captionsetup{width=\textwidth}
\caption{Group classification of systems of class $2_0$, belonging to class $1_0$}\label{tab:c2-class1-owned}\\
\hline
No. & $\varphi^{ab}$ & Basis of $A^{\max}$ & Conditions \\
\hline
\endfirsthead
\hline
No. & $\varphi^{ab}$ & Basis of $A^{\max}$ & Conditions \\
\hline
\endhead
\hline
\endfoot
\hline
\endlastfoot
0 & $\varphi^{11},\ \varphi^{12}\text{ arbitrary}$
 & $A_{2,0}^\cap,\ \p_{u^1}$
 & $\varphi^{11}\ne0$ \\
\hline
1 & $\varphi^{11}\text{ arbitrary}$,\ $\varphi^{12}=0$
 & $A_{2,0}^\cap,\ \p_{u^1},\ u^1\p_{u^1}$
 & $\varphi^{11}\ne0$, $\dot\varphi^{11}\ne 0$ \\
\hline
2 & $\varphi^{11}=\lambda_{11}(u^2-c)^m,\ \varphi^{12}=0$
 & $A_{2,0}^\cap,\ \p_{u^1},\ u^1\p_{u^1},$
 $mx\p_x+2(I-c\p_{u^2})$
 & $\lambda_{11}=1$, $m\notin\{0,-2\}$ \\
\hline
3 & $\varphi^{11}=\lambda_{11}\mathrm{e}^{ku^2},\ \varphi^{12}=0$
 & $A_{2,0}^\cap,\ \p_{u^1},\ u^1\p_{u^1},$
 $kx\p_x+2\p_{u^2}$
 & $\lambda_{11}=k=1$ \\
\hline
4 & $\varphi^{11}=\lambda_{11}(u^2-c)^{-2},\ \varphi^{12}=0$
 & $A_{2,0}^\cap,\ \p_{u^1},\ u^1\p_{u^1},$\par
 $-x\p_x+I-c\p_{u^2},$\par
 $x(u^2-c)\p_{u^1}$
 & $\lambda_{11}=1$ \\
\hline
5 & $\varphi^{11}=\lambda_{11}(u^2-c)^{-2},\ \varphi^{12}\text{ arbitrary}$
 & $A_{2,0}^\cap,\ \p_{u^1},\ x(u^2-c)\p_{u^1}$
 & $\lambda_{11}=1$, $\varphi^{12}\ne 0$ \\
\hline
6 & $\varphi^{11}=\lambda_{11}(u^2-c)^m$,\newline $\varphi^{12}=\lambda_{12}(u^2-c)^{m+s}$
 & $A_{2,0}^\cap,\ \p_{u^1},$
 $mx\p_x+2(I-c\p_{u^2}+su^1\p_{u^1})$
 & $\lambda_{11}=\lambda_{12}=1$, $m\notin\{0,-2\}$ \\
\hline
7 & $\varphi^{11}=\lambda_{11}(u^2-c)^{-2}$,\newline $\varphi^{12}=\lambda_{12}(u^2-c)^{-2+s}$
 & $A_{2,0}^\cap,\ \p_{u^1},\ x(u^2-c)\p_{u^1},$
 $-x\p_x+I-c\p_{u^2}+su^1\p_{u^1}$
 & $\lambda_{11}=\lambda_{12}=1$ \\
\hline
8 & $\varphi^{11}=\lambda_{11}\mathrm{e}^{ku^2},\ \varphi^{12}=\lambda_{12}\mathrm{e}^{\ell u^2}$
 & $A_{2,0}^\cap,\ \p_{u^1},$
 $kx\p_x+2(\ell-k)u^1\p_{u^1}+2\p_{u^2}$
 & $\lambda_{11}=\lambda_{12}=k=1$ \\
\hline
9 & $\varphi^{11}=\lambda_{11},\ \varphi^{12}\text{ arbitrary}$
 & $A^\cap,\ \beta(t,x)\p_{u^1},\ u^2\p_{u^1}$
 & $\lambda_{11}=1$, $\dot\varphi^{12}\ne 0$ \\
\hline
10 & $\varphi^{11}=\lambda_{11},\ \varphi^{12}=\lambda_{12}(u^2-c)^s$
 & $A^\cap,\ \beta(t,x)\p_{u^1},\ u^2\p_{u^1},$\par
 $I-c\p_{u^2}+su^1\p_{u^1}$
 & $\lambda_{11}=\lambda_{12}=1$, $s\ne0$ \\
\hline
11 & $\varphi^{11}=\lambda_{11},\ \varphi^{12}=\lambda_{12}\mathrm{e}^{\ell u^2}$
 & $A^\cap,\ \beta(t,x)\p_{u^1},\ u^2\p_{u^1},$
 $\ell u^1\p_{u^1}+\p_{u^2}$
 & $\lambda_{11}=\lambda_{12}=\ell=1$ \\
\hline
12 & $\varphi^{11}=\lambda_{11},\ \varphi^{12}=\lambda_{12}=\const$
 & $AG_2(1,1)$ with $Q_1:=\lambda_{11}^{-1}I-\lambda_{12}\lambda_{11}^{-2}u^2\p_{u^1}$,
 $u^2\p_{u^1},\ \beta^a(t,x)\p_{u^a}$
 & $\lambda_{11}=\lambda_{12}=1$ \\
\hline
13 & $\varphi^{11}=\lambda_{11},\ \varphi^{12}=0$
 & $AG_2(1,1)$ with $Q_1:=\lambda_{11}^{-1}I$,
 $u^1\p_{u^1},\ u^2\p_{u^1},\ u^1\p_{u^2},$
 $\beta^a(t,x)\p_{u^a}$
 & $\lambda_{11}=1$ \\
\hline
\end{longtable}
\endgroup

\noindent Here $A_{2,0}^\cap$ is the kernel of the maximal Lie invariance algebras of class~$2_0$ (case~0 of Table~\ref{2tab1}), and $\lambda_{11}$, $\lambda_{12}$, $m$, $s$, $k$, $\ell$, $c$ are constants. In cases~9--11, $\beta_t=\lambda_{11}\beta_{xx}$, and in cases~12 and~13,
$\beta^1_t=\lambda_{11}\beta^1_{xx}+\lambda_{12}\beta^2_{xx}$,
$\beta^2_t=\lambda_{11}\beta^2_{xx}$, where in case~13 $\lambda_{12}=0$.

The correspondence between the cases of Tables~\ref{tab:c2-class1-owned} and~\ref{t1} (taking into account the shifts~$u^2$ admissible for the first class) is as follows:
\[
\begin{array}{c|rrrrrrrrrrrrrr}
\text{Table~\ref{tab:c2-class1-owned}}&0&1&2&3&4&5&6&7&8&9&10&11&12&13\\ \text{Table~\ref{t1}}&15&7&8&9&10&21&16&22&17&18&19&20&2&3
\end{array}
\]
In the power cases~6, 7 and~10 of Table~\ref{tab:c2-class1-owned}, the parameter~$s$ has the opposite sign to that of the corresponding parameter of Table~\ref{t1}; in case~8 the parameters $p$ and $s$ of Table~\ref{t1} correspond to $k$ and $\ell-k$.

All cases of Table~\ref{t1} satisfying the conditions for the intersection of the classes are included in Table~\ref{tab:c2-class1-owned} up to $G_{2,0}^\sim$. Together with Table~\ref{2tab1}, this completes the group classification of class~$2_0$.

\section{Group classification of the third class} \subsection{Determining equations and equivalence of systems} Consider systems~\eqref{eq:mainsystem-fa} with diffusion matrix~\eqref{eq:c3}. We follow the same proof scheme as for the second class. We first study the main determining equation~\eqref{eq:c2-fullDE0} and then the remaining determining equations~\eqref{eq:c2-fullDE1} and~\eqref{eq:c2-fullDE2}. All three equations hold for an arbitrary matrix~$F$ of the general class.

As in the preceding section, fixing the values of the coefficients~$\alpha^{ab}$, $\beta^a$ and~$2\xi_x-\tau_t$ at a point $(t,x)$, we denote them by the entries of a constant matrix~$A$, a column vector $b_0$ and a number $\sigma$, respectively. We obtain the structural equation
\begin{equation}\label{eq:aff3}
 ((AU+b_0)\cdot\nabla_U)F-[A,F]=\sigma F.
\end{equation}
It corresponds to the operator $(AU+b_0)^a\p_{u^a}-\sigma t\p_t$. By Theorem~\ref{prop:master-seminormalization}, to establish local point equivalence of systems, it suffices to consider~\eqref{eq:law3} with arbitrary $P$ and $Q$. Under such a transformation, $A$ and $b_0$ are mapped to $PAP^{-1}$ and $Pb_0-PAP^{-1}Q$, and $\sigma$ is unchanged. Thus, the existence of a solution of~\eqref{eq:aff3} with $A=0$, $b_0\ne0$ is a necessary and sufficient condition for equivalence to a system of the first class; with~$A\ne0$, $A^2=0$, $b_0\in\operatorname{im}A$ it is a necessary and sufficient condition for equivalence to a system of the second class. Indeed, the corresponding affine vector field is reduced to~$\p_{u^1}$ or $u^2\p_{u^1}$ by shifts and linear transformations of the dependent variables.

For $A=\left(\begin{smallmatrix} a& b\\ c& d\end{smallmatrix}\right)$ and $b_0=(p,q)^\mathsf T$, splitting~\eqref{eq:aff3} with respect to powers of $u^1$ gives
\begin{align}
 &c(\dot{\Phi}-[E_{21},\Phi])=0,\label{eq:3rel1}\\
 &(du^2+q)\dot{\Phi}+(na-\sigma)\Phi+d[E_{11},\Phi]=0,\label{eq:3rel2}\\
 &(bu^2+p)(n\Phi+[E_{11},\Phi])-b[E_{12},\Phi]=0.\label{eq:3rel3}
\end{align}
Here and below, a dot and a prime on functions of one argument denote differentiation with respect to that argument. These equations are obtained from~\eqref{eq:c2-fullDE0}. The first equation for $c\ne0$ corresponds to the nilpotent vector field $u^1\p_{u^2}$ and gives the second class. For $n\ne0$, the trace of~\eqref{eq:3rel3} gives $b=p=0$. For $n=0$ and $(b,p)\ne(0,0)$, the last equation corresponds to the vector field $(bu^2+p)\p_{u^1}$, i.e., to the first class if $b=0$ or to the second one if $b\ne0$.

In~\eqref{eq:3rel2}, for $d=0$ and $q\ne0$, the translation vector field $\p_{u^2}$ arises, so the corresponding system belongs to the first class. For $d\ne0$, a shift $u^2$ reduces $q$ to zero. Denoting $(\sigma-na)/d$ by $m$, we integrate~\eqref{eq:3rel2}:
\begin{equation}\label{eq:c3pow}
 \Phi(u^2)=|u^2|^{m}\M{\lambda_{11}}{\lambda_{12}/u^2}{\lambda_{21}u^2}{\lambda_{22}},\quad
 F=|u^1|^n|u^2|^{m}\M{\lambda_{11}}{\lambda_{12}u^1/u^2}{\lambda_{21}u^2/u^1}{\lambda_{22}}.
\end{equation}
The matrix $\varLambda=(\lambda_{ab})$ is constant, $(\tr\varLambda)(\det\varLambda)\ne0$.

Thus, after excluding systems of the preceding classes, only two cases are possible: equation~\eqref{eq:aff3} has solutions proportional to $(E_{11},0,n)$, or matrix~$F$ has the form~\eqref{eq:c3pow} and all solutions are linear combinations of $(E_{11},0,n)$ and $(E_{22},0,m)$.

\begin{proposition}\label{prop:swap3}
For systems of the third class inequivalent to systems of classes~1 and~2, additional equivalences with respect to the equivalence group of the general class that are not induced by the group~$G_3^\sim$ arise from interchanging $\tilde u^1=u^2$ and $\tilde u^2=u^1$ in the power cases~\eqref{eq:c3pow}. In this case,
\begin{equation}\label{eq:swap3}
 (n,m,\varLambda)\mapsto(m,n,S\varLambda S),\quad S=\M{0}{1}{1}{0}.
\end{equation}
\end{proposition}
\begin{proof}
For systems not of power form, the only nontrivial solution of~\eqref{eq:aff3}, up to a constant factor, is $(E_{11},0,n)$; therefore, a transformation~\eqref{eq:law3} mapping one system under consideration to another preserves the triple $(E_{11},0,n)$ (the multiplier is one by equality of the traces) and belongs to~$G_3^\sim$. For power systems, conjugation by the matrix~$P$ must preserve the space of diagonal matrices, so $P$ is diagonal or antidiagonal; moreover, $Q=0$ for both systems written in the form~\eqref{eq:c3pow}. Diagonal transformations merely multiply $\varLambda$ by a common nonzero constant, whereas antidiagonal transformations, up to scalings, give~\eqref{eq:swap3}. The proposition concerns equivalence of systems rather than the description of their symmetry groups.
\end{proof}
For power matrices, the conditions for membership in the first or second class can be verified directly using~\eqref{eq:3rel1}--\eqref{eq:3rel3}. In particular, the intersection with the second class arises when
\begin{equation}\label{eq:3owner}
 \begin{gathered}
 n=0,\quad\lambda_{21}=0,\quad\lambda_{12}=\lambda_{22}-\lambda_{11},\\
\text{or}\quad m=0,\quad\lambda_{12}=0,\quad\lambda_{21}=\lambda_{11}-\lambda_{22}.
 \end{gathered}
\end{equation}
The second condition is the image of the first under the interchange~\eqref{eq:swap3}. If, in addition, $\lambda_{11}=\lambda_{22}$, the system belongs to the first class. Moreover, any diagonal matrices with $n=0$ or $m=0$ are independent of $u^1$ or $u^2$, respectively, and thus also belong to the first class. The general criterion remains~\eqref{eq:3rel1}--\eqref{eq:3rel3}, including for families not of power form.

\subsection{Cases of extension of the kernel}
\begin{theorem}\label{thm:class3}
After excluding systems equivalent to systems of the first and second classes, the complete list of cases of extension of the kernel of the maximal Lie invariance algebras of systems of the third class up to transformations of the group~$G_3^\sim$ is given in cases~1--7 of Table~\ref{tab:c3}.
\end{theorem}

\par
\begingroup\small
\setlength{\tabcolsep}{2.5pt}\renewcommand{\arraystretch}{1.08}\setlength{\extrarowheight}{1pt}
\begin{longtable}{|>{\raggedright\arraybackslash}p{6mm}|>{\raggedright\arraybackslash}p{48mm}|>{\raggedright\arraybackslash}p{51mm}|>{\raggedright\arraybackslash}p{45mm}|}
\captionsetup{width=\textwidth}
\caption{Group classification of systems of class 3, inequivalent to systems of classes 1 and 2}\label{tab:c3}\\
\hline
No. & $\varphi^{ab}$ & Basis of $A^{\max}$ & Conditions \\
\hline
\endfirsthead
\hline
No. & $\varphi^{ab}$ & Basis of $A^{\max}$ & Conditions \\
\hline
\endhead
\hline
\endfoot
0 & arbitrary & $A_3^\cap=\langle A^\cap,$\allowbreak\ $u^1\p_{u^1}-nt\p_t\rangle$ & $n$ is arbitrary,\allowbreak\ $\varphi^{22}\ne-\varphi^{11}$,\allowbreak\ $\varphi^{11}\varphi^{22}\ne\varphi^{12}\varphi^{21}$\\
\hline
1 & $\varphi^{11}=1$, $\varphi^{12}=0$,\allowbreak\ $\varphi^{21}=2u^2$, $\varphi^{22}\text{ arbitrary}$ & $A_3^\cap$,\allowbreak\ $2t\p_x-xu^1\p_{u^1}$ & $n=0$,\allowbreak\ $\varphi^{22}(1+\varphi^{22})\ne0$,\allowbreak\ $\dot\varphi^{22}\ne 0$\\
\hline
2 & $\varphi^{11}=\lambda_{11}(u^2)^m$,\allowbreak\ $\varphi^{12}=\lambda_{12}(u^2)^{m-1}$,\allowbreak\ $\varphi^{21}=\lambda_{21}(u^2)^{m+1}$,\allowbreak\ $\varphi^{22}=\lambda_{22}(u^2)^m$ & $A_3^\cap$,\allowbreak\ $u^2\p_{u^2}-mt\p_t$ & $n,m$ are arbitrary,\allowbreak\ $\lambda_{22}\ne-\lambda_{11}$,\allowbreak\ $\lambda_{11}\lambda_{22}\ne\lambda_{12}\lambda_{21}$\\
\hline
3 & $\varphi^{11}=1$, $\varphi^{12}=0$,\allowbreak\ $\varphi^{21}=2u^2$, $\varphi^{22}=\lambda$ & $A_3^\cap$,\allowbreak\ $u^2\p_{u^2}$,\allowbreak\ $2t\p_x-xu^1\p_{u^1}$,\allowbreak\ $t^2\p_t+tx\p_x-tu^2\p_{u^2}$\par ${}-\tfrac14(2t+x^2)u^1\p_{u^1}$ & $n=m=0$,\allowbreak\ $\lambda\notin\{0,-1\}$\\
\hline
4 & $\varphi^{11}=(n+1)(u^2)^m$,\allowbreak\ $\varphi^{12}=m(u^2)^{m-1}$,\allowbreak\ $\varphi^{21}=\mu (u^2)^{m+1}$,\allowbreak\ $\varphi^{22}=-\tfrac32\mu (u^2)^m$ & $A_3^\cap$,\allowbreak\ $u^2\p_{u^2}-mt\p_t$,\allowbreak\ $x^2\p_x-3xu^1\p_{u^1}-2xu^2\p_{u^2}$ & $m=-\tfrac{3n+4}{2}$,\allowbreak\ $\mu\ne0$,\allowbreak\ $\mu\ne\tfrac{2(n+1)}3$,\allowbreak\ $(n,\mu)\ne(-\tfrac43,\tfrac23)$\\
\hline
5 & $\varphi^{11}=(n+1)(u^2)^m$,\allowbreak\ $\varphi^{12}=m(u^2)^{m-1}$,\allowbreak\ $\varphi^{21}=n\lambda (u^2)^{m+1}$,\allowbreak\ $\varphi^{22}=(m+1)\lambda (u^2)^m$ & $A_3^\cap$,\allowbreak\ $u^2\p_{u^2}-mt\p_t$,\allowbreak\ $x^2\p_x-3xu^1\p_{u^1}-3xu^2\p_{u^2}$ & $m=-n-\tfrac43$,\allowbreak\ $\lambda\ne0$,\allowbreak\ $3(n+1)\ne(3n+1)\lambda$,\allowbreak\ \mbox{$(n,\lambda)\notin\{(-4/3,1),(0,1)\}$}\\
\hline
6 & $\varphi^{11}=\lambda$, $\varphi^{12}=2/u^2$,\allowbreak\ $\varphi^{21}=0$, $\varphi^{22}=1$ & $A_3^\cap$,\allowbreak\ $u^2\p_{u^2}$,\allowbreak\ $2t\p_x-xu^2\p_{u^2}$,\allowbreak\ $t^2\p_t+tx\p_x-tu^1\p_{u^1}$\par ${}-\tfrac14(2t+x^2)u^2\p_{u^2}$ & $n=m=0$,\allowbreak\ $\lambda\notin\{0,-1\}$\\
\hline
7 & $\varphi^{11}=-\tfrac32\mu(u^2)^m$,\allowbreak\ $\varphi^{12}=\mu(u^2)^{m-1}$,\allowbreak\ $\varphi^{21}=n(u^2)^{m+1}$,\allowbreak\ $\varphi^{22}=(m+1)(u^2)^m$ & $A_3^\cap$,\allowbreak\ $u^2\p_{u^2}-mt\p_t$,\allowbreak\ $x^2\p_x-2xu^1\p_{u^1}-3xu^2\p_{u^2}$ & $m=-\tfrac{2(n+2)}3$,\allowbreak\ $\mu\ne0$,\allowbreak\ $\mu\ne\tfrac{2(m+1)}3$,\allowbreak\ $(n,\mu)\ne(0,\tfrac23)$\\
\hline
\end{longtable}
\endgroup
In case~2, one can normalize $\tr\varLambda=1$.

\begin{proof}[Proof of Theorem~\ref{thm:class3}] From equations~\eqref{eq:3rel1}--\eqref{eq:3rel3}, after excluding systems of the preceding classes and reducing the power arbitrary elements to the form~\eqref{eq:c3pow} by a shift $u^2$, we have $\beta^a=\alpha^{12}=\alpha^{21}=0$. For $\alpha^{22}=0$, we are left with $\eta^1=\alpha^{11}u^1$, $\eta^2=0$, $2\xi_x-\tau_t=n\alpha^{11}$. For $\alpha^{22}\ne 0$, the arbitrary elements are of the power form~\eqref{eq:c3pow}, and $\eta^a=\alpha^{aa}u^a$ (no summation over~$a$), $2\xi_x-\tau_t=n\alpha^{11}+m\alpha^{22}$. As for the second class, after integrating the structural equations we study the dependence of the operator coefficients on $t$ and $x$.

First suppose that $F$ does not admit a power representation~\eqref{eq:c3pow}. Denote $s=\alpha^{11}$ and $\Phi=\left(\begin{smallmatrix} A& B\\ C& H\end{smallmatrix}\right)$. Substituting $\eta=s(u^1,0)^\mathsf T$ into~\eqref{eq:c2-fullDE1} and taking into account $2\xi_{xx}=ns_x$, we have
\begin{align*}
 &s_x |u^1|^n(2+3n/2)A+\xi_t=0,&&s_x(\dot{A}+(1+n/2)B)=0,\\
 &ns_x C=0,&&s_x|u^1|^n(\dot{C}+nH/2)+\xi_t=0.
\end{align*}
If $s_x=0$, then $\xi_t=0$ and from~\eqref{eq:c2-fullDE2} we have $s_t=0$, yielding the kernel $A_3^\cap$. If $s_x\ne0$ and $n\ne0$, then splitting with respect to~$u^1$ gives $\xi_t=0$, $C=0$, $(2+3n/2)A=0$, $nH=0$. This contradicts $\det\Phi\ne0$. If $n=0$, then we have $A=\const$, $B=0$, $\dot{C}=2A$, with $A\ne0$. By a shift $u^2$ and a scaling $t$ we can set $A=1$ and $C=2u^2$. Equation~\eqref{eq:c2-fullDE2} gives $s_{xx}=s_t=0$, and from $\xi_{xx}=0$ and $\xi_t=-2s_x$ we find the additional operator~$2t\p_x-xu^1\p_{u^1}$ (case~1 of the table).

For power systems, denote $a=\alpha^{11}$, $b=\alpha^{22}$, $k=a_x$, $l=b_x$, $w_1=k\lambda_{11}+l\lambda_{12}$, $w_2=k\lambda_{21}+l\lambda_{22}$. Equation~\eqref{eq:c2-fullDE1} takes the form
\begin{align}
 &|u^1|^n|u^2|^m\bigl((n+1)w_1+(k+\xi_{xx})\lambda_{11}\bigr)+\xi_t=0,\notag\\
 &m w_1+(k+\xi_{xx})\lambda_{12}=0,\notag\\
 &n w_2+(l+\xi_{xx})\lambda_{21}=0,\notag\\
 &|u^1|^n|u^2|^m\bigl((m+1)w_2+(l+\xi_{xx})\lambda_{22}\bigr)+\xi_t=0,\quad
 2\xi_{xx}=nk+ml.\label{eq:3spatial}
\end{align}
If $(n,m)\ne(0,0)$, then $\xi_t=0$ and from~\eqref{eq:c2-fullDE2}, after division by~$u^1$ and $u^2$ in the corresponding entries,
\[
 \binom{a_t}{b_t}=|u^1|^n|u^2|^m\varLambda\binom{a_{xx}}{b_{xx}}.
\]
Thus, $a_t=b_t=a_{xx}=b_{xx}=0$. For $k=l=0$ we obtain case~2 of the table. If $\xi_{xx}=0$, multiplying the first two algebraic equations of~\eqref{eq:3spatial} by~$k$ and~$l$, respectively, and adding them, we obtain $2kw_1=0$; similarly, $2lw_2=0$. For $kl\ne0$ this contradicts the nonsingularity of $\varLambda$. For $k\ne0$ and $l=0$ we have $n=0$, $\lambda_{11}=\lambda_{12}=0$; the case $k=0$, $l\ne0$ is ruled out in a similar way. Thus, an extension of the algebra listed in case~2 is possible only if $\xi_{xx}\ne0$.

Normalizing the coefficient of $x^2\p_x$ to one and subtracting operators of the algebra of case~2, we obtain the operator $x^2\p_x-x(a_0u^1\p_{u^1}+b_0u^2\p_{u^2})$, where $a_0$ and $b_0$ are constants, $a_0n+b_0m=-4$. Equation~\eqref{eq:3spatial} gives four relations
\begin{align}
 &(a_0(n+2)-2)\lambda_{11}+b_0(n+1)\lambda_{12}=0,\notag\\
 &a_0m\lambda_{11}+(a_0+b_0m-2)\lambda_{12}=0,\notag\\
 &(a_0n+b_0-2)\lambda_{21}+b_0n\lambda_{22}=0,\notag\\
 &a_0(m+1)\lambda_{21}+(b_0(m+2)-2)\lambda_{22}=0.\label{eq:3projective}
\end{align}
Each of the two blocks must have a nontrivial solution; otherwise the corresponding row of $\varLambda$ would vanish. Setting the determinants to zero and using $a_0n+b_0m=-4$, we obtain
\[
 (a_0-2)(a_0-3)=0,\quad (b_0-2)(b_0-3)=0.
\]
The pair $(2,2)$ gives $\lambda_{11}+\lambda_{12}=\lambda_{21}+\lambda_{22}=0$ and contradicts $\det\varLambda\ne0$. The pairs $(3,2)$, $(2,3)$ and $(3,3)$ give, respectively,
\begin{align*}
 &m=-(3n+4)/2,\quad (3n+4)\lambda_{11}+2(n+1)\lambda_{12}=0,\quad 3\lambda_{21}+2\lambda_{22}=0;\\
 &m=-2(n+2)/3,\quad 2\lambda_{11}+3\lambda_{12}=0,\quad (2n+1)\lambda_{21}+3n\lambda_{22}=0;\\
 &m=-n-4/3,\quad (3n+4)\lambda_{11}+3(n+1)\lambda_{12}=0,\quad (3n+1)\lambda_{21}+3n\lambda_{22}=0.
\end{align*}
The first two families correspond to cases~4 and~7 of the table, and the third one to case~5. Solving these homogeneous relations without dividing by expressions that may vanish and normalizing the common multiplier $\varLambda$, we obtain the matrices listed in these cases. In particular, case~4 includes the values $n=-1$ and $n=-4/3$, case~7 the corresponding values $m=-1$ and $m=-4/3$, and case~5 the values $n=-1$ and $n=-1/3$; they need not be listed separately. In cases~4 and~7, $\det\varLambda=\mu/2$, and in case~5, $\det\varLambda=-\lambda/3$. The conditions excluding systems of the preceding classes in these cases follow from~\eqref{eq:3owner}. Two distinct projective operators cannot arise simultaneously in a system under consideration: the difference of their coefficients would give a solution of~\eqref{eq:3spatial} with $\xi_{xx}=0$, which has been excluded above.

It remains to consider $n=m=0$. Then $\xi_{xx}=0$, and~\eqref{eq:3spatial} gives $k\lambda_{12}=l\lambda_{21}=0$, $2k\lambda_{11}+l\lambda_{12}+\xi_t=0$, $k\lambda_{21}+2l\lambda_{22}+\xi_t=0$. For $kl\ne0$, the diffusion matrix is constant, so the system belongs to the first class. If $k\ne0$ and $l=0$, then $\lambda_{12}=0$, $\lambda_{21}=2\lambda_{11}$, $\lambda_{11}\ne0$. Normalize $\lambda_{11}=1$ and consider this case. Now $b_x=0$, $\xi=\tau_t x/2+\zeta(t)$, $a_x=-\xi_t/2$. From the last determining equation we have $a_t=a_{xx}$, $b_t=2a_{xx}$. Hence $\tau_{ttt}=0$, $\zeta_{tt}=0$ and, after integration, we obtain the two additional operators given in case~3. The case $l\ne0$, $k=0$ is investigated similarly after interchanging the indices~1 and~2: we have $\lambda_{21}=0$, $\lambda_{12}=2\lambda_{22}$, $\lambda_{22}\ne0$ and, after normalizing $\lambda_{22}=1$, obtain the operators of case~6. This interchange does not belong to $G_3^\sim$ and is used only to derive these operators. If $k=l=0$, we have only the power extension $u^2\p_{u^2}$. All the listed operators satisfy~\eqref{eq:c2-fullDE0}--\eqref{eq:c2-fullDE2}; the above analysis covers all solutions of this system.
\end{proof}

\begin{remark}
In the group classification of the general class, transformation~\eqref{eq:swap3} reduces systems of cases~6 and~7 of Table~\ref{tab:c3} to systems of cases~3 and~4, respectively. In case~2, this transformation maps $(n,m,\varLambda)$ to $(m,n,S\varLambda S)$, and in case~5, $(n,m,\lambda)$ to $(m,n,\lambda^{-1})$. Since the interchange does not belong to $G_3^\sim$, these reductions are not used in Table~\ref{tab:c3}.
\end{remark}

\subsection{Group classification of systems equivalent to systems of preceding classes}

Consider solutions of equations~\eqref{eq:3rel1}--\eqref{eq:3rel3} for which a system of the third class is equivalent to a system of the first or second class. For $A=0$ and $b_0\ne0$, equations~\eqref{eq:3rel2} and~\eqref{eq:3rel3} give $q\dot\Phi=\sigma\Phi$ and $p(n\Phi+[E_{11},\Phi])=0$. For $q\ne0$, we have $\Phi=\mathrm{e}^{k u^2}\varLambda$, $k=\sigma/q$ (families~1 and~2 of Table~\ref{tab:inter3}); for $p\ne0$, the trace equation gives $n=0$ and the matrix equation gives $\varphi^{12}=\varphi^{21}=0$ (family~3).

If the system is inequivalent to systems of the first class but equivalent to a system of the second, then at least one of the coefficients $b$ and $c$ in~\eqref{eq:3rel1}--\eqref{eq:3rel3} is nonzero (otherwise the nilpotent matrix~$A$ would vanish). For $c\ne0$, we integrate $\dot\Phi=[E_{21},\Phi]$ and obtain $\Phi=L(u^2)\varLambda L(-u^2)$, where $L(z)=E_2+zE_{21}$ (family~4). For $b\ne0$, we have $n=0$, $\varphi^{21}=0$ and $(u^2+p/b)\varphi^{12}=\varphi^{22}-\varphi^{11}$; a shift $u^2$ reduces $p/b$ to zero (family~5). Conversely, each of these conditions gives the corresponding translation or nilpotent affine operator. This establishes the completeness of the listed families.

In the table, $\varLambda=(\lambda_{ab})$, $S=\left(\begin{smallmatrix} 0& 1\\ 1& 0\end{smallmatrix}\right)$; $A$ and~$D$ are arbitrary functions of $\omega=u^2$. In cases~1--4, $\varLambda$ denotes a constant matrix in the original variables. In cases~1 and~4 we use the interchange $\tilde U=SU$ and the matrix~$S\varLambda S$. The bases of the algebras $A^{\max}$ in the table are written in the original variables: if $\tilde\eta$ is the column of coefficients of an operator from $A^{\max}$ of the transformed system, then the column of coefficients for the original system is $P^{-1}\tilde\eta(t,x,PU+Q)$ for $\tilde U=PU+Q$, $\tilde t=t$, $\tilde x=x$. In case~1, after the interchange, $\widetilde F=|\tilde u^2|^n\diag(1,\tilde u^2)S\varLambda S\diag(1,(\tilde u^2)^{-1})$, i.e., these are power cases of the first class.
\par
\begingroup\small
\setlength{\tabcolsep}{2.5pt}\renewcommand{\arraystretch}{1.08}\setlength{\extrarowheight}{1pt}
\begin{longtable}{|>{\raggedright\arraybackslash}p{8mm}|>{\raggedright\arraybackslash}p{46mm}|>{\raggedright\arraybackslash}p{55mm}|>{\raggedright\arraybackslash}p{41mm}|}
\caption{Group classification of systems of class 3, equivalent to systems of classes 1 and 2}\label{tab:inter3}\\
\hline No. & $\varphi^{ab}$ & Basis of $A^{\max}$ & Conditions \\\hline
\multicolumn{4}{|l|}{In cases $i.j$, the form of $\varphi^{ab}$ is given in case~$i$.} \\\hline
\endfirsthead
\hline No. & $\varphi^{ab}$ & Basis of $A^{\max}$ & Conditions \\\hline
\multicolumn{4}{|l|}{In cases $i.j$, the form of $\varphi^{ab}$ is given in case~$i$.} \\\hline
\endhead
\hline\endfoot
1 & $\varphi^{ab}=\lambda_{ab}$ & $A^\cap$,\allowbreak\ $\p_{u^2}$,\allowbreak\ $u^1\p_{u^1}-nt\p_t$ & $F$ is nonconstant\\
\cline{1-1}\cline{3-4}
1.1 &  & $A^\cap$,\allowbreak\ $\p_{u^2}$,\allowbreak\ $u^1\p_{u^1}-nt\p_t$,\allowbreak\ $u^2\p_{u^2}$ & $\lambda_{21}=\lambda_{12}=0$,\allowbreak\ $n\ne0$\\
\cline{1-1}\cline{3-4}
1.2 &  & $A^\cap$,\allowbreak\ $\p_{u^2}$,\allowbreak\ $u^1\p_{u^1}-nt\p_t$,\allowbreak\ $u^2\p_{u^2}$,\allowbreak\ $u^1\p_{u^2}$ & $\lambda_{21}=\lambda_{12}=0$,\allowbreak\ $\lambda_{11}=\lambda_{22}$,\allowbreak\ $n\ne0$\\
\cline{1-1}\cline{3-4}
1.3 &  & $A^\cap$,\allowbreak\ $\p_{u^2}$,\allowbreak\ $u^1\p_{u^1}-nt\p_t$,\allowbreak\ $u^1\p_{u^2}$ & $\lambda_{12}=0$,\allowbreak\ $\lambda_{11}=\lambda_{22}$,\allowbreak\ $\lambda_{21}\ne0$,\allowbreak\ $n\ne0$\\
\cline{1-1}\cline{3-4}
1.4 &  & $A^\cap$,\allowbreak\ $\beta(t,x)\p_{u^2}$,\allowbreak\ $u^1\p_{u^1}-nt\p_t$ & $n=0$,\allowbreak\ $\lambda_{12}=0$;\allowbreak\ $\beta_t=\lambda_{22}\beta_{xx}$\\
\cline{1-1}\cline{3-4}
1.5 &  & $A^\cap$,\allowbreak\ $\beta(t,x)\p_{u^2}$,\allowbreak\ $u^1\p_{u^1}-nt\p_t$,\allowbreak\ $u^1\p_{u^2}$ & $n=0$,\allowbreak\ $\lambda_{12}=0$,\allowbreak\ $\lambda_{11}=\lambda_{22}$;\allowbreak\ $\beta_t=\lambda_{22}\beta_{xx}$\\
\cline{1-1}\cline{3-4}
1.6 &  & $A^\cap$,\allowbreak\ $\p_{u^2}$,\allowbreak\ $u^1\p_{u^1}-nt\p_t$,\allowbreak\ $x\p_{u^2}$ & $\lambda_{22}=0$,\allowbreak\ $n=-1$\\
\cline{1-1}\cline{3-4}
1.7 &  & $A^\cap$,\allowbreak\ $\p_{u^2}$,\allowbreak\ $u^1\p_{u^1}-nt\p_t$,\allowbreak\ $u^2\p_{u^2}$,\allowbreak\ $u^1\p_{u^2}$,\allowbreak\ $xu^1\p_{u^2}$ & $\lambda_{21}=\lambda_{12}=0$,\allowbreak\ $\lambda_{11}=\lambda_{22}$,\allowbreak\ $n=-2$\\
\cline{1-1}\cline{3-4}
1.8 &  & $A^\cap$,\allowbreak\ $\p_{u^2}$,\allowbreak\ $u^1\p_{u^1}-nt\p_t$,\allowbreak\ $u^1\p_{u^2}$,\allowbreak\ $xu^1\p_{u^2}$ & $\lambda_{12}=0$,\allowbreak\ $\lambda_{11}=\lambda_{22}$,\allowbreak\ $\lambda_{21}\ne0$,\allowbreak\ $n=-2$\\
\cline{1-1}\cline{3-4}
1.9 &  & $A^\cap$,\allowbreak\ $G$,\allowbreak\ $\Pi$,\allowbreak\ $I$,\allowbreak\ $(CU)^a\p_{u^a}$,\allowbreak\ $\beta^a(t,x)\p_{u^a}$ & $n=0$,\allowbreak\ $\lambda_{12}=\lambda_{21}=0$;\allowbreak\ $C=\varLambda$,\allowbreak\ $\beta_t=C\beta_{xx}$;\par $C$ is nonscalar\\
\cline{1-1}\cline{3-4}
1.10 &  & $A^\cap$,\allowbreak\ $G$,\allowbreak\ $\Pi$,\allowbreak\ $u^1\p_{u^1}$,\allowbreak\ $u^2\p_{u^1}$,\allowbreak\ $u^1\p_{u^2}$,\allowbreak\ $u^2\p_{u^2}$,\allowbreak\ $\beta^a(t,x)\p_{u^a}$ & $n=0$,\allowbreak\ $\lambda_{12}=\lambda_{21}=0$;\allowbreak\ $C=\varLambda$,\allowbreak\ $\beta_t=C\beta_{xx}$;\par $C$ is scalar\\
\hline
2 & $\varphi^{ab}=\lambda_{ab}\mathrm{e}^{k\omega}$ & $A_3^\cap$, $\p_{u^2}-kt\p_t$ & $k\ne0$\\
\cline{1-1}\cline{3-4}
2.1 &  & $A_3^\cap$, $\p_{u^2}-kt\p_t$,\allowbreak\ $\p_{u^1}$ & $k\ne0$;\allowbreak\ $n=0$,\allowbreak\ $\lambda_{12}=\lambda_{21}=0$\\
\cline{1-1}\cline{3-4}
2.2 &  & $A_3^\cap$, $\p_{u^2}-kt\p_t$,\allowbreak\ $\p_{u^1}$,\allowbreak\ $u^2\p_{u^1}$ & $k\ne0$;\allowbreak\ $n=0$,\allowbreak\ $\lambda_{12}=\lambda_{21}=0$,\allowbreak\ $\lambda_{11}=\lambda_{22}$\\
\hline
3 & $\varphi^{11}=A$, $\varphi^{22}=D$,\allowbreak\ $\varphi^{12}=\varphi^{21}=0$ & $A^\cap$,\allowbreak\ $\p_{u^1}$,\allowbreak\ $u^1\p_{u^1}$ & \\
\cline{1-1}\cline{3-4}
3.1 &  & $A^\cap$,\allowbreak\ $\beta(t,x)\p_{u^1}$,\allowbreak\ $u^1\p_{u^1}$ & $A=\const$,\allowbreak\ $\beta_t=A\beta_{xx}$\\
\cline{1-1}\cline{3-4}
3.2 &  & $A^\cap$,\allowbreak\ $\p_{u^1}$,\allowbreak\ $u^1\p_{u^1}$,\allowbreak\ $u^2\p_{u^1}$ & $D=A$\\
\cline{1-1}\cline{3-4}
3.3 &  & $A^\cap$,\allowbreak\ $\p_{u^1}$,\allowbreak\ $u^1\p_{u^1}$,\allowbreak\ $u^2\p_{u^2}-pt\p_t$ & $(A,D)=(a,d)(u^2)^p$,\allowbreak\ $p\ne0$\\
\cline{1-1}\cline{3-4}
3.4 &  & $A^\cap$,\allowbreak\ $\p_{u^1}$,\allowbreak\ $u^1\p_{u^1}$,\allowbreak\ $u^2\p_{u^1}$,\allowbreak\ $u^2\p_{u^2}-pt\p_t$ & $A=D=a(u^2)^p$,\allowbreak\ $p\ne0$\\
\cline{1-1}\cline{3-4}
3.5 &  & $A^\cap$,\allowbreak\ $\p_{u^1}$,\allowbreak\ $u^1\p_{u^1}$,\allowbreak\ $u^2\p_{u^1}$,\allowbreak\ $u^2\p_{u^2}-pt\p_t$,\allowbreak\ $xu^2\p_{u^1}$ & $A=D=a(u^2)^{-2}$,\allowbreak\ $p=-2$\\
\hline
4 & $\varphi^{11}=\lambda_{11}-\omega\lambda_{12}$,\allowbreak\ $\varphi^{12}=\lambda_{12}$,\allowbreak\ $\varphi^{21}=\lambda_{21}+(\lambda_{11}-\lambda_{22})\omega-\lambda_{12}\omega^2$,\allowbreak\ $\varphi^{22}=\lambda_{22}+\omega\lambda_{12}$ & $A^\cap$,\allowbreak\ $u^1\p_{u^2}$,\allowbreak\ $u^1\p_{u^1}-nt\p_t$ & \\
\cline{1-1}\cline{3-4}
4.1 &  & $A^\cap$,\allowbreak\ $u^1\p_{u^2}$,\allowbreak\ $u^1\p_{u^1}-nt\p_t$,\allowbreak\ $u^2\p_{u^2}$ & $\lambda_{21}=\lambda_{12}=0$\\
\cline{1-1}\cline{3-4}
4.2 &  & $A^\cap$,\allowbreak\ $u^1\p_{u^2}$,\allowbreak\ $u^1\p_{u^1}-nt\p_t$,\allowbreak\ $u^2\p_{u^2}$,\allowbreak\ $xu^1\p_{u^2}$ & $\lambda_{21}=\lambda_{12}=0$,\allowbreak\ $\lambda_{11}=-(n+1)\lambda_{22}$\\
\cline{1-1}\cline{3-4}
4.3 &  & $A^\cap$,\allowbreak\ $u^1\p_{u^2}$,\allowbreak\ $u^1\p_{u^1}-nt\p_t$,\allowbreak\ $u^2\p_{u^2}$,\allowbreak\ $x^2\p_x-3xu^2\p_{u^2}-3xu^1\p_{u^1}$ & $n=-4/3$,\allowbreak\ $\lambda_{21}=\lambda_{12}=0$,\allowbreak\ $\lambda_{11}=-\lambda_{22}/3$\\
\cline{1-1}\cline{3-4}
4.4 &  & $A^\cap$,\allowbreak\ $u^1\p_{u^2}$,\allowbreak\ $u^1\p_{u^1}-nt\p_t$,\allowbreak\ $u^2\p_{u^2}$,\allowbreak\ $xu^1\p_{u^2}$,\allowbreak\ $x^2\p_x-2xu^2\p_{u^2}-3xu^1\p_{u^1}$ & $n=-4/3$,\allowbreak\ $\lambda_{21}=\lambda_{12}=0$,\allowbreak\ $\lambda_{11}=\lambda_{22}/3$\\
\hline
5 & $\varphi^{11}=A$, $\varphi^{22}=D$,\allowbreak\ $\varphi^{12}=(D-A)/\omega$,\allowbreak\ $\varphi^{21}=0$ & $A^\cap$,\allowbreak\ $u^2\p_{u^1}$,\allowbreak\ $u^1\p_{u^1}$ & \\
\cline{1-1}\cline{3-4}
5.1 &  & $A^\cap$,\allowbreak\ $u^2\p_{u^1}$,\allowbreak\ $u^1\p_{u^1}$,\allowbreak\ $xu^2\p_{u^1}$ & $D=-(u^2\dot A+A)$\\
\cline{1-1}\cline{3-4}
5.2 &  & $A^\cap$,\allowbreak\ $u^2\p_{u^1}$,\allowbreak\ $u^1\p_{u^1}$,\allowbreak\ $u^2\p_{u^2}-pt\p_t$ & $(A,D)=(a,d)(u^2)^p$\\
\cline{1-1}\cline{3-4}
5.3 &  & $A^\cap$,\allowbreak\ $u^2\p_{u^1}$,\allowbreak\ $u^1\p_{u^1}$,\allowbreak\ $u^2\p_{u^2}-pt\p_t$,\allowbreak\ $xu^2\p_{u^1}$ & $(A,D)=(a,d)(u^2)^p$;\allowbreak\ $d=-(p+1)a$\\
\cline{1-1}\cline{3-4}
5.4 &  & $A^\cap$,\allowbreak\ $u^2\p_{u^1}$,\allowbreak\ $u^1\p_{u^1}$,\allowbreak\ $u^2\p_{u^2}-pt\p_t$,\allowbreak\ $x^2\p_x-3xu^1\p_{u^1}-3xu^2\p_{u^2}$ & $(A,D)=(a,d)(u^2)^p$;\allowbreak\ $p=-4/3$,\allowbreak\ $d=-a/3$\\
\cline{1-1}\cline{3-4}
5.5 &  & $A^\cap$,\allowbreak\ $u^2\p_{u^1}$,\allowbreak\ $u^1\p_{u^1}$,\allowbreak\ $u^2\p_{u^2}-pt\p_t$,\allowbreak\ $xu^2\p_{u^1}$,\allowbreak\ $x^2\p_x-2xu^1\p_{u^1}-3xu^2\p_{u^2}$ & $(A,D)=(a,d)(u^2)^p$;\allowbreak\ $p=-4/3$,\allowbreak\ $d=a/3$\\
\hline
\end{longtable}
\endgroup

The condition that $F$ be nonconstant in case~1 does not apply to cases~1.9 and~1.10, which correspond to constant diffusion matrices. In cases~3--3.5 we have $n=0$ and exclude systems of cases~1 and~2 and their specializations. In cases~4--4.4 we exclude systems of cases~1--3 and their specializations; for $\lambda_{12}=0$ we set $\lambda_{21}=0$. In cases~5--5.5 we have $n=0$, $D\ne A$ and exclude systems of cases~1--4 and their specializations.

After the indicated interchange of the dependent variables, cases~1 and~1.1--1.10 correspond to cases~23, 12, 8, 16, 24, 19, 26, 10, 22, 1 and~3 of Table~\ref{t1}, and cases~4 and~4.1--4.4 to cases~4, 5, 7, 9 and~10 of Table~\ref{2tab1}, respectively. Cases~3 and~3.1--3.5 correspond to cases~11, 14, 7, 12, 8 and~10 of Table~\ref{t1}, and cases~5 and~5.1--5.5 to cases~2, 3, 5, 7, 9 and~10 of Table~\ref{2tab1}, taking the specializations into account.

In case~2, the transformation $\tilde u^1=ku^2$, $\tilde u^2=u^1$ gives a power case of class~$1_1$ (for $n=0$ and $\lambda_{12}=\lambda_{21}=0$, the matrix of arbitrary elements is constant). In case~4, after the interchange we obtain the arbitrary elements of class~$2_0$
\[
 \widetilde\Phi(\tilde u^2)=|\tilde u^2|^n\diag(1,\tilde u^2)S\varLambda S\diag(1,(\tilde u^2)^{-1}).
\]
In case~5, the arbitrary elements of class~$2_0$ are $\diag(A,D)$; on a domain containing $u^2=0$, the condition on $\varphi^{12}$ is written as $u^2\varphi^{12}=D-A$.

According to~\eqref{eq:phi3}, in cases~1 and~2 the action on $\varLambda$ consists of diagonal conjugation and multiplication by a common nonzero constant; in case~2 the normalization $k=1$ fixes the conjugation parameter. In cases~3.3--3.5, a shift of $u^2$ reduces $(u^2-c)^p$ to $(u^2)^p$. In case~4, by the identity $\diag(1,d)L(\omega)\diag(1,d)^{-1}=L(d\omega)$, the action on $\varLambda$ consists of conjugation by matrices $L(-q_2)\diag(1,d)$ and multiplication by a common factor. After normalizing the trace, for $\lambda_{12}\ne0$ one can set $\lambda_{11}=\lambda_{22}=1/2$ and $\lambda_{12}=1$; for $\lambda_{12}=0$ and $\lambda_{11}\ne\lambda_{22}$ one can set $\lambda_{21}=0$; for $\lambda_{12}=0$ and $\lambda_{11}=\lambda_{22}$ we obtain case~1. In case~5, after normalizing the nilpotent vector field, only scaling of the argument is allowed. Thus, Tables~\ref{tab:c3} and~\ref{tab:inter3} cover all systems of the third class up to~$G_3^\sim$.

\section*{Conclusions}

In this paper we have continued the study of the general class of $(1{+}1)$-dimensional systems of nonlinear diffusion equations~\eqref{eq:mainsystem-fa} initiated in~\cite{voloshyn-serov-vaneeva}. We have described the equivalence groupoid of this class and proved its semi-normalization with respect to its usual equivalence group.

We have found the equivalence algebras and full usual equivalence groups of classes~$2_0$,~$2_1$ and~3, including discrete equivalence transformations, and carried out the complete group classification of these classes up to the corresponding groups. We have established necessary and sufficient conditions for local point equivalence of systems of the second class to systems of the first class and of systems of the third class to systems of the first and second classes. The canonical cases of extension of the kernels of the maximal Lie invariance algebras and the bases of the corresponding algebras are presented in Tables~\ref{2tab1}, \ref{2tab2} and~\ref{tab:c3}. To complete the classification of the second and third classes, the algebras $A^{\max}$ of systems equivalent to systems of the preceding classes are given separately in Tables~\ref{tab:c2-class1-owned} and~\ref{tab:inter3}. We have also established additional equivalences between systems with power-law nonlinearities induced by the interchange of the dependent variables.

Certain systems of the first, second and third classes were previously studied in~\cite{SerovOmelyan2008} in the framework of the group classification of systems of chemotaxis equations. In the absence of reaction terms, the corresponding systems belong to case~23 of Table~\ref{t1}, case~5 of Table~\ref{2tab1} and cases~0,~2 and~3 of Table~\ref{tab:c3}. The families of systems in cases~1 and~3 of Table~\ref{tab:c3} appeared in studies of Galilean invariance of systems of reaction--convection--diffusion equations~\cite[formulas (55), (76), (88)]{SerovKarpaliukPliukhinRassokha2015} and systems of reaction--diffusion equations with an arbitrary number of spatial variables~\cite{SerovOmelyan2015}. A particular system of case~4 of Table~\ref{tab:c3} admitting a spatial projective operator was considered in~\cite[Theorem~3]{Omelyan2018}.

Classes~4--9 will be considered in Part III. This will give a complete list of cases of extension of the kernel of the maximal Lie invariance algebras of class~\eqref{eq:mainsystem-fa}.

\vspace{3mm}

\textbf{Acknowledgements:} The authors are grateful to R.\,O.~Popovych and V.\,M.~Boyko for fruitful discussions.
This work was supported by a grant from the Simons Foundation (SFI-PD-COE-00031826, O.\,O.~V. and O.\,A.~V.).

\end{document}